\documentclass[11pt]{article}

\usepackage{mathrsfs}

\usepackage[margin=1in]{geometry}
\usepackage[utf8]{inputenc}
\usepackage{enumerate}
\usepackage{amsfonts}
\usepackage{amsmath}
\usepackage{amssymb}
\usepackage{bbm}
\usepackage{amsthm}
\usepackage{xcolor}
\usepackage{multirow}
\usepackage{comment}
\usepackage{graphicx}

\usepackage{tikz}
\usetikzlibrary{arrows.meta,patterns,positioning}

\usepackage[
    colorlinks=true,
    linkcolor=blue,       
    citecolor=teal,       
    urlcolor=magenta,      
    bookmarks=false
]{hyperref}

\newcommand{\eps}{\epsilon}

\makeatletter
\newcommand{\opnorm}{\@ifstar\@opnorms\@opnorm}
\newcommand{\@opnorms}[1]{%
	\left|\mkern-1.5mu\left|\mkern-1.5mu\left|
	#1
	\right|\mkern-1.5mu\right|\mkern-1.5mu\right|
}
\newcommand{\@opnorm}[2][]{%
	\mathopen{#1|\mkern-1.5mu#1|\mkern-1.5mu#1|}
	#2
	\mathclose{#1|\mkern-1.5mu#1|\mkern-1.5mu#1|}
}
\makeatother

\newcommand{\E}{\mathbb E}
\newcommand{\e}{\mathbb E}
\newcommand{\la}{\langle}
\newcommand{\ra}{\rangle}
\newcommand{\p}{\mathbb{P}}

\newcommand{\R}{\mathbb R}
\newcommand{\Pp}{\mathbb P}
\newcommand{\Var}{\operatorname{Var}}
\newcommand{\Cov}{\operatorname{Cov}}

\newcommand{\HS}{\mathrm{HS}}
\newcommand{\op}{\mathrm{op}}
\newcommand{\cQ}{\mathcal Q}

\newcommand{\cP}{\mathcal P}

\newcommand{\cH}{\mathcal H}

\newcommand{\Q}{\mathcal Q}
\newcommand{\C}{\mathcal C}
\newcommand{\HH}{\mathcal H}

\newcommand{\ip}[2]{\langle #1,#2\rangle}
\newcommand{\norm}[1]{\lVert #1\rVert}
\newcommand{\MAX}{{\rm MAX}}

\numberwithin{equation}{section}
\theoremstyle{definition}
\newtheorem{definition}{Definition}

\newtheorem{theorem}{Theorem}[section]
\newtheorem{corollary}[theorem]{Corollary}
\newtheorem{prop}[theorem]{Proposition}
\newtheorem{lemma}[theorem]{Lemma}
\newtheorem{remark}[theorem]{Remark}
\newtheorem{example}[theorem]{Example}

\title{Asymptotics of Norms of Random Rectangular Matrices}

\author{Wei-Kuo Chen\thanks{University of Minnesota.
Emails: \texttt{wkchen@umn.edu}, \texttt{arnab@umn.edu}.}
\qquad Arnab Sen\footnotemark[1]}

\date{}
\begin{document}

\maketitle

\begin{abstract}
Let $A$ be an $m\times n$ random matrix with i.i.d.\ centered
entries, and suppose that $m/n\to\gamma\in(0,\infty)$.
We study the expected operator norm of $A$ from $\ell_r^n$ to
$\ell_{s_*}^m$, where $s_*$ is the H\"older conjugate of $s$.
For Gaussian entries, we determine the exact leading constant
for every $1<r,s\leq\infty$ and every $\gamma\in(0,\infty)$.

When $1<\min(r,s)<2$, we obtain a simple variational formula
for the limiting constant under mild moment assumptions.
The expected norm can be approximated using only a bounded
number of columns of $A$ when $r<s$, or rows when $s<r$.
On the critical line $1<r=s<2$, the larger of these two
lower bounds is asymptotically sharp, leading to a discontinuity
in the limiting constant across the diagonal when $\gamma\neq1$.

When $r,s\geq2$, we derive a variational formula for the
Gaussian limiting constant via a Hamilton-Jacobi equation
associated with a bipartite spin glass. We also show that the operator norm can be nearly attained by a pair of delocalized vectors.
 For $r,s>2$, we prove universality under a finite
fourth moment assumption on the standardized entries.
Surprisingly, universality can fail when exactly one exponent
equals $2$, as illustrated by the Hopfield neural network model.
\end{abstract}

\setcounter{tocdepth}{2}
\tableofcontents
\section{Introduction and main results}

Let $A=(a_{ij})_{1\leq i\leq m,1\leq j\leq n}$ be an $m \times n$ real matrix. For $1\leq r\leq\infty$, let $r_*$ denote the H\"older conjugate
of $r$, with the convention $1/\infty=0$. For $k\geq1$, let
$B_r^k=\{x\in\mathbb{R}^k:\|x\|_r\leq1\}$ denote the unit ball
of $\ell_r^k$.
For  $r,s\geq 1$, viewed as a linear map from $\ell_r^n$ to
$\ell_{s_*}^m$, the operator norm of $A$ is
$$
\|A\|_{r\to s_*}=\max_{x\in B_r^n}\|Ax\|_{s_*}=\max_{x\in B_r^n,y\in B_s^m}\la Ax,y\ra.
$$
Unless $r=s=2$, the singular values of $A$ alone do not determine
this norm. Operator norms of random matrices have long been studied in
probability, asymptotic geometric analysis, and the local theory
of Banach spaces
\cite{bennett1975norms,benyamini1981random,gordon1985some}.
Much of this work has focused on estimating the expected norm
up to multiplicative constants. In this paper we study the exact
first-order asymptotics of $\E\|A\|_{r\to s_*}$ for matrices $A$
with i.i.d.\ centered entries as $m,n\to\infty$ with
$m/n\to\gamma\in(0,\infty)$.

For a matrix $G$ with i.i.d.\ standard Gaussian entries, Chevet's
inequality determines the order of $\E\|G\|_{r\to s_*}$ for all
$1<r,s\leq\infty$. When $r\ne s$ and $\min(r,s)<2$, the upper
and lower bounds match to first order, yielding the exact leading
constant, as we observed for square matrices in
\cite[Proposition~3.4]{chen2023gaussianGrothendieck}.
Given how fundamental the question is, it is perhaps surprising that
among the remaining pairs of finite exponents only the spectral
case $r=s=2$ appears to have been settled, even for square
Gaussian matrices. 

In this work,  we determine the limiting constant $C_{r,s}(\gamma)$ for every
$1<r,s\leq\infty$ and every $\gamma\in(0,\infty)$ in the asymptotic
formula
\[
 \E\|G\|_{r\to s_*}
 =\bigl(C_{r,s}(\gamma)+o(1)\bigr)m^{\alpha(r,s)},
 \qquad
 \alpha(r,s)=\max\Bigl(
 \frac{1}{r_*},\frac{1}{s_*},\frac32-\frac1r-\frac1s
 \Bigr).
\]
This resolves the problem we posed for square matrices in
\cite[Section~13, Question~6]{chen2023gaussianGrothendieck}.

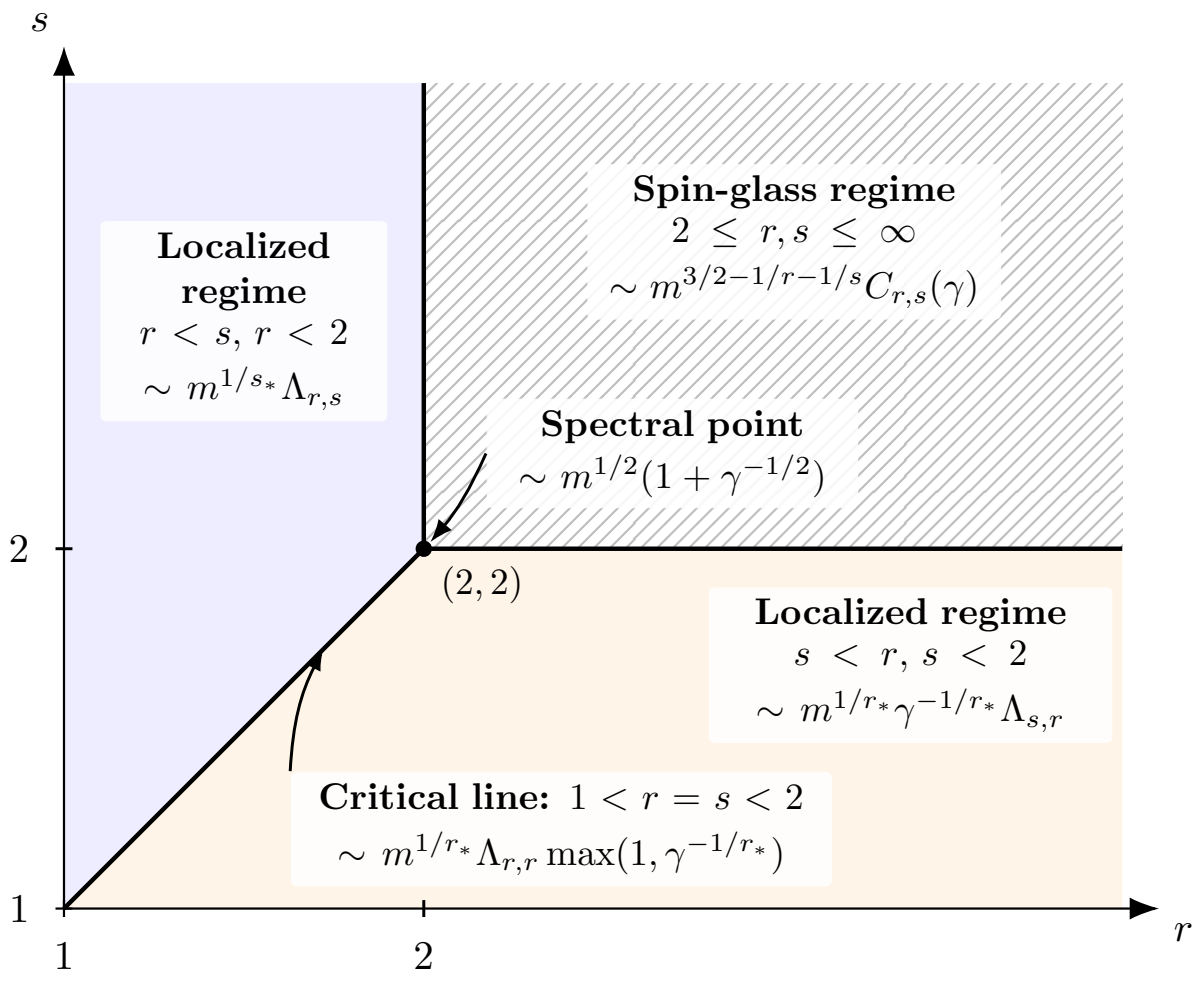
\begin{figure}[h]
\centering
\scalebox{0.7}{%
\begin{tikzpicture}[
    >=Latex,
    axis/.style={
        semithick,
        -{Latex[length=2.8mm]}
    },
    callout/.style={
        align=center,
        font=\small,
        fill=white,
        fill opacity=0.88,
        text opacity=1,
        rounded corners=1.5pt,
        inner sep=3pt
    }
]
\def\two{3.4}
\def\X{10.0}
\def\Y{7.8}

\fill[blue!7]
    (0,0) -- (\two,\two) -- (\two,\Y) -- (0,\Y) -- cycle;

\fill[orange!9]
    (0,0) -- (\two,\two) -- (\X,\two) -- (\X,0) -- cycle;

\fill[
    pattern=north east lines,
    pattern color=black!25
]
    (\two,\two) rectangle (\X,\Y);

\draw[axis]
    (0,0) -- (\X+0.35,0)
    node[below right] {$r$};

\draw[axis]
    (0,0) -- (0,\Y+0.35)
    node[above left] {$s$};

\draw[semithick]
    (0,0.08) -- (0,-0.08)
    node[below=3pt] {$1$};

\draw[semithick]
    (0.08,0) -- (-0.08,0)
    node[left=3pt] {$1$};

\draw[thick]
    (\two,0.08) -- (\two,-0.08)
    node[below=3pt] {$2$};

\draw[thick]
    (0.08,\two) -- (-0.08,\two)
    node[left=3pt] {$2$};

\draw[very thick] (0,0) -- (\two,\two);
\draw[very thick] (\two,\two) -- (\two,\Y);
\draw[very thick] (\two,\two) -- (\X,\two);

\fill (\two,\two) circle (2.2pt);

\node[
    font=\small,
    below right=1pt
]
at (\two,\two)
{
    $(2,2)$
};

\node[
    callout,
    text width=2.5cm
]
at (1.70,5.55)
{
    \textbf{Localized regime}
    \\[-1pt] $r<s$, $r<2$
    \\[3pt]
    $\sim m^{1/s_*}\Lambda_{r,s}$
};

\node[
    callout,
    text width=3.6cm
]
at (8.0,2.3)
{
    \textbf{Localized regime}
    \\[-1pt]
 $s<r$, $s<2$
    \\[3pt]
    $\sim
      m^{1/r_*}\gamma^{-1/r_*}\Lambda_{s,r}$
};

\node[
    callout,
    text width=3.7cm
]
at (6.9,6.3)
{
    \textbf{Spin-glass regime}
    \\[-1pt]
    $2 \le r, s \le \infty$
    \\[3pt]
    $\sim m^{3/2-1/r-1/s} C_{r,s}(\gamma)$
};

\node[
    callout,
    text width=4.9cm
]
(criticaltext)
at (4.7,0.75)
{
    \textbf{Critical line: $1<r=s<2$}
    \\[3pt]
    $\sim
      m^{1/r_*}\Lambda_{r,r}
      \max ( 1,\gamma^{-1/r_*})$
};

\draw[
    -{Latex[length=2.0mm]},
    thick
]
    (criticaltext.north west)
    to[bend left=12]
    (2.45,2.45);

\node[
    callout,
    text width=3.3cm
]
(spectraltext)
at (5.75,4.3)
{\textbf{Spectral point} \\[2pt]
$\sim m^{1/2}(1+\gamma^{-1/2})$
};

\draw[
    -{Latex[length=2.2mm]},
    thick]
    (spectraltext.west)
    to[bend left=8]
    (\two+0.06,\two+0.06);

\end{tikzpicture}
}
\caption{Phase diagram for $\E\|G\|_{r\to s_*}$ as $m/n\to\gamma$.
For $r,s\geq2$, $C_{r,s}(\gamma)$ is
$(1+\gamma^{-1})^{3/2-1/r-1/s}$ times the limit in
\eqref{eq:norm-main-limit}.}
\label{fig:phase-diagram}
\end{figure}

We also ask when the limiting constant remains unchanged if the
Gaussian entries are replaced by i.i.d.\ entries of mean zero
and variance one. Both the structure of nearly optimal pairs
and the methods of proof differ substantially between the
following two regimes (see Figure~\ref{fig:phase-diagram}).

\begin{enumerate}
\item \emph{Localized regime $1<\min(r,s)<2$.}
The name comes from the fact that one of the two vectors in a
nearly optimal pair can be chosen to have only a bounded number
of nonzero coordinates. Under suitable moment assumptions, we
obtain a simple variational formula for the limiting constant,
which is explicit in the Gaussian case. The proof relies on
relatively soft Gaussian comparison and concentration arguments.

\item \emph{Spin glass regime $2\leq r,s\leq\infty$.}
In this regime, after a suitable rescaling, the operator norm can be viewed as the ground state energy of a bipartite spin glass.
For Gaussian matrices, both vectors in a nearly optimal pair
can be chosen to be delocalized. Adapting the methods developed
in recent work on bipartite spin glasses~\cite{BM,CHI},
we derive a variational formula for the Gaussian limiting
constant in terms of the viscosity solution of a
Hamilton--Jacobi equation.

For $r,s>2$, we prove universality of the limiting constant
under a finite fourth moment assumption on the standardized
entries. Somewhat surprisingly, universality can fail when
exactly one of the two exponents equals $2$.

\end{enumerate}

We state our main results in Subsections~\ref{localizedregime}
and~\ref{spinglassregime} and review related work in
Subsection~\ref{relatedresult}. Following the preliminary estimates
in Section~\ref{sec2}, we treat the off-diagonal and diagonal cases
of the localized regime in Sections~\ref{sec3} and~\ref{sec4},
respectively. In the spin glass regime, Section~\ref{sec5} addresses
universality and its breakdown, while Section~\ref{sec6} derives
the Gaussian limiting constant via the Hamilton-Jacobi equation.

\medskip

\noindent\textbf{Notation.}
We write $B_r^\infty$ for the unit ball of $\ell_r$,
$1\leq r\leq\infty$, and $e_1,\ldots,e_k$ for the standard
basis of $\mathbb{R}^k$. For a random variable $a$, we set
$\|a\|_{L^p}=(\E|a|^p)^{1/p}$ for $1\leq p<\infty$ and
$\|a\|_{L^\infty}=\operatorname{ess\,sup}|a|$.

\subsection{Localized regime: $1<\min(r,s)<2$}\label{localizedregime}

For $1\leq r\leq2$ and $1<s\leq\infty$, define
\begin{equation}\label{def:Lambda}
 \Lambda_{r,s}=\sup_{x\in B_r^\infty}\|\langle a,x\rangle\|_{L^{s_*}},
\end{equation}
where $a=(a_j)_{j\geq1}$ consists of i.i.d.\ copies of $a_{11}$.
This quantity is finite if $a_{11}$ is centered and
$\E|a_{11}|^{r\vee s_*}<\infty$, see Proposition~\ref{lem:finiteness_lambda} below.

\subsubsection{The limiting constant}

\begin{theorem}\label{case:thm1:proof}
Let $1<\min(r,s)<2$. Assume $\E a_{11}=0$ and either
\begin{align}
 &\max(r,s)>2 \quad\text{and}\quad
 \E|a_{11}|^4<\infty,\quad\text{or} \label{ass1}\\
 &\max(r,s)\leq2 \quad\text{and}\quad
 \E|a_{11}|^{2\min(r_*,s_*)}<\infty. \label{ass2}
\end{align}
Then
\[
 \lim_{m,n\to\infty}
 \frac{\E\|A\|_{r\to s_*}}{\max(m^{1/s_*},n^{1/r_*})}
 =\Lambda_{\min(r,s),\max(r,s)}.
\]
\end{theorem}

 A few remarks are in position.
First, the limiting constant can be explicitly calculated in some cases. For standard Gaussian entries, the limit in
Theorem~\ref{case:thm1:proof} is simply
$\|g\|_{L^{\min(r_*,s_*)}}$, where $g\sim \mathcal{N}(0,1)$
(see Example~\ref{ex:gaussian}). When $1<r<2$ and $s=2$ (also when $1<s<2$ and $r=2$ by transposition), we have
$ \Lambda_{r,2}
 =\|a\|_{L^2}\sup_{x\in B_r^\infty}\|x\|_2=\|a\|_{L^2}$.

Theorem \ref{case:thm1:proof} also implies that  $\lim_{m\to\infty}\e\|A\|_{r\to s_*}/m^{\alpha(r,s)}=C_{r,s}(\gamma)$, which is equal to $\Lambda_{r,s}$ if $r<s$, $\gamma^{-1/r_*}\Lambda_{s,r}$ if $s<r$, and $\max(1,\gamma^{-1/r_*})\Lambda_{r,r}$ if $r=s.$ Thus, $C_{r,s}(\gamma)$ is discontinuous
across the critical line whenever $\gamma\neq1$. See Figure~\ref{fig:phase-diagram}.
Furthermore, for Gaussian matrices, the limiting operator norm is discontinuous at the spectral point $(2,2)$ since $\lim_{r\uparrow2}C_{r,r}(\gamma)
=\max(1,\gamma^{-1/2})$ and by \eqref{operatornorm2to2}, $
 C_{2,2}(\gamma)=1+\gamma^{-1/2}$

We refer to the regime $1<\min(r,s)<2$ as the localized regime 
because the proof of Theorem~\ref{case:thm1:proof} is consisted of a localization argument. More precisely, when $r<s$, for every 
$\varepsilon>0$, there exists an integer $K$ such that, for all 
sufficiently large $m,n$, one can choose a deterministic 
$x\in B_r^n$ with at most $K$ nonzero entries satisfying
$
\E\|Ax\|_{s_*}\geq (1-\varepsilon)\E\|A\|_{r\to s_*}.
$
The corresponding optimal $y\in B_s^m$ is given by a H\"older 
dual of $Ax$, i.e., $\langle Ax,y\rangle=\|Ax\|_{s_*}$. 
When $s<r$, the roles of $x$ and $y$ are reversed. 
By transposition, it therefore suffices to establish the 
off-diagonal result for $r<s$, as we do in Section~\ref{sec3}.
On the critical line $1<r=s<2$, restricting $x$ or $y$ to have
a bounded number of nonzero coordinates yields lower bounds
of the same order, with leading terms $m^{1/r_*}\Lambda_{r,r}$
and $n^{1/r_*}\Lambda_{r,r}$, respectively.  The main difficulty is to show that the larger of these two bounds is asymptotically sharp.

\begin{remark}
    Theorem~\ref{case:thm1:proof} complements the
nonasymptotic estimates of Lata{\l}a and Strzelecka
\cite{latala2025operator}. For matrices with i.i.d.\ centered
entries satisfying a regular moment-growth condition, they
showed that, for fixed $1<r,s\leq\infty$ and all sufficiently
large $m,n$,
\[
 \E\|A\|_{r\to s_*}
 \asymp m^{1/s_*}\Lambda_{r,s}^{(n)}
       +n^{1/r_*}\Lambda_{s,r}^{(m)},
 \qquad
 \Lambda_{p,q}^{(k)}
 :=\sup_{x\in B_p^k}\|\langle a,x\rangle\|_{L^{q_*}},
\]
where the implicit constants are independent of $m$ and $n$.
\end{remark}

\subsubsection{External fields on the critical line}

To prove Theorem~\ref{case:thm1:proof} on the critical line
$1<r=s<2$, we study a more general optimization problem with
external fields. Let $\xi\in\mathbb R^n$ and $\zeta\in\mathbb R^m$ have i.i.d.\
entries distributed as $\xi_0$ and $\zeta_0$, respectively.
We assume that $A$, $\xi$, and $\zeta$ are mutually independent
and consider
\[ \max_{x\in B_r^n,\,y\in B_r^m}
 \bigl(\langle Ax,y\rangle+V(x,y)\bigr),
 \qquad
 V(x,y)=\|y\|_2\langle\xi,x\rangle+\|x\|_2\langle\zeta,y\rangle.
\]
Under the spherical constraints $\|x\|_2^2=n$ and $\|y\|_2^2=m$,
the external field term $V(x,y)$ takes the more familiar linear
form $\sqrt{m}\langle\xi,x\rangle+\sqrt{n}\langle\zeta,y\rangle$.
The resulting objective function is the Hamiltonian of a bipartite
spherical spin glass with external fields. In the case of deterministic $\xi_0$ and $\zeta_0$, this model was studied in \cite{auffinger2014free,baik2020free,subag2023tap}.
See also the study of the spherical Sherrington-Kirkpatrick model with random Gaussian external fields in \cite{fyodorov2014topology,dembo2015matrix}.

For a random variable $h$ independent of $a$, define
\[ \Lambda_{r,r}^{h}=\sup_{z\in B_r^\infty}
\big\|\langle a,z\rangle+\|z\|_2h\big\|_{L^{r_*}}.\]

\begin{theorem}\label{thm1}
Let $1<r<2$. Assume that $\E a_{11}=0$,
$\E|a_{11}|^{2r_*}<\infty$, and
$\E|\xi_0|^{r_*}+\E|\zeta_0|^{r_*}<\infty$. Then
\[
\lim_{m,n\to\infty}\frac{1}{m^{1/r_*}}\E
\max_{x\in B_r^n,\,y\in B_r^m}
\bigl(\langle Ax,y\rangle+V(x,y)\bigr)
=\max\bigl ( \Lambda_{r,r}^{\zeta_0},
 \gamma^{-1/r_*}\Lambda_{r,r}^{\xi_0}\bigr).
\]
\end{theorem}
Both constants on the right-hand side are finite under the stated
moment assumptions. Indeed, by Minkowski's inequality and the
inclusion $B_r^\infty\subset B_2^\infty$, we have
$\Lambda_{r,r}^h\leq\Lambda_{r,r}+\|h\|_{L^{r_*}}$.
Setting $\xi_0=\zeta_0=0$ reduces the right-hand side to
$\max(1,\gamma^{-1/r_*})\Lambda_{r,r}$, yielding the diagonal
case of Theorem~\ref{case:thm1:proof}. For Gaussian entries, Theorem~\ref{thm1} implies the following
interpolation identity.

\begin{corollary}\label{cor:Gaussian-interpolation}
Let $1<r<2$ and suppose that the entries of $A,\xi,\zeta$ are i.i.d.\
standard Gaussian. For $t\in[0,1]$, put
$H_t(x,y)=\sqrt t\,\langle Ax,y\rangle+\sqrt{1-t}\,V(x,y)$. Then
\[
 \lim_{m,n\to\infty}\frac{1}{m^{1/r_*}}\E
 \max_{x\in B_r^n,\,y\in B_r^m}H_t(x,y)
 =\max \bigl( 1,\gamma^{-1/r_*}\bigr) \|g\|_{L^{r_*}},
 \qquad g\sim \mathcal{N}(0,1).
\]
\end{corollary}

\subsection{Spin glass regime: $2\leq r,s\leq \infty$}\label{spinglassregime}

In this special case of  $r=s=\infty$, we have  $\|A\|_{\infty\to1}
=\max_{x\in\{-1,1\}^n,\,y\in\{-1,1\}^m}\langle Ax,y\rangle$.
For i.i.d.\ standard Gaussian entries, this is, up to a
normalization, the ground state energy of the bipartite
Sherrington-Kirkpatrick (SK) model. The limiting free energy
of this model was recently characterized via a Hamilton--Jacobi
equation in \cite{BM,chen2026free}. Taking the zero-temperature
limit then yields the limiting constant for the $\infty\to1$
operator norm.

Another classical example arises when we take $r=2$ and $s=\infty$.
By duality, $\|A\|_{2\to1}^2
=\max_{y\in\{-1,1\}^m}\|A^\top y\|_2^2$, which, up to a
normalization, is the ground state energy of the Hopfield
neural network model. An analogous characterization of the
limiting free energy was recently obtained in
\cite{ali2026free} for both Gaussian and symmetric Rademacher
entries.

We now turn to the general case $2\leq r,s\leq\infty$.

\subsubsection{Exact limit for the Gaussian operator norm}\label{sub1.2.1}

The main idea is to first fix the empirical distributions
of the coordinates of $x$ and $y$ and maximize
$\langle Gx,y\rangle$ over all pairs of coordinate permutations.
We then characterize the limiting ground state energy of the resulting constrained spin glass via a Hamilton-Jacobi equation and maximize
this energy over all pairs of admissible distributions.

Let $N=n+m$, $a_N=n/N$ and $b_N=m/N$, so that
$a_N\to a=(1+\gamma)^{-1}$ and $b_N\to b=1-a$.
After rescaling, the optimization amounts to maximizing
$N^{-3/2}\langle Gx,y\rangle$ subject to
$\|x\|_r\leq n^{1/r}$ and $\|y\|_s\leq m^{1/s}$.

For an interval $I\subseteq\mathbb R$, let $\mathcal P(I)$ denote
the probability measures on $I$. Write $\mathcal P^{(2)}(\mathbb R)$
for the space of probability measures with finite second moment,
equipped with the $2$-Wasserstein distance $W_2$. Let 
$M_p(\nu)=\int |u|^p\,\nu(du)$ for $0<p<\infty$ and  define
\begin{equation}\label{eq:norm-admissible-laws}
 \mathcal A_p=
 \begin{cases}
   \{\nu\in\mathcal P^{(2)}(\mathbb R):M_p(\nu)\leq1\},
      & 2\leq p<\infty,\\
   \mathcal P([-1,1]), & p=\infty.
 \end{cases}
\end{equation}
For $z\in\mathbb R^k$, write 
\[\nu_z=k^{-1}\sum_{j=1}^k\delta_{z_j}, \quad \Sigma_k(\nu)=\{z\in\mathbb R^k:\nu_z=\nu\}. \]
Thus, $\Sigma_k(\nu_z)$ consists of all coordinate permutations of $z$. Denote $\mathcal P_k(I)=\{\nu_z:z\in I^k\}$.

For $\rho\in\mathcal P_n(\mathbb R)$ and $\eta\in\mathcal P_m(\mathbb R)$,
let
\[ \MAX_N^{\rho,\eta}(G)=\frac{1}{N^{3/2}}
\max_{x\in\Sigma_n(\rho),\,y\in\Sigma_m(\eta)}\langle Gx,y\rangle.
\]
Note that the original maximization problem can be written as
\[
 \frac{\|G\|_{r\to s_*}}{N^{3/2-1/r-1/s}}
 =a_N^{-1/r}b_N^{-1/s}
\max_{\rho\in\mathcal A_r\cap\mathcal P_n(\mathbb R),
\eta\in\mathcal A_s\cap\mathcal P_m(\mathbb R)}\MAX_N^{\rho,\eta}(G).
\]
By Proposition~\ref{prop:orbit-zero-temperature}, there exists  a
continuous functional $\mathcal E_\gamma$ on
$\mathcal P^{(2)}(\mathbb R)\times\mathcal P^{(2)}(\mathbb R)$ such that
\[ \E \MAX_N^{\rho,\eta}(G)=\mathcal E_\gamma(\rho,\eta)+o(1)
\]
uniformly over $\rho\in\mathcal P_n([-M,M])$ and
$\eta\in\mathcal P_m([-M,M])$ for each fixed $M>0$. In the original optimization problem, the maximizing empirical
distributions may depend on $G$ and their supports need not be
uniformly bounded. Nevertheless, the following theorem shows
that we may first pass to the limit and then maximize over
the admissible distributions.
\begin{theorem}\label{thm:norm-main}
Let $2\leq r,s\leq\infty$ and $\gamma\in(0,\infty)$.  We have that
\begin{equation}\label{eq:norm-main-limit}
\lim_{N\to\infty}\frac{\E\|G\|_{r\to s_*}}{N^{3/2-1/r-1/s}}
= a^{-1/r}b^{-1/s} \sup_{\rho\in\mathcal A_r,\,\eta\in\mathcal A_s}
\mathcal E_\gamma(\rho,\eta).
\end{equation}
The supremum is attained by a pair $(\rho,\eta)$ which
can be chosen so that $\rho=\mathcal N(0,1)$ whenever
$r=2$ and $\eta=\mathcal N(0,1)$ whenever $s=2$.
\end{theorem}

We now describe the Hamilton-Jacobi characterization of
$\mathcal E_\gamma$. It suffices by continuity to consider compactly
supported $\rho$ and $\eta$. For such $\rho$ and $\eta$, the limiting value of the constrained optimization problem is given by
\begin{equation}\label{eq:norm-energy-preview}
 \mathcal E_\gamma(\rho,\eta)
 =\lim_{\beta\to\infty} \Big(\frac{\beta}{2}ab\,M_2(\rho)M_2(\eta)
 -\frac{1}{\beta}f_a^{\rho,\eta}(\beta^2/2,0,0)\Big).
\end{equation}
The function $f=f_a^{\rho,\eta}$ constructed in
Subsection~\ref{sec:viscosity-existence} is a Lipschitz viscosity
solution of
\begin{equation}\label{eq:norm-HJ-preview}
 \begin{cases}
 \displaystyle
 \partial_t f(t,q)-\int_0^1
 \partial_{q_1}f(t,q)(w)\,\partial_{q_2}f(t,q)(w)\,dw=0,\\[2mm]
 f(0,q)=a\varphi^\rho(q_1)+b\varphi^\eta(q_2).
 \end{cases}
\end{equation}
Here $q=(q_1,q_2)$ consists of two nonnegative, nondecreasing,
right-continuous paths on $[0,1)$ in $L^2[0,1)$. The path
derivatives use the unweighted product $L^2$ inner product.
The functional $\varphi^\nu$ is defined in \eqref{eq:new-phi}--\eqref{psinuh}.

\begin{remark}
As we will see, the viscosity solution $f_a^{\rho,\eta}(t,q)$ is essentially the limit of the enriched free energy (see \eqref{eq:enriched-F} below) associated to the Gaussian field $\la Gx,y\ra$ with constrained empirical measures $\rho$ and $\eta$.  The closest analogues of $f_a^{\rho,\eta}(t,q)$ are the constrained 
enriched free-energy formulas in \cite[equation~(1.14)]{BM} for the Ising bipartite model and \cite[Equation~(4.3)]{CHI} for the vector spin model. Our approach of Theorem \ref{thm:norm-main} closely follows \cite{BM,CHI}.
\end{remark}

\subsubsection{Universality and non-universality}

Throughout this subsection, the entries of $A$ are i.i.d.\ with
mean zero and variance one, and $G$ is an $m\times n$ matrix with
i.i.d.\ standard Gaussian entries. Our results on universality and non-universality over the
full range $1<r,s\leq\infty$ are summarized in
Table~\ref{tab:universality} below.

\begin{theorem}[Universality inside the spin glass regime]
\label{universality:thm}
Fix $2<r,s\leq \infty.$ Assume that  $\e a_{11}=0,$ $\e a_{11}^2=1$, and $\e |a_{11}|^4<\infty.$ Then
\[ \lim_{m,n\to\infty}
 \frac{\E\|A\|_{r\to s_*}-\E\|G\|_{r\to s_*}}
      {m^{3/2-1/r-1/s}}=0.
\]
\end{theorem} 

Carmona and Hu~\cite{carmona2006universality} proved universality
of the free energy for the Sherrington--Kirkpatrick model.
Genovese~\cite{genovese2012universality} obtained a similar result
for a bipartite model with bounded spins. In both works, the underlying measures on the spin configuration spaces are product measures.
The more challenging case of spherical models was treated only recently
by Sawhney and Sellke~\cite{sawhney2024free}. While their approach uses sophisticated truncation arguments and is likely sufficient to handle our case, our treatment of Theorem~\ref{universality:thm} is considerably simpler. The key step in our proof is a reduction to delocalized vectors
(Proposition~\ref{thm2}). Using the operator norm estimates
in~\cite{latala2005some,latala2025operator,latala2026Gaussian},
we show that for every $\varepsilon>0$ there exists $K$ such
that restricting the optimization to vectors satisfying
$\|x\|_\infty\leq Kn^{-1/r}$ and $\|y\|_\infty\leq Km^{-1/s}$
yields a $(1-\varepsilon)$-approximation to the expected
maximum for all sufficiently large $m,n$.

Under the standard fourth moment assumption $\E|a_{11}|^4<\infty$,
the classical result of Yin, Bai and Krishnaiah~\cite{YinBaiKrishnaiah1988} yields
\begin{equation}\label{operatornorm2to2}
 \frac{\E\|A\|_{2\to2}}{\sqrt m}\to  1+\gamma^{-1/2}.
\end{equation}
In view of Theorem~\ref{universality:thm} and
\eqref{operatornorm2to2}, one might expect universality to
hold throughout the spin glass regime. However, when $r=2<s$,
even a single column of $A$ has $\ell_{s_*}$-norm of the
same order as $\|G\|_{2\to s_*}$. More generally, restricting
$x$ to finitely supported vectors and applying the law of
large numbers produces a lower bound for $A$, while Chevet's
inequality yields a comparable upper bound for $G$:
\[
 \liminf_{m,n\to\infty}
 \frac{\E\|A\|_{2\to s_*}}{m^{1/s_*}}
 \geq \Lambda_{2,s},
 \qquad
 \limsup_{m,n\to\infty}
 \frac{\E\|G\|_{2\to s_*}}{m^{1/s_*}}
 \leq \|g\|_{L^{s_*}}+\gamma^{-1/2}.
\]
Thus, the localized contribution alone can exceed the
Gaussian limiting constant, leading to a failure of
universality.

\begin{theorem}[Non-universality on the boundary]
\label{thm:univ_fail}
Let $r=2<s\leq\infty$ and set
$\Delta=\Lambda_{2,s}-\|g\|_{L^{s_*}}$, where $g\sim \mathcal{N}(0,1)$.
If $\Delta>\gamma^{-1/2}$, then
\begin{equation}\label{thm:univ_fail:eq3}
 \liminf_{m,n\to\infty}
 \frac{\E\|A\|_{2\to s_*}-\E\|G\|_{2\to s_*}}
      {m^{1/s_*}}
 \geq\Delta-\gamma^{-1/2}>0.
\end{equation}
\end{theorem}

\begin{remark}\label{eq:Lambda_lb}
 Here, by taking $x=e_1,$ obviously we have $\Lambda_{2,s}\geq \|a_1\|_{L^{s_*}}$. Also, by taking $x=(1,\ldots,1)/\sqrt{n}$ and noting that $|\sum_{j=1}^na_j/\sqrt{n}|^{s_*}$ is uniformly integrable since $s_*<2,$ we can apply the central limit theorem to show that  $\Lambda_{2,s}\geq \|g\|_{L^{s_*}}.$ These readily give that when $2<s\leq \infty,$
    $$\Lambda_{2,s}\geq \max(\|a_1\|_{L^{s_*}},\|g\|_{L^{s_*}}).$$
\end{remark}

\begin{example}\label{example1}
    Let $r=2$ and $s = \infty$ and $a_{11}$ be symmetric Rademacher. Note that $\|a_1\|_{L^{s_*}}=1>\|g\|_{L^{s_*}} = \sqrt{2/\pi}$ since $s_*=1$. Hence, non-universality \eqref{thm:univ_fail:eq3} holds whenever $\gamma>(1-\sqrt{2/\pi})^{-2} .$ 
    \end{example}

\begin{example}[Perceptron and Hopfield neural network models]
Suppose that $a_{11}$ has compact support.
Let $2\leq r\leq\infty$, $s=\infty$, and $f_r(u)=|u|^{r_*}$.
By duality, the normalized ground state energy of the corresponding
perceptron model is given by
\begin{equation}\label{gse:perceptron}
 \frac1m\max_{y\in\{-1,1\}^m} H_{m,n}^{f_r,A}(y)
 =\Bigl(\frac{\|A\|_{r\to1}}{m^{3/2-1/r}}\Bigr)^{r_*},
 \quad
 H_{m,n}^{f_r,A}(y)=
 \sum_{j=1}^n f_r\Bigl(\frac{(A^\top y)_j}{\sqrt m}\Bigr),
 y \in \{-1, 1\}^m.
\end{equation}
For $2<r\leq\infty$, combining \eqref{gse:perceptron} with
Theorems~\ref{thm:norm-main} and~\ref{universality:thm} and
the concentration estimate in Subsection~\ref{sec:perceptron},
we obtain
\[ \lim_{m,n\to\infty}\frac1m
 \max_{y\in\{-1,1\}^m} H_{m,n}^{f_r,A}(y)
 = C_{r,\infty}(\gamma)^{r_*}
 \qquad\text{almost surely}.
\]
For $r=2$, we recover the Hopfield model. By
Example~\ref{example1}, universality fails for symmetric
Rademacher entries whenever $\gamma>(1-\sqrt{2/\pi})^{-2}$.
A similar failure of universality for the free energy was
observed in~\cite{ali2026free}.
\end{example}

\begin{remark}\rm
One can consider more general perceptron model by replacing $f_r$ in $H_{m,n}^{f_r,A}$ with $f$ an arbitrary measurable function defined on $\mathbb{R}.$ When $f\in C^3(\mathbb{R})$ and $$\max(\|f'\|_\infty,\|f''\|_\infty,\|f^{'''}\|_\infty)<\infty,$$ a standard interpolation argument (see, e.g., \cite{carmona2006universality}) ensures that the ground state energy associated to this perceptron model is universal in disorder for any $\gamma>0$ if $a_{11}$ has zero mean, unit variance, and finite third moment. Notice that in the case of the Hopfield model, $f(u)=u^2$ does not satisfy the
bounded-derivative assumption.
\end{remark}

\begin{table}[htbp]
\centering
\small
\setlength{\tabcolsep}{3pt}
\renewcommand{\arraystretch}{1.5}
\begin{tabular*}{\linewidth}{@{\extracolsep{\fill}}c|ccc@{}}
\hline
$s\backslash r$ & $1<r<2$ & $r=2$ & $2<r\leq\infty$ \\
\hline
$2<s\leq\infty$
 & Non-universality$^{[1]}$
 & Non-universality if $\Delta>\gamma^{-1/2}$
 & Universality$^{[1]}$ \\
$s=2$
 & Universality$^{[2]}$
 & Universality$^{[1]}$
 & Non-universality if $\Delta>\gamma^{1/2}$ \\
$1<s<2$
 & Non-universality$^{[2]}$
 & Universality$^{[2]}$
 & Non-universality$^{[1]}$ \\
\hline
\end{tabular*}

\smallskip
{\footnotesize
\emph{Additional moment assumptions.}\quad
$^{[1]}\,\mathbb E|a_{11}|^4<\infty,$ \quad
$^{[2]}\,\mathbb E|a_{11}|^{2\min(r_*,s_*)}<\infty$\par}

\caption{Universality of the limiting constant  of normalized $\mathbb E\|A\|_{r\to s_*}$ for i.i.d.\ centered entries of unit variance and $m/n\to\gamma\in(0,\infty)$.
Here $\Delta=\Lambda_{2,p}-\|g\|_{L^{p_*}}$, where $p=\max(r,s)$ and $g\sim N(0,1)$.}
\label{tab:universality}
\end{table}
\subsection{Related results}\label{relatedresult}
\noindent\textbf{$\ell_r$-Grothendieck problem.}
A closely related line of work concerns the exact asymptotics
of the so-called $\ell_r$-Grothendieck problem,  
$\max_{x\in B_r^n}\langle Ax,x\rangle$. This can be viewed as
a symmetric version of our problem, obtained by taking $m=n$
and $r=s$ and imposing the additional constraint $x=y$.
For a matrix $A$ with i.i.d.\ standard Gaussian entries, we
studied the limiting behavior of this quantity in
\cite{chen2023gaussianGrothendieck}.
Our results exhibit a sharp phase transition at $r=2$.
For $1<r<2$, the optimal value is asymptotically achieved by
a mixture of a coordinate vector $e_i$ and the H\"older dual
of $(A+A^\top)e_i$ with respect to the $\ell_r$ norm. For $2<r<\infty$, we obtained a variational representation of
the limiting value in terms of the ground state energy of a
spherical model with a single-site potential. This in turn led
to a Parisi-type formula for the $\ell_r$-Gaussian-Grothendieck
problem. Universality in this regime was subsequently
established in \cite{sawhney2024free}.
See \cite{dominguez2022gaussianGrothendieck} for an extension
of the $\ell_r$-Grothendieck problem to vector spins.

For a class of symmetric random matrices with nonnegative entries,
 \cite{dhara2024} established asymptotic
normality of the appropriately centered and scaled $r$-to-$s_*$ norm
for $1<s_*\leq r<\infty$. In the heavy-tailed setting, 
\cite{ramanan2024levyGrothendieck} studied the
$\ell_r$-L\'evy--Grothendieck problem and $r\to s_*$ norms of symmetric
L\'evy matrices.

\medskip
\noindent\textbf{Nonasymptotic estimates.}
Early estimates for the operator norms of random matrices with
independent bounded entries were obtained in
\cite{bennett1975norms,bennett1977schur}.  For Gaussian
matrices with an inhomogeneous variance profile,  \cite{guedon2017expectation} obtained estimates in the range
$1\leq r\leq2\leq s_*\leq\infty$ and conjectured a dimension-free
two-sided estimate, subsequently proved in
\cite{latala2026Gaussian}. More general estimates, covering all
pairs of exponents and optimal up to logarithmic factors, were
established in \cite{adamczak2024norms}. More recently, Pellegrino
and Teixeira~\cite{pellegrino2026adamczak} settled the conjecture
of \cite{adamczak2024norms} for the full range of exponents.
For related results on the spectral norm, see
\cite{seginer2000expected,latala2005some,bandeira2016sharp,
vanhandel2017spectral,latala2018dimension}. In a related direction, Chevet-type estimates for random matrices
with i.i.d.\ subexponential Weibull entries were established in
\cite{latala2024chevet}.

\subsection{Statement of AI usage}

All results in this paper except Theorem \ref{thm:norm-main} were completed before August 2026 without AI usage. At that time, it remained unclear to us on how to tackle the exact limit of the Gaussian operator norm in the spin glass regime. In October 2026, two papers \cite{BM,CHI} were released on arXiv at the same date, in which, by means of the Hamilton-Jacobi framework, the former handled the limiting free energy in the Ising bipartite model, while the latter achieved analogous result in the setting of the vector spin glass models. It then became clear to us that \cite{BM,CHI} together have contained necessary ingredients to establish Theorem \ref{thm:norm-main} after some modifications, so we decided to include this together with the other results of the paper. While ChatGPT was used to generate an initial skeleton of the main proof to speed up the writing process, the proof has since been thoroughly rewritten, clarified, and supplemented with details by the authors, with the goal of highlighting the critical ingredients while making the exposition more accessible.

\section{Preliminaries for the localized regime}\label{sec2}

\subsection{Chevet's inequality}
 For any nonempty $K\subset \mathbb{R}^k,$ denote the Gaussian width of $K$ by $w(K)=\e\sup_{x\in K}\la g,x\ra$, where $g_k$ is $k$-dimensional standard Gaussian. Set the radius of $K$ as $r(K)=\sup_{x\in K}\|x\|_2$. Suppose that the entries of $A$ are independent, centered, and $\sigma^2$-subGaussian. The Chevet inequality (see, e.g., Theorem 8.7.1 in \cite{vershynin2009high}) states that there exists a universal constant $M>0$, independent of
$m,n\geq1$ and $\sigma$, such that, for any nonempty subsets
$S\subset\mathbb R^n$ and $T\subset\mathbb R^m$,
		\begin{align}\label{chevetineq}
			\e\sup_{x\in S,y\in T}\la Ax,y\ra\leq M\sigma\bigl(w(S)r(T)+w(T)r(S)\bigr).
		\end{align}
   In particular, when $a_{11}$ is standard Gaussian, \eqref{chevetineq} holds with $M=\sigma=1$. The following will be of great use throught the remainder of this paper:  \begin{align}\label{radius}
        r(B_r^k)=\left\{
        \begin{array}{ll}
        1,&\mbox{if $1\leq r\leq 2$},\\
        k^{\frac{1}{r_*}-\frac{1}{2}},&\mbox{if $2< r\leq \infty$}
\end{array}\right.
    \end{align}
    and for $g$ and $g_m$ being $1$- and $k$-dimensional standard Gaussian,
    \begin{align}\label{Gaussianwidth}
    w(B_r^k)=\e \|g_k\|_{L^{r_*}}=\left\{
    \begin{array}{ll}
        \|g\|_{L^{r_*}}k^{1/r_*}+O(k^{1/r_*-1}),&\mbox{if $1<r<\infty$},\\
        k\|g\|_{L^1},&\mbox{if $r=\infty$}.
    \end{array}
    \right.
	\end{align}
    See \cite[Theorem 3.5.4]{embrechts2013modelling} and \cite[Proposition 3]{biau2015high}.
   
\subsection{Radius and width estimates}

 For any $k\geq 1,$ $\epsilon>0$, and $a\in (1,\infty),$ define
	\begin{align}
		\begin{split}\label{add:eq1}
			D_{a,\epsilon}^k &=B_a^k\cap \{x\in \mathbb{R}^k :\|x\|_\infty\leq \epsilon\},\\
			L_{a,\epsilon}^k&=B_a^k \cap \{x\in \mathbb{R}^k :\forall i,\,\,|x_i|\neq 0\Rightarrow |x_i|>\epsilon\}.
		\end{split}
	\end{align}

	\begin{lemma}
		\label{add:lem2}
		Let $1<a\leq 2,\epsilon>0,$ and $k\geq 1.$  We have that
		\begin{align}
			\label{add:lem2:eq1}w(D_{a,\epsilon}^k)&\leq Ck^{1/a_*},\\
			\label{add:lem2:eq2}w(L_{a,\epsilon}^k)&\leq \epsilon^{1-a}\sqrt{2\ln (e k)},\\
			\label{add:lem2:eq3}r(D_{a,\epsilon}^k)&\leq \epsilon^{1-a/2},\\
			\label{add:lem2:eq4}r(L_{a,\epsilon}^k)&\leq 1,
		\end{align}
		where $C$ is a constant depending only on $a.$
	\end{lemma}
	
	\begin{proof}
		\eqref{add:lem2:eq1} holds since $w(D_{a,\epsilon}^k)\leq w(B_a^k)\leq Ck^{1/a^*}$ by using \eqref{Gaussianwidth}. Next, for \eqref{add:lem2:eq2}, note that if $x\in L_{a,\epsilon}^k,$ then $\|x\|_0\leq \epsilon^{-a},$ which holds since $\|x\|_0\epsilon^a\leq \|x\|_a^a\leq 1.$ Now since for any subset $I$ of $\{1,2,\ldots, k\}$, $$
		\max_{\|x\|_a\leq 1:\mbox{\footnotesize supp}(x)=I}\la g,x\ra=\Bigl(\sum_{i\in I}|g_i|^{a_*}\Bigr)^{1/a_*},
		$$ 
		it follows  that
		\begin{align*}
			w(L_{a,\epsilon}^k)&\le\e\max_{I\subset [k]:|I|\leq \epsilon^{-a}}\Bigl(\sum_{i\in I}|g_i|^{a_*}\Bigr)^{1/a_*}\leq \epsilon^{-a/a_*}\e\max_{i\in [k]}|g_i|\\
            &\leq \epsilon^{-a/a_*}\sqrt{2\ln (e k)}=\epsilon^{1-a}\sqrt{2\ln (e k)}.
		\end{align*}
		For \eqref{add:lem2:eq3}, it holds by noting that the assumption $1<a\leq 2$ yields that $$
		\sum_{i=1}^k |x_i|^2=\sum_{i=1}^k |x_i|^{2-a}|x_i|^a\leq \epsilon^{2-a}\sum_{i=1}^k |x_i|^a\leq \epsilon^{2-a},\,\,\forall x\in D_{a,\epsilon}^k.
		$$ Finally, for \eqref{add:lem2:eq4}, we simply bound $r(L_{a,\epsilon}^k)\leq r(B_{a}^k)=1$ by using \eqref{radius}.
	\end{proof}

\subsection{Properties of the variational constant $\Lambda_{r,s}$}\label{subsec:Lambda_properties}

In this subsection, we collect some properties of the variational
constant $\Lambda_{r,s}$ defined in \eqref{def:Lambda} for
$1\leq r\leq2$ and $1<s\leq\infty$.

\begin{prop}
\label{lem:finiteness_lambda}
Let $1\leq r\leq2$ and $1<s\leq\infty$.  Suppose that
$\E a_1=0$ and $\E|a_1|^{\,r\vee s_*}<\infty.$
\begin{enumerate}
    \item For every $x\in B_r^\infty$, the series
$\sum_{j\geq1}x_ja_j$ converges in $L^{s_*}$ and there exists a constant $C_{r,s}$ independent of $a_1$ such that
\begin{align}\label{Lambda:lem1:eq1}
\|a_1\|_{L^{s_*}}
\leq
\Lambda_{r,s}
\leq
C_{r,s}\|a_1\|_{L^{r\vee s_*}}
<\infty.
\end{align}
\item Assume additionally $r\leq s_*\leq2.$
If $a_1$ is symmetric, then
\[
\Lambda_{r,s}=\|a_1\|_{L^{s_*}}
\]
and the 
optimizers in $\Lambda_{r,s}$ are only the vectors $(\pm e_j)_{j\geq 1}$ if $r<s_*$ and $a_1\not\equiv0$.
\end{enumerate}

\end{prop}

\begin{proof}
We first prove the finiteness assertion. Suppose that $s_*\leq2$ and
take $p=r\vee s_*\le 2.$
For every finitely supported $x$, monotonicity of $L^p$ norms and the
von Bahr-Esseen inequality \cite{von1965inequalities} give
\begin{align}\label{BE:eq1}
\Big\|\sum_jx_ja_j\Big\|_{L^{s_*}}
\leq
\Big\|\sum_jx_ja_j\Big\|_{L^p} \leq
2^{1/p}\|a_1\|_{L^p}\|x\|_p \le
2^{1/p}\|a_1\|_{L^p}\|x\|_r.
\end{align}
Applying the same estimate to the tails of the series shows that its
partial sums form a Cauchy sequence in $L^{s_*}$ for every
$x\in\ell_r$. Hence $\sum_{j}x_ja_j$ converges in $L^{s_*}.$
Next, suppose that $s_*>2$. Then $r\leq 2<s_*$ and
by Rosenthal's inequality \cite[Theorem~3.9.1]{gut2005probability},
\begin{align*}
\Big\|\sum_jx_ja_j\Big\|_{L^{s_*}} \leq
C_{s_*}
\big(
\|a_1\|_{L^2}\|x\|_2
+
\|a_1\|_{L^{s_*}}\|x\|_{s_*}
\big) \leq
2C_{s_*}\|a_1\|_{L^{s_*}}\|x\|_r,
\end{align*}
where $C_{s_*}$ is a constant independent of $x$ and $a_1.$
Applying this estimate to the tails again implies the convergence of $\sum_{j\geq 1}x_ja_j$ in
$L^{s_*}$. Letting $C_{r,s}=\max(2^{1/p},2C_{s_*}),$ we have the bound $\Lambda_{r,s}\leq C_{r,s}\|a_1\|_{L^{r\vee s_*}}.$ The bound $\|a_1\|_{L^{s_*}}$ follows by taking $x=e_1$. Hence, the first item of this lemma holds.

Next, we prove the second item. Assume
$r\leq s_*\leq2$ and $a_1$ is symmetric. Then the factor $2$ in the von Bahr--Esseen
inequality can be replaced by $1$ so that \eqref{BE:eq1} is revised as
\[
\Big\|\sum_{j\geq1}x_ja_j\Big\|_{L^{s_*}}
\leq
\|a_1\|_{L^{s_*}}\|x\|_{s_*}
\leq
\|a_1\|_{L^{s_*}},
\]
which readily implies that $\Lambda_{r,s}=\|a_1\|_{L^{s_*}}.$ Finally, suppose that $r<s_*$ and $a_1\not\equiv0$. If
$x\in B_r^\infty$ is a maximizer, then the preceding bounds imply
$\|x\|_{s_*}=1$. Since $r<s_*$ and $\|x\|_r\leq1$, this is possible
only when $x=\pm e_j$ for some $j\geq1$.
\end{proof}

\begin{example}[Sparse symmetric Rademacher]
    \rm From Proposition \ref{lem:finiteness_lambda}, for $1\leq r\leq s_*\leq 2,$ $\Lambda_{r,s}=\|a_1\|_{L^{s_*}}$ if $a_1$ is symmetric. This statement however is not always true if $1\leq s_*<r\leq 2.$ To see this, let $a_{1}$ be a sparse Rademacher random variable, i.e., $\p(a_{1}=0)=1-q$ and $\p(a_{1}=\pm 1)=q/2$ for some $0<q<1.$ Note that  for any $0\leq v\leq 2^{-1/r},$
    \begin{align*}
    \Lambda_{r,s}^{s_*}\geq \e\bigl[|a_{1}(1-v^r)^{1/r}+a_2v|^{s_*}\bigr]=f(v^r),
    \end{align*}
    where for $0\leq u\leq 1/2,$
    \begin{align*}
        f(u)&:=q(1-q)\bigl((1-u)^{s_*/r}+u^{s_*/r}\bigr)+\frac{q^2}{2}\bigl(((1-u)^{1/r}+u^{1/r})^{s_*}+((1-u)^{1/r}-u^{1/r})^{s_*}\bigr).
    \end{align*}
By a direct computation, 
\begin{align*}
f'(u) &= \frac{s_*}{r} \Bigl[ q(1-q) \Bigl(
u^{s_*/r-1} -(1-u)^{s_*/r-1}\Bigr) \\
& +\frac{q^2}{2} u^{1/r-1} \Bigl(
\bigl((1-u)^{1/r}+u^{1/r}\bigr)^{s_*-1} -
\bigl((1-u)^{1/r}-u^{1/r}\bigr)^{s_*-1}\Bigr)
\\
&\quad
-\frac{q^2}{2}
(1-u)^{1/r-1}
\Bigl(
\bigl((1-u)^{1/r}+u^{1/r}\bigr)^{s_*-1}
+
\bigl((1-u)^{1/r}-u^{1/r}\bigr)^{s_*-1}
\Bigr)
\Bigr]
\end{align*}
and 
    \begin{align*}
      \lim_{u\downarrow 0}  u^{1-s_*/r}f'(u)=\frac{s_*}{r}q(1-q)>0.
    \end{align*}
    This  implies that $\Lambda_{r,s}^{s_*}\geq f(v^r)>f(0)=q=\e|a_{1}|^{s_*}$ whenever $v$ is small enough and thus, $\Lambda_{r,s}>\|a_1\|_{L^{s_*}}.$
\end{example}

\begin{prop}\label{case1:prop2}
    Let $1 \leq r\leq 2\leq s\leq \infty.$ Assume that
    \begin{align}\label{case1:prop2:eq1}
    (\e |\la a,x\ra|^{s_*})^{1/s_*}\leq \|a_{11}\|_{L^{s_*}}\|x\|_2,\,\,\forall x\in B_r^\infty.
    \end{align}
    Then $\Lambda_{r,s}=\|a_{11}\|_{L^{s_*}}$ and if $1\leq r<2$ and $a_{11} \not \equiv 0$, then  the optimizers of $\Lambda_{r,s}$ are only the corner vectors $x=\pm e_j$ for some $j\geq 1.$
\end{prop}

\begin{proof}
Since $\|x\|_2\leq \|x\|_r \leq 1$, by \eqref{case1:prop2:eq1} and the lower inequality of \eqref{Lambda:lem1:eq1}, $\Lambda_{r,s} =\|a_{11}\|_{L^{s_*}}$. 
Next, assume $r<2$ and $a_{11}\not\equiv 0.$ If $x\in B_r^\infty$ is an optimizer of $\Lambda_{r,s}$, then $\|x\|_2=\|x\|_r=1$ and this happens if and only if $x=\pm e_j$ for some $j\geq1$. 
\end{proof}

The following are two examples of \eqref{case1:prop2:eq1}.

\begin{example}[Gaussian]\label{ex:gaussian}
Let $1\leq r\leq2$ and $1<s\leq\infty$. If $a_{11}$ is
standard Gaussian, then
$\langle a,x\rangle\stackrel{d}{=}\|x\|_2a_{11}$. Hence,
\[
 \Lambda_{r,s}
 =\sup_{x\in B_r^\infty}\|x\|_2\|a_{11}\|_{L^{s_*}}
 =\|a_{11}\|_{L^{s_*}}.
\]
For $r<2$, the only maximizers are $\pm e_j$, while for
$r=2$, every unit vector in $\ell_2$ is a maximizer.
\end{example}

\begin{example}[Symmetric Rademacher]
 Let $1\leq r\leq 2$ and $a_{11}$ be symmetric Rademacher. Then
 \begin{align*}
\Lambda_{r,s} =\|a_{11}\|_{L^{s_*}},&\,\,\mbox{if $2\leq s\leq \infty$},\\
\Lambda_{r,s}  >  \|a_{11}\|_{L^{s_*}},&\,\,\mbox{if $s<r$}.
\end{align*}
    The first statement is valid since \eqref{case1:prop2:eq1} holds due to
\begin{align*}
         (\e |\la a,x\ra|^{s_*})^{1/s_*}&\leq  (\e |\la a,x\ra|^{2})^{1/2}=\|a_{11}\|_{L^2}\|x\|_2=\|a_{11}\|_{L^{s_*}}\|x\|_2
\end{align*}
    for any $x\in B_r^\infty$ and Proposition \ref{case1:prop2}. For the second assertion, it can be seen by noting that
$x:=2^{-1/r}(e_1+e_2)\in B_r^\infty$
and 
\[ \E[|\la a,x\ra|^{s_*}]^{1/s_*} =
2^{-1/r}\|a_1+a_2\|_{L^{s_*}}
= 2^{-1/r}\big( 2^{-1} \cdot 2^{s_*}\big)^{1/s_*}
= 2^{1-\frac1r-\frac1{s_*}}>1=\|a_1\|_{L^{s_*}}.
\]
\end{example}

The next proposition concerns the discontinuity of the limiting
constant at $(2,2)$ when $\gamma=1$. For $1<r,s<2$, under the
assumptions of Theorem~\ref{case:thm1:proof}, this constant is
$\Lambda_{\min(r,s),\max(r,s)}$. At $(2,2)$ it equals $2$ for
standardized entries with a finite fourth moment, by
\eqref{operatornorm2to2}.

\begin{prop}\label{lem:limit_Lambda_r2}
Assume that $\gamma=1.$ Let $(a_j)_{j\geq 1}$ be i.i.d.\ random variables with mean zero, variance one, and $ \e | a_1|^4 < \infty.$ Then 
\[ \lim_{(r,s)\uparrow(2,2)}
\Lambda_{r,s} = 1.\]
Consequently, if, in addition, $\E|a_1|^{4+\delta}<\infty$ for some $\delta>0$, the expected normalized operator norm at $(2,2)$ is discontinuous when approached from the lower-left quadrant. 
\end{prop}

\begin{proof}
     For $z \in B_r^\infty$, let $X_z = \sum_{j=1}^\infty z_j a_j.$ Then $\| X_z\|_{L^2}  = \|z\|_2 \le \|z\|_r  \le 1.$ Also, writing $\mu_4=\mathbb E a_1^4$,
\[ \e X_z^4 = 3 \Big ( \sum_{j=1}^\infty z_j^2 \Big)^2 + (\mu_4 -3) \sum_{j=1}^\infty z_j^4 \le C \|z\|_2^4 \le C, \]
where $C = \max( \mu_4, 3).$  Fix $1< s < 2$ close enough to $2$ such that $s_* \in (2, 4).$ By H\"older's inequality, 
\[ \|X_z\|_{L^{s_*}} \le \| X_z\|^{1-\theta_{s_*}}_{L^2}  \| X_z\|^{\theta_{s_*}}_{L^4}, \quad \text{ where } \theta_{s_*} = 2 - \frac{4}{s_*} \in (0, 1).  \]
Taking the supremum over $z \in B_r^\infty$ and applying the  bounds on the second and fourth moment of $X_z$, we obtain that
\[ \Lambda_{r, s} \le C^{\theta_{s_*}/4}.  \]
Since $\theta_{s_*} \to 0 $ as $s \to 2-, $ we have
\[ \limsup_{(r,s)\uparrow(2,2)}\Lambda_{r, s} \le 1. \]
For the reverse inequality, take $z=e_1$, which yields $\Lambda_{r,s}\geq\|a_1\|_{L^{s_*}}.$ 
Since $s_*\to2$ as $s\uparrow2$ and $\E|a_1|^4<\infty$,
\[
\liminf_{(r,s)\uparrow(2,2)}
\Lambda_{r,s}
\geq
\|a_1\|_{L^2}
=
1.
\]
The proof of the proposition follows.
\end{proof}

\subsection{Truncation and reduction to bounded entries}

For any $D>0$, let $a_{ij}^D:=a_{ij}\mathbbm{1}(|a_{ij}|\le D)$ and $a_{j}^D:=a_{j}\mathbbm{1}( |a_{j}| \le D)$. Define their centered versions as 
\begin{align*}
\widetilde a_{ij}^D
:= a^D_{ij} - \e\bigl[a^D_{ij}\bigr], \qquad 
\widetilde a_j^D
:= a_j^D -\e [ a_j^D ].
\end{align*}
Let $\widetilde A^D=(\widetilde a_{ij}^D)_{1\leq i\leq m, 1\leq j\leq n}$ and $\widetilde a^D=(\widetilde a_j^D)_{j\geq 1}$.
  
\begin{lemma}\label{truncation}
Let $a_{11}$ be centered. If either 
\begin{align}\label{ass3}
\mbox{$1\leq r\leq 2\leq s$ and $\|a_{11}\|_{L^4}<\infty$}
\end{align}
or
\begin{align}\label{ass4}
\mbox{$1\leq r\leq s\leq 2$ and $\|a_{11}\|_{L^{2s_*}}<\infty$}
\end{align}
then we have
\begin{align*}
\limsup_{D\to\infty}\limsup_{m\to\infty}\frac{1}{m^{1/s_*}}\e\sup_{x\in B_r^n,y\in B_s^m}|\la (A-\widetilde A^D)x,y\ra|=0
\end{align*}
and
\begin{align*}
\limsup_{D\to\infty}\sup_{x\in B_r^\infty} \|\la a-\widetilde a^D,x\ra\|_{L^{s_*}}=0.
\end{align*}
\end{lemma}
    \begin{proof}
    First of all, we assume that \eqref{ass3} holds.
       Note that $1\leq r,s_*\leq 2$. Using the Jensen inequality and $r(B_r^\infty)=1,$
        \begin{align*}
            \sup_{x\in B_r^\infty}\e \bigl[|\la (a-\widetilde a^D),x\ra|^{s_*}\bigr]^{1/s_*}&\leq \sup_{x\in B_r^\infty}\e\bigl[|\la (a-\widetilde a^D),x\ra|^{2}\bigr]^{1/2}\\
            &=\|a_1-\widetilde a_1^D\|_{L^2}\sup_{x\in B_r^\infty}\|x\|_2=\|a_1-\widetilde a_1^D\|_{L^2}.
        \end{align*}
        On the other hand, since $B_r^n \subset B_2^n$ and $r(B_s^m)=m^{1/s_*-1/2}$, we have
        \begin{align*}
         \sup_{x\in B_r^n,y\in B_s^m}  |\la (A-\widetilde A^D)x,y\ra|&\leq  \sup_{x\in B_2^n}  \|(A-\widetilde A^D)x\|_2\cdot \sup_{y\in B_s^m}\|y\|_2=m^{1/s_*-1/2}\|A-\widetilde A^D\|_{2\to 2},
        \end{align*}
        Here by using Latala's inequality \cite[Theorem 1]{latala2005some}, there exists  a universal constant $C>0$ such that
        \begin{align*}
            \e \|A-\widetilde A^D\|_{2\to 2}&\leq C\bigl(\sqrt{m}\|a_{11}-\widetilde a_{11}^D\|_{L^2}+\sqrt{n}\|a_{11}-\widetilde a_{11}^D\|_{L^2}+(mn)^{1/4}\|a_{11}-\widetilde a_{11}^D\|_{L^4}\bigr),
        \end{align*}
        which implies that
        \begin{align*}
            \e \sup_{x\in B_r^n,y\in B_s^m}  |\la (A-\widetilde A^D)x,y\ra|&\leq  C'm^{1/s_*}\|a_{11}-\widetilde a_{11}^D\|_{L^4},
        \end{align*}
        for some constant $C'$, independent of $m, n,$ and $D$. Finally, since $\e a_{11}=0$,
\begin{align*}
a_{11}-\widetilde a_{11}^D
&= a_{11}I(|a_{11}|>D) - \e\bigl[ a_{11}\mathbbm{1}(|a_{11}|>D)\bigr].
\end{align*}
Consequently, for $p=2,4$,
\begin{align*}
\|a_{11}-\widetilde a_{11}^D\|_{L^p}
&\leq
2\left\|
a_{11}\mathbbm{1}(|a_{11}|>D)
\right\|_{L^p} \to 0,
\end{align*}
as $D\to\infty$ and our limits hold under \eqref{ass3}.

Next, we assume that \eqref{ass4} holds.  If $s=1$, the entries are bounded and
both assertions are immediate. For $1<s\leq2$, write
$B=A-\widetilde A^D$ and $b=a_{11}-\widetilde a_{11}^D$.
Since $B_r^n\subseteq B_s^n$, we may apply
\cite[Corollary~14]{latala2026Gaussian} with $(p,q)=(s,s_*)$ to obtain
\begin{align*}
\E\|B\|_{r\to s_*}
&\leq \E\|B\|_{s\to s_*}\\
&\leq C_s\Bigl((m^{1/s_*}+n^{1/s_*})\|b\|_{L^{s_*}}
       +(mn)^{1/(2s_*)}\|b\|_{L^{2s_*}}\Bigr)\\
&\leq C_{s,\gamma}m^{1/s_*}\|b\|_{L^{2s_*}},
\end{align*}
where the last inequality holds for all sufficiently large $m,n$
since $m/n\to\gamma$. Moreover, since $r\leq2\leq s_*$, it follows from 
\eqref{Lambda:lem1:eq1} 
\[ \sup_{x\in B_r^\infty}
 \|\la a-\widetilde a^D,x\ra\|_{L^{s_*}}
 \leq C_{r,s}\|b\|_{L^{s_*}}.
\]
Both limits follow from
\[ \|b\|_{L^{2s_*}}
 \leq 2\|a_{11}\mathbbm{1}_{\{|a_{11}|>D\}}\|_{L^{2s_*}}
 \to  0 \ \text{ as }D\to\infty.
\]
\end{proof}

 \section{Proof of Theorem \ref{case:thm1:proof}}\label{sec3}
    
    \subsection{Proof of Theorem \ref{case:thm1:proof} assuming \eqref{ass1}}
    From Lemma \ref{truncation} under \eqref{ass3}, it suffices to assume that the entries of $A$ have mean zero and are compactly supported. For any $x\in B_a^k$, we decompose $x=x^o+x^\dagger$ with $x^o\in D_{a,\epsilon}^k $ and $x^\dagger\in L_{a,\epsilon}^k $ by setting for each $i$, 
	\begin{align*}
		x_i^o :=x_i\mathbbm{1}(|x_i|\leq \epsilon), \qquad 
		x_i^\dagger :=x_i\mathbbm{1}(|x_i|>\epsilon).
	\end{align*}
    From this,
    \begin{align}\label{case1:thm1:eq1}
        &\Bigl|\e\max_{x\in B_r^n,y\in B_s^m}\la Ax,y\ra- \e\max_{x\in B_r^n,y\in B_s^m}\la Ax^\dagger,y\ra\Bigr|\leq \e \max_{x\in D_{r,\epsilon}^n,y\in B_s^m}\la Ax,y\ra,
    \end{align}
    where the right-hand side can be controlled by using Lemma \ref{add:lem2} and noting $1<r<2<s\leq \infty$,
    \begin{align*}
        \e \max_{x\in D_{r,\epsilon}^n,y\in B_{s}^m}\la Ax,y\ra&\leq K\bigl(r(D_{r,\epsilon}^n)w(B_{s}^m)+r(B_{s}^m)w(D_{r,\epsilon}^n)\bigr)\\
        &\leq K'\bigl(\epsilon^{1-r/2}\cdot m^{1/s_*}+m^{1/s_*-1/2}\cdot n^{1/r_*}\bigr)=O(\epsilon^{1-r/2}m^{1/s_*}) + {o(m^{1/s_*})}.
    \end{align*}
   Hence, combining 
    \begin{align}\label{case1:thm1:eq2}
        \max_{x\in B_r^n,y\in B_s^m}\la Ax^\dagger,y\ra&=\max_{x\in B_r^n}\|Ax^{\dagger}\|_{s_*}\,\,\mbox{and}\,\,\max_{x\in B_r^n}\|Ax^{\dagger}\|_{s_*}=\max_{x\in L_{r,\epsilon}^n}\|Ax\|_{s_*},
    \end{align}
    we have
    \begin{align*}
        \limsup_{m\to\infty}\frac{1}{m^{1/s_*}}\Bigl|\e\max_{x\in B_r^n,y\in B_s^m}\la Ax,y\ra- \e\max_{x\in L_{r,\epsilon}^n}\|Ax\|_{s_*}\Bigr|=O(\epsilon^{1-r/2}).
    \end{align*}
    Next, observe that $\|x\|_0\leq \epsilon^{-r}$ for any $x\in L_{r,\epsilon}^n.$ Thus, for any $0<\delta<1,$ we can find a $\delta$-net $\mathcal{N}_\delta^n$ of $L_{r,\epsilon}^n$ for sufficiently large $n$ with 
    $$
    |\mathcal{N}_\delta^n|\leq \binom{n}{ \lfloor \epsilon^{-r}\rfloor}\Bigl(\frac{3}{\delta}\Bigr)^{\lfloor \epsilon^{-r}\rfloor}\leq \Bigl(\frac{3n}{\delta}\Bigr)^{\lfloor \epsilon^{-r}\rfloor}\leq \Bigl(\frac{3n}{\delta}\Bigr)^{\epsilon^{-r}}.
    $$
    Consequently,
    \begin{align}
\nonumber        &\Bigl|\e\max_{x\in L_{r,\epsilon}^n}\|Ax\|_{s_*}-\max_{x\in L_{r,\epsilon}^n}\e\|Ax\|_{s_*}\Bigr|\\
\nonumber       &\leq \e\max_{x\in L_{r,\epsilon}^n}\bigl|\|Ax\|_{s_*}-\e \|Ax\|_{s_*}\bigr|\\
\label{caseI:eq1}        &\leq \e\max_{x\in \mathcal{N}_\delta^n}\bigl|\|A x\|_{s_*}-\e \|A x\|_{s_*}\bigr|+2\delta\e\|A\|_{r\to s_*}.
    \end{align}
    On the other hand, observe that for any $x\in L_{r,\epsilon}^n,$
    \begin{align*}
       \bigl| \|Ax\|_{s_*}-\|A'x\|_{s_*}\bigr|&\leq \max_{y\in B_s^m}|\la (A-A')x,y\ra|\\
       &\leq \|A-A'\|_{2\to 2}\|x\|_2r(B_s^m)\\
       &\leq \|A-A'\|_{F}m^{1/s_*-1/2},
    \end{align*}
    where the last inequality used $\|x\|_2\leq \|x\|_r^{r/2}\leq 1$ and $r(B_s^m)=m^{1/s_*-1/2}.$ Therefore, $A\mapsto m^{1/2-1/s_*}\|Ax\|_{s_*}$ is $1$-Lipschitz. Moreover, since it is convex and the entries of $A$ are compactly supported, we can use Talagrand's convex concentration inequality \cite{talagrand1995concentration} to ensure that  $$
    m^{1/2-1/s_*}(\|Ax\|_{s_*}-\e\|Ax\|_{s_*})
    $$
    is $\sigma^2$-subGaussian for some constant $\sigma>0$ that only depends on the support of $a_{11}.$ 
    Therefore, 
    \begin{align*}
        m^{1/2-1/s_*}\e \max_{x\in \mathcal{N}_\delta^n}|\|Ax\|_{s_*}-\e\|Ax\|_{s_*}|\leq \sigma \sqrt{2 \log (2|\mathcal{N}_\delta^n|)}\leq \sigma \sqrt{2  \epsilon^{-r}\log \Bigl(\frac{6n}{\delta}\Bigr)},
    \end{align*}
    and together with \eqref{caseI:eq1}, we conclude that
    \begin{align*}
     &\limsup_{m\to\infty}\frac{1}{m^{1/s_*}}\Bigl|\e\max_{x\in L_{r,\epsilon}^n}\|Ax\|_{s_*}-\max_{x\in L_{r,\epsilon}^n}\e\|Ax\|_{s_*}\Bigr|\\
     &\leq \limsup_{m\to\infty}\frac{1}{m^{1/s_*}}\e\max_{x\in \mathcal{N}_\delta^n}\bigl|\|Ax\|_{s_*}-\e \|Ax\|_{s_*}\bigr|+2\delta\limsup_{m\to\infty}\frac{1}{m^{1/s_*}}\e\|A\|_{r\to s_*}\\
     &\leq \lim_{m\to\infty}\frac{\sigma }{m^{1/2}}\sqrt{2 \epsilon^{-r}\log \Bigl(\frac{6 n}{\delta}\Bigr)}+2K''\delta =2K''\delta.
    \end{align*}
    Since this holds true for any $0<\epsilon,\delta<1$,
    \begin{align*}
        \limsup_{m\to\infty}\frac{1}{m^{1/s_*}}\Bigl|\e\max_{x\in L_{r,\epsilon}^n}\|Ax\|_{s_*}-\max_{x\in L_{r,\epsilon}^n}\e\|Ax\|_{s_*}\Bigr|=0
    \end{align*}
    and by the virtue of the following lemma, we have
   \begin{align}\label{case1:thm1:proof:eq2}
        \limsup_{m\to\infty}\Bigl|\frac{1}{m^{1/s_*}}\e\max_{x\in B_r^n,y\in B_s^m}\la Ax,y\ra-\max_{x\in L_{r,\epsilon}^n}\bigl(\e|\la a,x\ra|^{s_*}\bigr)^{1/s_*}\Bigr|=O(\epsilon^{1-r/2}).
    \end{align}
    To address the limit of the second term, we need the following two lemmas.

    \begin{lemma}\label{case1:lem1} 
Let $1<r<\infty$ and $1<s\leq \infty$. Assume that
$\E|a_{11}|^{2s_*}<\infty$.  For any $0<\epsilon<1,$ we have
    \begin{align*}
         \sup_{x\in L_{r,\epsilon}^n}\Bigl|\frac{1}{m^{1/s_*}}\e\|Ax\|_{s_*}-(\e |\la a,x\ra|^{s_*})^{1/s_*}\Bigr|\leq \frac{2^{1/(2s_*)}\epsilon^{-r-r/(2s_*)}(\e |a_{11}|^{2s_*})^{1/(2s_*)}}{m^{1/(2s_*)}},
     \end{align*}
     where $a=(a_j)_{j=1}^n$ are i.i.d. copies of $a_{11}.$
    \end{lemma}
    \begin{proof}
    Let $x\in L_{r,\epsilon}^n.$ Write $\e\|Ax\|_{s_*}=\e[|U+V|^{1/s_*}],$
    where \begin{align*}
    U:=\sum_{i=1}^m\e |(Ax)_i|^{s_*},\qquad
      V:=  \sum_{i=1}^m\bigl(|(Ax)_i|^{s_*}-\e|(Ax)_i|^{s_*}\bigr).
    \end{align*}
     Note that for any $u,v\in \mathbb{R}$ and $0<c\leq 1,$ 
     \begin{align}\label{case1:ineq:eq1}
        |u|^c-|v|^c\leq |u+v|^c\leq |u|^c+|v|^c. 
     \end{align}
     Since $1/s_*\leq 1$, it follows that
     \begin{align*}
        U^{1/s_*}-\e[ |V|^{2}]^{1/(2s_*)}&\leq U^{1/s_*}-\e[ |V|^{1/s_*}] \\
        &\leq  \e\|Ax\|_{s_*}\\
        &\leq U^{1/s_*}+\e[ |V|^{1/s_*}]\leq U^{1/s_*}+\e[ |V|^{2}]^{1/(2s_*)},
     \end{align*}
     where the first and the last inequalities used the Jensen inequality. Let $a=(a_1,\ldots,a_n)$ be i.i.d.\ copies of $a_{11}$. Then 
     \begin{align*}
     U^{1/s_*}&=m^{1/s_*}(\e |\la a,x\ra|^{s_*})^{1/s_*}
     \end{align*}
     and
     \begin{align*}
         \e[|V|^2]^{1/(2s_*)}&=m^{1/(2s_*)}\text{Var}(|\la a,x\ra|^{s_*})^{1/(2s_*)}\\
         &\leq 2^{1/(2s_*)}m^{1/(2s_*)}(\e |\la a,x\ra|^{2s_*})^{1/(2s_*)}\\
         &\leq 2^{1/(2s_*)}\epsilon^{-r-r/(2s_*)}m^{1/(2s_*)}(\e |a_{11}|^{2s_*})^{1/(2s_*)},
     \end{align*}
     where the last inequality used that \begin{align}\label{case1:ineq:eq2}
         (y_1+\cdots+y_k)^a\leq k^{a}(y_1^a+\cdots+y_k^a)
     \end{align} for any $y_1,\ldots,y_k\geq 0$ and $a\geq 0$ as well as $\|x\|_0\leq \epsilon^{-r}$ and $\|x\|_\infty\leq 1.$
     Hence,
     \begin{align*}
         \Bigl|\frac{1}{m^{1/s_*}}\e\|Ax\|_{s_*}-(\e |\la a,x\ra|^{s_*})^{1/s_*}\Bigr|\leq \frac{2^{1/(2s_*)}\epsilon^{-r-r/(2s_*)}(\e |a_{11}|^{2s_*})^{1/(2s_*)}}{m^{1/(2s_*)}}
     \end{align*}
     and this ends our proof.
    \end{proof}

    \begin{lemma}
        \label{lem:eps_to_finite_support}
Let $1<r\leq 2$ and $1<s\leq \infty.$ Let $(a_j)_{j\ge 1}$ be a sequence of i.i.d.\ copies of $a_{11}.$ Assume that
$\E a_1=0$ and
$\E|a_1|^{r\vee s_*}<\infty$. Then
\[
 \limsup_{\epsilon\downarrow 0} \limsup_{n\to\infty}\Bigl|\max_{x\in L_{r,\epsilon}^n}\e[|\la a,x\ra|^{s_*}]^{1/s_*}-\Lambda_{r,s}\Bigr|=0.
\]
\end{lemma}

\begin{proof}
Obviously 
$$
\max_{x\in L_{r,\epsilon}^n}\e[|\la a,x\ra|^{s_*}]^{1/s_*}\leq \Lambda_{r,s}.
$$
Next, for any $\eta>0,$ let $x^\infty\in B_r^\infty$ be a nontrivial vector that satisfies
$$
\Lambda_{r,s}\leq \E[|\la a,x^\infty\ra|^{s_*}]^{1/s_*}+\eta.
$$
Without loss of generality, we can assume that $x^\infty$ satisfies $|x_i^\infty|\geq |x_{i+1}^\infty|$ for all $i\geq 1.$ Let $N$ be the smallest integer such that $|x_j^\infty|>0$ for $1\leq j\leq N$ and $\sum_{j=N+1}^\infty|x_j^\infty|^r\leq \eta^r.$ Set $x^N=(x_j^N)_{j=1}^\infty$ with $x_j^N=x_j^\infty$ for $1\leq j\leq N$ and $x_j^N=0$ otherwise. Then $\|x^\infty-x^N\|_r\leq \eta.$ 

Now, note that by using the Minkowski inequality,
\begin{align*}
    \Bigl|\E[|\la a,x\ra|^{s_*}]^{1/s_*}-\E[|\la a,x'\ra|^{s_*}]^{1/s_*}\Bigr|&\leq \e [|\la a,x-x'\ra|^{s_*}]^{1/s_*},\,\,\forall x,x'\in B_r^\infty.
\end{align*}
To bound the right-hand side, if $s_*\leq 2$, then we set $p=r\vee s_*\leq2$. By monotonicity of $L^p$ norms and the von Bahr-Esseen inequality,
\begin{align*}
  \| \la a,x-x'\ra \|_{L^{s_*}} &\leq   \| \la a,x-x'\ra \|_{L^{p}}
\le 2^{1/p} \| a_1\|_{L^p} \| x - x'\|_{p} \le 2^{1/p} \| a_1 \|_{L^p} \| x - x'\|_{r}.
\end{align*}
Thus, in both cases,
\begin{equation}\label{eq:Lip_p_norm}
    \| \la a,x-x'\ra \|_{L^{s_*}} \le C \| x - x'\|_{r},  
\end{equation}
for some  constant $K'$ depending only on $r, s$ and the distribution of $a_1$.
Consequently, 
$$
\Bigl|\E[|\la a,x^\infty\ra|^{s_*}]^{1/s_*}-\E[|\la a,x^N\ra|^{s_*}]^{1/s_*}\Bigr|\leq C \eta.
$$
Hence, for any $0<\epsilon < |x_N^\infty|$ and $n\geq N,$
\begin{align*}
    \max_{x\in L_{r,\epsilon}^n}\e[|\la a,x\ra|^{s_*}]^{1/s_*}\geq \e[|\la a,x^N\ra|^{s_*}]^{1/s_*}\geq \Lambda_{r,s}-\eta-C\eta,
\end{align*}
which implies
\begin{align*}
   \limsup_{\epsilon\downarrow 0} \limsup_{n\to\infty}\Bigl|\max_{x\in L_{r,\epsilon}^n}\e[|\la a,x\ra|^{s_*}]^{1/s_*}-\Lambda_{r,s}\Bigr|\leq \eta+ C\eta.
\end{align*}
This concludes our proof since this inequality holds for any $\eta>0$. 
\end{proof}

From \eqref{case1:thm1:proof:eq2} and the above two lemmas, Theorem \ref{case:thm1:proof} follows when $a_{11}$ is compactly supported. The general case is ensured by Lemma \ref{truncation}.

\subsection{Proof of Theorem \ref{case:thm1:proof} assuming \eqref{ass2}}

From Lemma \ref{truncation} under \eqref{ass4}, we can again assume that $a_{11}$ is compactly supported. Using \eqref{case1:thm1:eq1} and noting that 
    \begin{align*}
        \e \max_{x\in D_{r,\epsilon}^n,y\in B_{s}^m}\la Ax,y\ra&\leq K\bigl(r(D_{r,\epsilon}^n)w(B_{s}^m)+r(B_{s}^m)w(D_{r,\epsilon}^n)\bigr)\\
        &\leq K'\bigl(\epsilon^{1-r/2}\cdot m^{1/s_*}+1\cdot n^{1/r_*}\bigr)=O(\epsilon^{1-r/2}m^{1/s_*}) {+ o(m^{1/s_*})},
    \end{align*}
    where the last equality used $1<r<s\leq 2.$ Hence, from \eqref{case1:thm1:eq2},
    \begin{align*}
        \limsup_{m\to\infty}\frac{1}{m^{1/s_*}}\Bigl|\e\max_{x\in B_r^n,y\in B_s^m}\la Ax,y\ra- \e\max_{x\in L_{r,\epsilon}^n}\|Ax\|_{s_*}\Bigr|=O(\epsilon^{1-r/2}).
    \end{align*}
    Next, note that \eqref{caseI:eq1} remains valid and that
    for any $x\in L_{r,\epsilon}^n,$
    \begin{align*}
       \bigl| \|Ax\|_{s_*}-\|A'x\|_{s_*}\bigr|&\leq \max_{y\in B_s^m}|\la (A-A')x,y\ra|\\
       &\leq \|A-A'\|_{2\to 2}\|x\|_2r(B_s^m)\leq \|A-A'\|_{F}.
    \end{align*}
  The last inequality implies that $A\mapsto \|Ax\|_{s_*}$ is $1$-Lipschitz. Since it is convex, by using Talagrand's convex concentration inequality, there exsits some constant $\sigma>0$ such that $
    \|Ax\|_{s_*}-\e\|Ax\|_{s_*}
    $
    is $\sigma^2$-subGaussian.
    Therefore, we can argue as before
    \begin{align*}
   \e \max_{x\in \mathcal{N}_\delta^n}|\|Ax\|_{s_*}-\e\|Ax\|_{s_*}|\leq \sigma \sqrt{2 \epsilon^{-r}\log \Bigl(\frac{6 n}{\delta}\Bigr)}
    \end{align*}
    and together with \eqref{caseI:eq1}, we conclude that
    \begin{align*}
     &\limsup_{m\to\infty}\frac{1}{m^{1/s_*}}\Bigl|\e\max_{x\in L_{r,\epsilon}^n}\|Ax\|_{s_*}-\max_{x\in L_{r,\epsilon}^n}\e\|Ax\|_{s_*}\Bigr| \le 2K''\delta.
    \end{align*}
    Since this holds true for any $0<\epsilon,\delta<1$,
    \begin{align*}
        \limsup_{m\to\infty}\frac{1}{m^{1/s_*}}\Bigl|\e\max_{x\in L_{r,\epsilon}^n}\|Ax\|_{s_*}-\max_{x\in L_{r,\epsilon}^n}\e\|Ax\|_{s_*}\Bigr|=0.
    \end{align*}
    Finally, from Lemmas \ref{case1:lem1} and \ref{lem:eps_to_finite_support}, our assertion follows.

\section{Proof of Theorem~\ref{thm1}}\label{sec4}

The proof of Theorem~\ref{thm1} consists of five steps. By
Lemma~\ref{truncation} under \eqref{ass4}, together with the analogous
$L^{r_*}$ truncation bounds for the two external fields and the
corresponding limiting functionals, it suffices to prove the theorem
when $a_{11},\xi_0,\zeta_0$ are compactly supported. Fix $m,n\geq2$
along the prescribed sequence with $m/n\to\gamma$.

\medskip

   {\noindent \bf Step 1: Truncation.}
Fix $\eps>0$ and write
\begin{align*}
    \la Ax,y\ra&=\la A x^\dagger,y^o\ra+\la A x^o,y^\dagger\ra+\la A x^o,y^o\ra+\la A x^\dagger,y^\dagger\ra.
\end{align*}
Using $0 \le \| y\|_2  - \| y^\dagger \|_2 \le \| y^o\|_2$ and $0 \le \| y\|_2  - \| y^o \|_2 \le \| y^\dagger\|_2$, it follows that
\begin{align*}
&\Bigl|
\|y\|_2\langle\xi,x\rangle
-\|y^\dagger\|_2\langle\xi,x^o\rangle
-\|y^o\|_2\langle\xi,x^\dagger\rangle
\Bigr| \le \|y^o\|_2|\langle\xi,x^o\rangle| +
\|y^\dagger\|_2|\langle\xi,x^\dagger\rangle|.
\end{align*}
Similarly,  
\begin{align*}
&\Bigl|
\|x\|_2\langle\zeta,y\rangle
-\|x^\dagger\|_2\langle\zeta,y^o\rangle
-\|x^o\|_2\langle\zeta,y^\dagger\rangle
\Bigr| \le \|x^o\|_2|\langle\zeta,y^o\rangle|
+ \|x^\dagger\|_2|\langle\zeta,y^\dagger\rangle|.
\end{align*}
Combining these estimates with the decomposition of
$\langle Ax,y\rangle$, we obtain
\begin{gather*}
    |F(x,y)-F(x^\dagger,y^o)-F(x^o,y^\dagger)|\\
    \leq |\la Ax^o,y^o\ra | +\|y^o\|_2|\la \xi,x^o\ra|+\|x^o\|_2|\la \zeta,y^o\ra| +|\la Ax^\dagger,y^\dagger\ra| +\|y^\dagger\|_2|\la \xi,x^\dagger\ra|+\|x^\dagger\|_2|\la \zeta,y^\dagger\ra|,
\end{gather*}
where $$F(x,y):=\la Ax,y\ra+\|y\|_2\la \xi,x\ra+\|x\|_2\la \zeta,y\ra.$$ 
From Chevet's inequality and \eqref{add:lem2:eq1} and \eqref{add:lem2:eq3}
\begin{align*}
    \e \max_{x\in B_r^n,y\in B_r^m}|\la Ax^o,y^o\ra|&=\e \max_{x\in B_r^n,y\in B_r^m}\la Ax^o,y^o\ra\\
    &\leq K\bigl(r(D_{r,\epsilon}^{n})w(D_{r,\epsilon}^m)+r(D_{r,\epsilon}^{m})w(D_{r,\epsilon}^n)\bigr)\\
    &\leq CK\epsilon^{1-r/2}\bigl(n^{1/r_*}+m^{1/r_*}\bigr).
    \end{align*}
    Using Chevet's inequality again and \eqref{add:lem2:eq2} and \eqref{add:lem2:eq4}, 
    \begin{align*}
     \e \max_{x\in B_r^n,y\in B_r^m}|\la Ax^\dagger,y^\dagger\ra|&=\e \max_{x\in B_r^n,y\in B_r^m}\la Ax^\dagger,y^\dagger\ra\\
     &\leq K\bigl(r(L_{r,\epsilon}^{n})w(L_{r,\epsilon}^m)+r(L_{r,\epsilon}^{m})w(L_{r,\epsilon}^n)\bigr)\\
     &\leq \sqrt{2}K\epsilon^{1-r}\bigl(\sqrt{\log n}+\sqrt{\log m}\bigr).
\end{align*}
On the other hand, using H\"older's inequality and Lemma \ref{add:lem2},
\begin{align*}
    \e \max_{x\in B_r^n,y\in B_r^m}\|y^o\|_2|\la\xi,x^o\ra|&\leq r(D_{r,\epsilon}^m)\e \|\xi\|_{r_*}\leq C\epsilon^{1-r/2}n^{1/r_*},\\
     \e \max_{x\in B_r^n,y\in B_r^m}\|x^o\|_2|\la\zeta,y^o\ra|&\leq r(D_{r,\epsilon}^n)\e \|\zeta\|_{r_*}\leq C\epsilon^{1-r/2}m^{1/r_*},\\
      \e \max_{x\in B_r^n,y\in B_r^m}\|y^\dagger\|_2|\la\xi,x^\dagger\ra|&\leq r(L_{r,\epsilon}^m)\e\max_{x\in L_{r,\epsilon}^n}|\la \xi,x^\dagger\ra|\leq C\epsilon^{1-r} ,\\
     \e \max_{x\in B_r^n,y\in B_r^m}\|x^
     \dagger\|_2|\la\zeta,y^\dagger\ra|&\leq r(L_{r,\epsilon}^n)\e \max_{y\in L_{r,\epsilon}^m}|\la \zeta,y^\dagger\ra|\leq C\epsilon^{1-r},
\end{align*}
where in the last two inequalities we used the fact that 
$\e \max_i |\xi_i| = O(1)$ and $\e \max_i |\zeta_i| = O(1)$ as $\xi_i$'s and $\zeta_i$'s are bounded random variables after truncation.
From these, we readily see that
\begin{align*}
    \limsup_{m\to \infty}\frac{1}{m^{1/r_*}}\Bigl|\e\max_{x\in B_r^n,y\in B_r^m}F(x,y)-\e \max_{x\in B_r^n,y\in B_r^m}\bigl(F(x^\dagger,y^o)+F(x^o,y^\dagger)\bigr)\Bigr|=O(\epsilon^{1-r/2}).
\end{align*}
To continue, we note that again
\begin{align*}
      \e \max_{x\in B_r^n,y\in B_r^m}\|y^o\|_2|\la\xi,x^\dagger\ra|&\leq r(B_r^m)\e\max_{x\in L_{r,\epsilon}^n}|\la \xi,x^\dagger\ra|\leq C\eps^{1-r},\\
     \e \max_{x\in B_r^n,y\in B_r^m}\|x^
     o\|_2|\la\zeta,y^\dagger\ra|&\leq r(B_r^n)\e \max_{y\in L_{r,\epsilon}^m}|\la \zeta,y^\dagger\ra|\leq C\eps^{1-r},
\end{align*}
where we used that $r(B_r^m)=r(B_r^n)=1$ since $1\leq r\leq 2.$
Thus,
\begin{align}
\begin{split}\label{case3:eq4}
    &\limsup_{m\to \infty}\frac{1}{m^{1/r_*}}\Bigl|\e \max_{x\in B_r^n,y\in B_r^m}\bigl(F(x^\dagger,y^o)+F(x^o,y^\dagger)\bigr)\\
    &-\e\max_{x\in B_r^n,y\in B_r^m}\bigl(\la Ax^\dagger,y^o\ra+\|x^\dagger\|_2\la \zeta,y^o\ra+\la Ax^o,y^\dagger\ra+\|y^\dagger\|_2\la \xi,x^o\ra\bigr)\Bigr|=0.
    \end{split}
\end{align}
Next, we bound
\begin{align}
  \nonumber  &\e\max_{x\in B_r^n,y\in B_r^m}\bigl(\la Ax^\dagger,y^o\ra+\|x^\dagger\|_2\la \zeta,y^o\ra+\la Ax^o,y^\dagger\ra+\|y^\dagger\|_2\la \xi,x^o\ra\bigr)\\
  \nonumber   &=\e\max_{x\in B_r^n,y\in B_r^m}\Bigl(\Bigl(\Bigl\la A\frac{x^\dagger}{\|x^\dagger\|_r},\frac{y^o}{\|y^o\|_r}\Bigr\ra+\Bigl\|\frac{x^\dagger}{\|x^\dagger\|_r}\Bigr\|_2\Bigl\la \zeta,\frac{y^o}{\|y^o\|_r}\Bigr\ra\Bigr)\|x^\dagger\|_r\|y^o\|_r\\
 \nonumber    &\qquad\qquad\qquad +\Bigl(\Bigl\la A^\top\frac{y^\dagger}{\|y^\dagger\|_r},\frac{x^o}{\|x^o\|_r}\Bigr\ra+\Bigl\|\frac{y^\dagger}{\|y^\dagger\|_r}\Bigr\|_2\Bigl\la \xi,\frac{x^o}{\|x^o\|_r}\Bigr\ra\Bigr)\|x^o\|_r\|y^\dagger\|_r\Bigr)\\
 \nonumber    &\leq \e\max_{x\in B_r^n,y\in B_r^m}\Bigl(\Bigl\|A\frac{x^\dagger}{\|x^\dagger\|_r}+\Bigl\|\frac{x^\dagger}{\|x^\dagger\|_r}\Bigr\|_2\zeta\Bigr\|_{r_*}\|x^\dagger\|_r\|y^o\|_r\\
 \nonumber    &\qquad\qquad\qquad+\Bigl\|A^\top \frac{y^\dagger}{\|y^\dagger\|_r}+\Bigl\|\frac{y^\dagger}{\|y^\dagger\|_r}\Bigr\|_2\xi\Bigr\|_{r_*}\|x^o\|_r\|y^\dagger\|_r\Bigr)\\
 \label{case3:eq1}    &\leq \e\max_{x\in B_r^n,y\in B_r^m}\Bigl(\|x^\dagger\|_r\|y^o\|_r\max_{z\in R^n}\bigl\|Az+\|z\|_2\zeta\bigr\|_{r_*}+\|x^o\|_r\|y^\dagger\|_r\max_{z\in R^m}\bigl\|A^\top z+\|z\|_2\xi\bigr\|_{r_*}\Bigr),
\end{align}
		where  we interpret $x/\|x\|_r$ as $0$ whenever $\|x\|_r=0$ and $$R_{k, \eps}   :=\{z:z=x^\dagger/\|x^\dagger\|_r\,\,\mbox{for some $x\in B_r^k$}\}.$$

        {\noindent \bf Step 2: Covering argument.}
        Note that each $z\in R_{k, \eps} $ is supported by at most $\epsilon^{-r}$ coordinates. For any $\delta>0,$ we can choose a $\delta$-net $\mathcal{N}_\delta^k$ of $R_{k, \eps} $ with respect to $\|\cdot\|_r$-norm such that as long as $k$ is large enough, the cardinality of $\mathcal{N}_\delta^k 
		$ is at most 
		$$
		\binom{k}{\lfloor \epsilon^{-r}\rfloor} \Bigl(\frac{3}{\delta}\Bigr)^{\lfloor \epsilon^{-r}\rfloor}\leq (3k\delta^{-1})^{\lfloor \epsilon^{-r}\rfloor}\leq (3k\delta^{-1})^{ \epsilon^{-r}}.
		$$ It follows that 
		\begin{align}
		\nonumber	\max_{z\in R_{n, \eps} }\bigl\|Az+\|z\|_2\zeta\bigr\|_{r_*}
			&\leq \max_{z\in \mathcal{N}_\delta^n }\bigl\|Az+\|z\|_2\zeta\bigr\|_{r_*}\\
        \nonumber    &+\max_{x,x'\in B_r^n:\|x-x'\|_r\leq \delta }\Bigl|\bigl\|Ax+\|x\|_2\zeta\bigr\|_{r_*}-\bigl\|Ax'+\|x'\|_2\zeta\bigr\|_{r_*}\Bigr|\\
        \nonumber    &\leq \max_{z\in \mathcal{N}_\delta^n }\bigl\|Az+\|z\|_2\zeta\bigr\|_{r_*}\\
       \nonumber     &+\sup_{x,x'\in B_r^n :\|x-x'\|_r\leq \delta}\bigl(\|A (x-x')\|_{r_*}+\|\zeta\|_{r_*}\|x-x'\|_2\bigr)\\
		\label{case3:eq2}	&\leq \max_{z\in \mathcal{N}_\delta^n }\|Az+\|z\|_2\zeta\|_{r_*}+ \delta  \bigl(\|A\|_{r\to r_*}+\|\zeta\|_{r_*}\bigr),
		\end{align}
        where the last inequality used $\|x-x'\|_2\leq \|x-x'\|_r \le \delta$ for $r < 2.$
		Now, note that for any fixed $z\in B_r^n ,$ $$(A,\zeta)\in \mathbb{R}^{mn}\times \mathbb{R}^m\mapsto\|A z+\|z\|_2\zeta\|_{r_*}$$
        is $\sqrt{2}$-Lipschitz since for any $(A,\zeta),(A',\zeta')\in \mathbb{R}^{mn}\times \mathbb{R}^m,$
        \begin{align*}
            \bigl|\|Az+\|z\|_2\zeta\|_{r_*}-\|A'z+\|z\|_2\zeta'\|_{r_*}\bigr|&=\bigl|\sup_{y\in B_r^m }\la Az+\|z\|_2\zeta,y\ra-\sup_{y\in B_r^m }\la A'z+\|z\|_2\zeta',y\ra\bigr|\\
            &\leq \bigl(\|A-A'\|_{2\to 2}+\|\zeta-\zeta'\|_2\bigr)\|z\|_2\\
            &\leq \sqrt{2\bigl(\|A-A'\|_{F}^2+\|\zeta-\zeta'\|_2^2\bigr)}\|z\|_2\\
            &\leq \sqrt{2\bigl(\|A-A'\|_{F}^2+\|\zeta-\zeta'\|_2^2\bigr)},
        \end{align*}
        where $\|z\|_2\leq 1$ since $\|z\|_r\leq 1$ and $1<r\leq 2.$ Furthermore, it can be seen that this map is convex. Note that we have assumed from the beginning that $a_{11},\xi_0,\zeta_0$ are compactly supported. Thus, by Talagrand's convex concentration inequality,
	      $\|A z+\|z\|_2\zeta\|_{r_*}-\e \|A z+\|z\|_2\zeta\|_{r_*}$ is $\sigma^2$-subgaussian for some  constant $\sigma$ independent of $m, n,$ and $z.$ Consequently,
		\begin{align}
		\nonumber	&\e \max_{z\in \mathcal{N}_\delta^n }\bigl | \|A z+\|z\|_2\zeta\|_{r_*}-\e \|A z+\|z\|_2\zeta\|_{r_*}\bigr | \\
         \label{case3:eq3}   &\leq \sigma \sqrt{2\log (2 |\mathcal{N}_\delta^n |)}\leq \sigma \epsilon^{-r/2}\sqrt{2\log( 6  n\delta^{-1})}
		\end{align}
		and similarly,
		\begin{align}   \label{add:eq2} 
			&\e \max_{z\in \mathcal{N}_\delta^m }\bigl | \|A^\top  z+\|z\|_2\xi\|_{r_*}-\e \|A^\top z+\|z\|_2\xi\|_{r_*}\bigr| \le \sigma \epsilon^{-r/2}\sqrt{2\log( 6 m\delta^{-1})}.
		\end{align}
        From \eqref{case3:eq2}, \eqref{case3:eq3}, and \eqref{add:eq2}, we arrive at
        \begin{lemma}
            \label{case3:lem1}
           Let $1<r\leq 2.$ For any $0<\epsilon,\delta<1$, we have that 
           \begin{align*}
               &\e \max_{z\in R_{n, \eps}}\Bigl|\|Az+\|z\|_2\zeta\|_{r_*}-\e \|Az+\|z\|_2\zeta\|_{r_*}\Bigr|\\
               &\leq 2 \delta\e \|A\|_{r\to r_*}+2^{2-r/2}\delta^{r/2}\e\|\zeta\|_{r_*}+C \epsilon^{-r/2}\sqrt{\log( 6C'^2 n\delta^{-1})}
           \end{align*}
           and
            \begin{align*}
               &\e \max_{z\in R_{m, \eps}}\Bigl|\|A^\top z+\|z\|_2\xi\|_{r_*}-\e \|A^\top   z+\|z\|_2\xi\|_{r_*}\Bigr|\\
               &\leq 2 \delta\e \|A^\top\|_{r\to r_*}+ 2^{2-r/2}\delta^{r/2}\e\|\xi\|_{r_*}+C \epsilon^{-r/2}\sqrt{\log( 6 C'^2m\delta^{-1})}.
           \end{align*}
        \end{lemma}

\medskip

{\noindent \bf Step 3: Continuity of the functionals.} Next, we continue to establish the limits of $\max_{z\in R_{n, \eps}}\e \|Az+\|z\|_2\zeta\|_{r_*}$ and $\max_{z\in R_{m, \eps}}\e \|A^T z+\|z\|_2\xi\|_{r_*}.$ First of all, we have the following law of large numbers:
        \begin{lemma}\label{case3:lem1a}
        Let $1<r<2$ and $0<\epsilon<1.$ Assume that $a_{11},\xi_0,\zeta_0$ are bounded. For any $z\in R_{n, \eps},$
              \begin{align*}
         &\Bigl|\frac{1}{m^{1/r_*}}\e\|Az+\|z\|_2\zeta\|_{r_*}-(\e |\la a,z\ra+\|z\|_2\zeta_0|^{r_*})^{1/r_*}\Bigr|\\
         &\leq \frac{2^{1/(2r_*)}\bigl(\epsilon^{-r-r/(2r_*)}(\e |a_{11}|^{2r_*})^{1/(2r_*)}+\|\zeta_0\|_{L^{2r_*}}\bigr)}{m^{1/(2r_*)}}
     \end{align*}
     and for any $z\in R_{m, \eps},$
         \begin{align*}
         &\Bigl|\frac{1}{n^{1/r_*}}\e\|A^T z+\|z\|_2\xi\|_{r_*}-(\e |\la a,z\ra+\|z\|_2\xi_0|^{r_*})^{1/r_*}\Bigr|\\
         &\leq \frac{2^{1/(2r_*)}\bigl(\epsilon^{-r-r/(2r_*)}(\e |a_{11}|^{2r_*})^{1/(2r_*)}+\|\xi_0\|_{L^{2r_*}}\bigr)}{n^{1/(2r_*)}}.
     \end{align*}
        \end{lemma}

        \begin{proof}
    We only establish the first inequality. Fix $z\in R_{n, \eps}.$ Write $$\e\|Az+\|z\|_2\zeta\|_{r_*}=\e[|U+V|^{1/r_*}]$$
   for \begin{align*}
    U:=\sum_{i=1}^m\e |(Az)_i+\|z\|_2\zeta_i|^{r_*}, \qquad
      V:=  \sum_{i=1}^m\bigl(|(Az)_i+\|z\|_2\zeta_i|^{r_*}-\e|(Az)_i+\|z\|_2\zeta_i|^{r_*}\bigr).
    \end{align*}
     Since $1/r_*<1$, it follows from \eqref{case1:ineq:eq1} that
     \begin{align*}
        U^{1/r_*}-\e[ |V|^{2}]^{1/(2r_*)}&\leq U^{1/r_*}-\e[ |V|^{1/r_*}] \leq  \e\|Az+\|z\|_2\zeta\|_{r_*}\\
        &\leq U^{1/r_*}+\e[ |V|^{1/r_*}]\leq U^{1/r_*}+\e[ |V|^{2}]^{1/(2r_*)},
     \end{align*}
     where the first and the last inequalities used the Jensen inequality. Now,
     \begin{align*}
     U^{1/r_*}&=m^{1/r_*}(\e |\la a,z\ra+\|z\|_2\zeta_0|^{r_*})^{1/r_*}
     \end{align*}
     and
     \begin{align*}
         \e[|V|^2]^{1/(2r_*)}&=m^{1/(2r_*)}\text{Var}(|\la a,z\ra+\|z\|_2\zeta_0|^{r_*})^{1/(2r_*)}\\
         &\leq 2^{1/(2r_*)}m^{1/(2r_*)}(\e |\la a,z\ra+\|z\|_2\zeta_0|^{(2r_*)})^{1/(2r_*)}\\
         &\leq 2^{1/(2r_*)}m^{1/(2r_*)}\bigl((\e |\la a,z\ra|^{2r_*})^{1/(2r_*)}+\|z\|_2\|\zeta_0\|_{L^{2r_*}}\bigr)\\
         &\leq 2^{1/(2r_*)}m^{1/(2r_*)}\bigl(\epsilon^{-r-r/(2r_*)}\|a_{11}\|_{L^{2r_*}}+\|\zeta_0\|_{L^{2r_*}}\bigr),
     \end{align*}
     where in the last inequality we used that  $\|z\|_2\leq 1$ since $z\in B_r^n$ as well as the bound,
      \begin{align*}
         (\e |\la a,z\ra|^{2r_*})^{1/(2r_*)}&\leq \bigl(\epsilon^{-2rr_*}\epsilon^{-r}\e|a_{11}|^{2r_*}\bigr)^{1/(2r_*)}=\epsilon^{-r-r/(2r_*)}\|a_{11}\|_{L^{2r_*}}.
     \end{align*}
     which follows from \eqref{case1:ineq:eq2} by noting that $\|z\|_0\leq \epsilon^{-r}$ and $\|z\|_\infty\leq 1.$
    \end{proof}

    \begin{lemma}\label{case3:lem2}
    Let $1 < r < 2$ and assume that $\e[a_{1}] = 0, \| a_{1}\|_{L^{r_*}}< \infty, \| \zeta_0 \|_{L^{r_*}}< \infty,$ and $\| \xi_0 \|_{L^{r_*}}< \infty$. Then 
        \begin{align*}
   \limsup_{\epsilon\downarrow 0} \limsup_{n\to\infty}\Bigl|\max_{z\in R_{n, \eps}}\e[|\la a,z\ra+\|z\|_2\zeta_0|^{r_*}]^{1/r_*}-\Lambda_{r,r}^{\zeta_0}\Bigr|=0
\end{align*}
and
 \begin{align*}
   \limsup_{\epsilon\downarrow 0} \limsup_{m\to\infty}\Bigl|\max_{z\in R_{m, \eps}}\e[|\la a,z\ra+\|z\|_2\xi_0|^{r_*}]^{1/r_*}-\Lambda_{r,r}^{\xi_0}\Bigr|=0.
\end{align*}
    \end{lemma}

\begin{proof}
Again, we only establish the first limit. Obviously 
$$
\max_{z\in R_{n, \eps}}\e[|\la a,z\ra+\|z\|_2\zeta_0|^{r_*}]^{1/r_*}\leq \Lambda_{r,r}^{\zeta_0}.
$$
Next, observe that $z\mapsto \e[|\la a,z\ra+\|z\|_2\zeta_0|^{r_*}]^{1/r_*}$ is positively homogeneous of degree one and this implies that
$$
\Lambda_{r,r}^{\zeta_0}=\sup_{z\in B_r^\infty:\|z\|_r=1}\e[|\la a,z\ra+\|z\|_2\zeta_0|^{r_*}]^{1/r_*}.
$$
For any $0<\eta<1,$ let $z^\infty\in B_r^\infty$ with $\|z^\infty\|_r=1$ satisfy
$$
\Lambda_{r,r}^{\zeta_0}\leq \E[|\la a,z^\infty\ra+\|z^\infty\|_2\zeta_0|^{r_*}]^{1/r_*}+\eta.
$$
Without loss of generality, we assume that $z^\infty$ satisfies $|z_j^\infty|\geq |z_{j+1}^\infty|$ for all $j\geq 1.$ Let $N$ be the smallest integer such that $|z_j^\infty|>0$ for $1\leq j\leq N$ and $\sum_{j=N+1}^\infty|z_j^\infty|^r\leq \eta^r.$ Set $z^N=(z_j^N)_{j=1}^\infty$ with $z_j^N=z_j^\infty$ for $1\leq j\leq N$ and $z_j^N=0$ otherwise. Then $\|z^\infty-z^N\|_r\leq \eta.$ Now, from the Minkowski inequality,
\begin{align*}
    &\Bigl|\E[|\la a,z\ra+\|z\|_2\zeta_0|^{r_*}]^{1/r_*}-\E[|\la a,z'\ra+\|z'\|_2\zeta_0|^{r_*}]^{1/r_*}\Bigr|\\
    &\leq \e [|\la a,z-z'\ra|^{r_*}]^{1/r_*}+\|\zeta_0\|_{L^{r_*}}\|z-z'\|_2,\,\,\forall z,z'\in B_r^\infty.
\end{align*}
From \eqref{eq:Lip_p_norm} with $s =r$, we deduce that 
\[  \e [|\la a,z-z'\ra|^{r_*}]^{1/r_*}\leq C \| z - z'\|_r. \]
As a conclusion,
$$
\Bigl|\E[|\la a,z^\infty\ra+\|z^\infty\|_2\zeta_0|^{r_*}]^{1/r_*}-\E[|\la a,z^N\ra+\|z^N\|_2\zeta_0|^{r_*}]^{1/r_*}\Bigr|\leq C \eta.
$$

Since $\|z^\infty\|_r=1$ and
$\|z^\infty-z^N\|_r\leq\eta<1$, we have
$0<\|z^N\|_r\leq1$. For any
$0<\epsilon<|z_N^\infty|$ and $n\geq N$, set $ \widehat z^N:= z^N /\|z^N\|_r.$
For every $1\leq j\leq N$,
\[
|\widehat z_j^N|
=
\frac{|z_j^\infty|}{\|z^N\|_r}
\geq
|z_j^\infty|
\geq
|z_N^\infty|
> \epsilon.
\]
Thus $\widehat z^N\in R_{n, \eps}$. Since
$\|z^N\|_r\leq1$, we have
\begin{align*}
\Lambda_{r,r}^{\zeta_0} & \ge \max_{z\in R_{n, \eps}}
\E\left[ |\la a,z\ra+\|z\|_2\zeta_0|^{r_*} \right]^{1/r_*}
\ge \E\left[ |\la a,\widehat z^N\ra+\|\widehat z^N\|_2\zeta_0|^{r_*}\right]^{1/r_*}
\\
&=
\frac{1}{\|z^N\|_r}
\E\left[
|\la a,z^N\ra+\|z^N\|_2\zeta_0|^{r_*}
\right]^{1/r_*}
\ge
\E\left[
|\la a,z^N\ra+\|z^N\|_2\zeta_0|^{r_*}
\right]^{1/r_*} \\
&\ge
\Lambda_{r,r}^{\zeta_0}
-\eta- C \eta.
\end{align*}
Consequently,
\begin{align*}
\limsup_{\epsilon\downarrow 0} \limsup_{n\to\infty}
\left| \max_{z\in R_{n, \eps}} \E\left[ |\la a,z\ra+\|z\|_2\zeta_0|^{r_*} \right]^{1/r_*}
- \Lambda_{r,r}^{\zeta_0} \right| \le \eta+ C\eta.
\end{align*}
Letting $\eta\downarrow0$ proves the first limit.
This concludes our proof.
\end{proof}

\medskip

{\noindent \bf Step 4: Upper bound.}
We continue to establish the upper bound in Theorem \ref{thm1}. We begin with the following lemma.

	\begin{lemma}\label{lem1}
		Let $1<r<2.$ For any $c>0,$ we have that
		$$\max_{x\in B_r^n,y\in B_r^m}\bigl(\|x^\dagger\|_r\|y^o\|_r+c\|x^o\|_r\|y^\dagger\|_r\bigr)\leq \max(1,c).$$
	\end{lemma}
\begin{proof}
For $x\in B_r^n$ and $y\in B_r^m$, set
\[
u := \bigl(\|x^\dagger\|_r,\|x^o\|_r\bigr), \qquad
v :=
\bigl(\|y^o\|_r,\|y^\dagger\|_r\bigr).
\]
Since $x^o$ and $x^\dagger$ have disjoint supports, and similarly for
$y^o$ and $y^\dagger$, we have
\[\|u\|_r^r = \|x^\dagger\|_r^r+\|x^o\|_r^r
=
\|x\|_r^r
\leq 1
\]
and
\[
\|v\|_r^r
=
\|y^o\|_r^r+\|y^\dagger\|_r^r
=
\|y\|_r^r
\leq 1.
\]
Therefore, by
H\"older's inequality, we deduce
\begin{align*}
&\|x^\dagger\|_r\|y^o\|_r
+
c\|x^o\|_r\|y^\dagger\|_r
\leq
\max (1,c)
\left(
\|x^\dagger\|_r\|y^o\|_r
+
\|x^o\|_r\|y^\dagger\|_r
\right)\\
&=
\max (1,c)\langle u,v\rangle
\leq
\max (1,c)\|u\|_r\|v\|_{r_*}\\
& \le
\max (1,c)\|u\|_r\|v\|_r \le
\max (1,c),
\end{align*}
where we used $\|v\|_{r_*}\leq\|v\|_r$, since $r<r_*$.
Taking the maximum over $x\in B_r^n$ and $y\in B_r^m$ completes the
proof.
\end{proof}
	
   For fixed $0<\epsilon,\delta<1$, set
\begin{align*}
\Phi_{n,\epsilon} &:=
\max_{z\in R_{n, \eps}}
\E\bigl[|\langle a,z\rangle+\|z\|_2\zeta_0|^{r_*}\bigr]^{1/r_*},\\
\Psi_{m,\epsilon}
&:=
\max_{z\in R_{m, \eps}}
\E\bigl[|\langle a,z\rangle+\|z\|_2\xi_0|^{r_*}\bigr]^{1/r_*}.
\end{align*}
It follows from \eqref{case3:eq4}, \eqref{case3:eq1}, Lemma \ref{case3:lem1}, and Lemma~\ref{case3:lem1a} that
\begin{align*}
&\limsup_{m\to\infty}
\frac{1}{m^{1/r_*}}
\E\max_{x\in B_r^n,y\in B_r^m}F(x,y)\\
&\qquad\leq
C\epsilon^{1-r/2}
+C\bigl(\delta+\delta^{r/2}\bigr)\\
&\qquad\quad+
\limsup_{m\to\infty}
\max_{x\in B_r^n,\,y\in B_r^m}
\Big(
\Phi_{n,\epsilon}\|x^\dagger\|_r\|y^o\|_r
+
\left(\frac{n}{m}\right)^{1/r_*}
\Psi_{m,\epsilon}\|x^o\|_r\|y^\dagger\|_r
\Big),
\end{align*}
where the terms involving
$\epsilon^{-r/2}\sqrt{\log(6 n\delta^{-1})}$ and
$\epsilon^{-r/2}\sqrt{\log(6 m\delta^{-1})}$ vanish after division by
$m^{1/r_*}$.
Using the upper bound in Lemma \ref{lem1}, we obtain
\begin{align*}
&\limsup_{m\to\infty}
\frac{1}{m^{1/r_*}}
\E\max_{x\in B_r^n,y\in B_r^m}F(x,y)\\
&\qquad\leq
C\epsilon^{1-r/2}
+C\bigl(\delta+\delta^{r/2}\bigr)
+ \limsup_{m\to\infty}
\max\Big(
\Phi_{n,\epsilon},
\left(\frac{n}{m}\right)^{1/r_*}\Psi_{m,\epsilon}
\Big).
\end{align*}
Letting first $\delta\downarrow0$, then $\epsilon\downarrow0$, and using
$m/n\to\gamma$ together with Lemma \ref{case3:lem2}, we conclude that
\begin{align*}
\limsup_{m\to\infty}
\frac{1}{m^{1/r_*}}
\E\max_{x\in B_r^n,y\in B_r^m}F(x,y)
\leq  \max\bigl (
\Lambda_{r,r}^{\zeta_0},
\gamma^{-1/r_*}\Lambda_{r,r}^{\xi_0} \bigr).
\end{align*}

{\noindent \bf Step 5: Lower bound.} It remains to establish the matching lower bound. Fix an integer $k$ and take $n \ge k$. For any $z\in B_r^{k}$, write $x_z=(z,0,\ldots,0)\in B_r^n,$ we have
\begin{align*}
	&\max_{y\in B_r^m}\bigl(\la Ax_z,y\ra+\|y\|_2\la \xi,x_z\ra+\|x_z\|_2\la \zeta,y\ra\bigr)\\
    &\geq \max_{y\in B_r^m}\bigl(\la Ax_z,y\ra+\|x_z\|_2\la \zeta,y\ra\bigr)-|\la \xi,x_z\ra|\\
    &\geq \|Ax_z+\|z\|_2\zeta\|_{r_*}-\Bigl(\sum_{i=1}^k|\xi_i|^{r_*}\Bigr)^{1/r_*}.
\end{align*}
Therefore,
\begin{align*}
    \e \max_{x\in B_r^n,y\in B_r^m}\bigl(\la Ax,y\ra+\|y\|_2\la \xi,x\ra+\|x\|_2\la \zeta,y\ra\bigr)&\geq \e \big  \|Ax_z+\|z\|_2\zeta \big \|_{r_*}-\e\Bigl(\sum_{i=1}^k|\xi_i|^{r_*}\Bigr)^{1/r_*},
\end{align*}
which implies, by the law of large numbers, that 
\begin{align*}
    &\liminf_{m\to\infty}
    \frac{1}{m^{1/r_*}}\e \max_{x\in B_r^n,y\in B_r^m}\bigl(\la Ax,y\ra+\|y\|_2\la \xi,x\ra+\|x\|_2\la \zeta,y\ra\bigr)\\
    &\geq \lim_{m\to\infty}\frac{1}{m^{1/r_*}}\e \big  \|Ax_z+\|z\|_2\zeta \big \|_{r_*}=\bigl(\e |\la a,z\ra+\|z\|_2\zeta_0|^{r_*}\bigr)^{1/r_*}.
\end{align*}
For any $z\in B_r^\infty$, applying the preceding bound to its finite-support truncations $z^{(k)}$ and using  Fatou's lemma yields the same inequality for $z$.
Consequently, 
\begin{align*}
    \liminf_{m\to\infty}\frac{1}{m^{1/r_*}}\e \max_{x\in B_r^n,y\in B_r^m}\bigl(\la Ax,y\ra+\|y\|_2\la \xi,x\ra+\|x\|_2\la \zeta,y\ra\bigr)
    &\geq \Lambda_{r,r}^{\zeta_0}.
\end{align*}
Similarly, 
\begin{align*}
    \liminf_{m\to\infty}\frac{1}{m^{1/r_*}}\e \max_{x\in B_r^n,y\in B_r^m}\bigl(\la Ax,y\ra+\|y\|_2\la \xi,x\ra+\|x\|_2\la \zeta,y\ra\bigr)
    &\geq \gamma^{-1/r_*}\Lambda_{r,r}^{\xi_0}.
\end{align*}
This readily yields the desired lower bound and our proof is completed.

\section{Universality and non-universality in the spin-glass regime}\label{sec5}
In this section, we prove Theorems~\ref{universality:thm} and \ref{thm:univ_fail}.

\subsection{Reduction to delocalized vectors}
A key ingredient in the proof of Theorem~\ref{universality:thm} is the following proposition, which shows that the bilinear optimization problem may be restricted, up to a negligible error, to delocalized vectors.
        \begin{prop}\label{thm2}
            Fix $2<r,s\leq \infty$ and assume that $ \e[a_{11}]=0$ and  $ \e[a^4_{11}] < \infty.$ For $K\geq 1,$ let $\epsilon = K n^{-1/r}$ and $\delta = K m^{-1/s}.$ Then 
		\begin{align}\label{thm2:eq1}
			\lim_{K\to\infty}\limsup_{m\to\infty}\frac{1}{m^{3/2-1/r-1/s}}\e\Bigl|	\max_{x\in B_r^n,y\in B_{s}^m}\la A x,y\ra-\max_{x\in D_{r,\epsilon}^n,y\in D_{s,\delta}^m}\la A x,y\ra\Bigr|=0.
		\end{align}
  \end{prop}

   To prove Proposition~\ref{thm2}, we begin with a couple of lemmas.
	
	\begin{lemma}\label{add:lem1}  For any $2\leq a<\infty,\eta>0,$ and $k\geq 1,$ we have that 
		\begin{align}
			\label{add:lem1:eq3}r(D_{a,\eta}^k)&\leq k^{1/2-1/a},\\
			\label{add:lem1:eq4}r(L_{a,\eta}^k)&\leq \eta^{1-a/2},
		\end{align}
		where $C$ is a constant depending only on $a.$
	\end{lemma}

	\begin{proof}
 Note that \eqref{add:lem1:eq3} is valid since
		$r(D_{a,\eta}^k)\leq r(B_{a}^k)= k^{1/2-1/a}$ by using \eqref{radius}.
Finally, for any $x\in L_{a,\eta}^k,$ whenever $x_i\neq 0$ for some $i,$ we have that $|x_i|\geq \eta$ so that $|x_i/\eta|\geq 1$ and thus, $|x_i/\eta|^2\leq |x_i/\eta|^a$ for any $a\geq 2.$ Hence, every $x\in L_{a,\eta}^k$ must satisfy
		\begin{align*}
			\sum_{i=1}^k|x_i|^2=\eta^2\sum_{i=1}^k\Bigl|\frac{x_i}{\eta}\Bigr|^2&\leq \eta^2\sum_{i=1}^k\Bigl|\frac{x_i}{\eta}\Bigr|^a\leq \eta^{2-a}
		\end{align*}
		yielding the proof of \eqref{add:lem1:eq4}.
	\end{proof}
	
\begin{lemma}\label{lem:remainder-spectral}
Let $2<r,s<\infty$. For $K>0$, set $\epsilon=Kn^{-1/r}$ and $\delta=Km^{-1/s}$.
Then there exists a constant $C$ that depends on $r, s, C_0,$ and $\e [a_{11}^4]$ such that
\begin{align*}
\E\max_{\substack{x\in L_{r,\epsilon}^n\\
                  y\in L_{s,\delta}^m}}
|\la Ax,y\ra|
&\leq
\frac{C n^{3/2-1/r-1/s}}
     {K^{(r+s-4)/2}},\\
\E\max_{\substack{x\in D_{r,\epsilon}^n\\
                  y\in L_{s,\delta}^m}}
|\la Ax,y\ra|
&\leq
\frac{C n^{3/2-1/r-1/s}}
     {K^{(s-2)/2}},\\
\E\max_{\substack{x\in L_{r,\epsilon}^n\\
                  y\in D_{s,\delta}^m}}
|\la Ax,y\ra|
&\leq
\frac{C n^{3/2-1/r-1/s}}
     {K^{(r-2)/2}}.
\end{align*}
\end{lemma}

\begin{proof}
For arbitrary subsets $S\subseteq\mathbb R^n$ and
$T\subseteq\mathbb R^m$,
\[ \max_{x\in S,y\in T}|\la Ax,y\ra| \leq \|A\|_{2\to2}r(S)r(T).
\]
By Latala's inequality \cite[Theorem 2]{latala2005some},
\begin{equation}\label{eq:latala_2_2}
 \E\|A\|_{2\to2}\leq C \big(\sqrt n \| a_{11}\|_{L^2} +\sqrt m \| a_{11}\|_{L^2}  + (mn)^{1/4}  \| a_{11}\|_{L^4} \big)
\leq C'\sqrt n,   
\end{equation}
where $C'$ depends on $C_0$ and $\| a_{11}\|_{L^4}.$
Applying Lemma~\ref{add:lem1}, we have 
\[r(D_{r,\epsilon}^n)\leq n^{1/2-1/r},
\qquad r(L_{r,\epsilon}^n) \leq \epsilon^{1-r/2} = K^{-(r-2)/2}n^{1/2-1/r}, \]
and
\[ r(D_{s,\delta}^m)\leq m^{1/2-1/s}, \qquad
r(L_{s,\delta}^m) \leq \delta^{1-s/2} = K^{-(s-2)/2}m^{1/2-1/s},\]
the three conclusions follow immediately.
\end{proof}

\begin{lemma}\label{add:lem5.4}
Let $2<r,s<\infty.$ For $K\geq 1$, take $\eps=K n^{-1/r}$ and $\delta=Km^{-1/s}.$ Then
\begin{align*}
    \e\max_{x\in B_\infty^n,y\in L_{s,\delta}^m}|\la Ax,y\ra| \leq \frac{Cm^{3/2-1/s}}{K^{(s-2)/2}}, \qquad     \e\max_{x\in L_{r,\epsilon}^n,y\in B_\infty^m}|\la Ax,y\ra| \leq \frac{Cm^{3/2-1/r}}{K^{(r-2)/2}}.
\end{align*}
\end{lemma}
\begin{proof}
    By using \eqref{add:lem1:eq4},
    \begin{align*}
     \e\max_{x\in B_\infty^n,y\in L_{s,\delta}^m}|\la Ax,y\ra|&\leq \e \|A\|_{2\to 2}r(B_\infty^n)r(L_{s,\delta}^m)\\
     &\leq CK^{-(s-2)/2}nm^{1/2-1/s}\leq C'K^{-(s-2)/2}m^{3/2-1/s}.    
    \end{align*}
    The other inequality holds by symmetry.
\end{proof}

\begin{proof}[\bf Proof of Proposition~\ref{thm2}]
First of all, we consider the case $2<r,s<\infty.$
In a similar manner as the proof of Theorem~\ref{thm1}, we write
		\begin{align*}
			\max_{x\in B_r^n,y\in B_{s}^m}\la A x,y\ra 
			&=\max_{x\in B_r^n,y\in B_{s}^m}\bigl(\la A x^o,y^o\ra+\la A x^\dagger,y^\dagger\ra+\la Ax^o,y^\dagger\ra+\la A x^\dagger,y^o\ra\bigr),
		\end{align*}
        where for $x\in B_r^n$ and $y\in B_s^m$, $x=x^o+x^\dagger$ and $y=y^o+y^\dagger$ with 
\[
x_j^o=x_j\mathbbm 1_{\{|x_j|\leq\epsilon\}}, \ \  x_j^\dagger=x_j\mathbbm 1_{\{|x_j|>\epsilon\}}, \ \ y_i^o=y_i\mathbbm 1_{\{|y_i|\leq\delta\}},  \ \ y_i^\dagger=y_i\mathbbm 1_{\{|y_i|>\delta\}}.
\]
Consequently,
		\begin{align} \label{eq:deloca_decomp_bd}
			&\Bigl|	\max_{x\in B_r^n,y\in B_{s}^m}\la A x,y\ra-\max_{x\in B_r^n,y\in B_{s}^m}\la A x^o,y^o\ra\Bigr| \notag\\
			&\leq \max_{x\in B_r^n,y\in B_{s}^m}|\la A x^\dagger,y^\dagger\ra|+\max_{x\in B_r^n,y\in B_{s}^m}|\la A x^o,y^\dagger\ra|+\max_{x\in B_r^n,y\in B_{s}^m}|\la A x^\dagger,y^o\ra| \notag\\
			&\leq \max_{x\in L_{r,\epsilon}^n,y\in L_{s,\delta}^m}|\la A x,y\ra|+\max_{x\in D_{r,\epsilon}^n,y\in L_{s,\delta}^m}|\la A x,y\ra|+\max_{x\in L_{r,\epsilon}^n,y\in D_{s,\delta}^m}|\la A x,y\ra|.
		\end{align} 
We claim that
		\begin{align}\label{eq:delocal_sup}
			\max_{x\in B_r^n,y\in B_{s}^m}\la Ax^o,y^o\ra=\max_{x\in D_{r,\epsilon}^n,y\in D_{s,\delta}^m}\la Ax,y\ra.
		\end{align}
		Obviously the left-hand side is not larger than the right-hand side.
		The inverse direction follows since for any $x\in D_{r,\epsilon}^n$ and $y\in D_{s,\delta}^m$, we have $x^o=x$ and $y^o=y$ and thus,
		\begin{align*}
			\max_{x\in B_r^n,y\in B_{s}^m}\la Ax^o,y^o\ra\geq \max_{x\in D_{r,\epsilon}^n,y\in D_{s,\delta}^m}\la Ax,y\ra.
		\end{align*}
From Lemma~\ref{lem:remainder-spectral} and \eqref{eq:deloca_decomp_bd}, we obtain 
		\begin{align}
			\notag&\frac{1}{m^{3/2-1/r-1/s}}\e\Bigl|	\max_{x\in B_r^n,y\in B_{s}^m}\la A x,y\ra-\max_{x\in D_{r,\epsilon}^n,y\in D_{s,\delta}^m}\la A x,y\ra\Bigr|\\
			\notag&\leq \frac{C}{K^{(r+s-4)/2}}+\frac{C}{K^{(s-2)/2}}+\frac{C}{K^{(r-2)/2}}.
		\end{align} 
Since $r,s>2$, taking first $\limsup_{n\to\infty}$ and then letting $K\to\infty$ shows that the right-hand side tends to zero. The proof for $2<r,s<\infty$ is now complete by \eqref{eq:delocal_sup}.

As for the case $r=\infty$ and $2<s<\infty$, note that $D_{r,\epsilon}^n=B_r^n$ for any $K\geq 1.$  Similar to before, we write
\begin{align*}
    \max_{x\in B_r^n,y\in B_s^m}\la Ax,y\ra&=\max_{x\in D_{r,\epsilon}^n,y\in B_s^m}\bigl(\la Ax,y^o\ra+\la Ax,y^\dagger\ra\bigr).
\end{align*}
Then from Lemma \ref{add:lem5.4},
\begin{align*}
    \bigl|\e\max_{x\in B_r^n,y\in B_s^m}\la Ax,y\ra-\e \max_{x\in D_{r,\epsilon}^n,y\in B_s^m}\la Ax,y^o\ra\bigr|&\leq \e \max_{x\in B_r^n,y\in L_{s,\delta}^m }|\la Ax,y\ra|\leq \frac{Cm^{3/2-1/s}}{K^{(s-2)/2}}.
\end{align*}
Since $$\max_{x\in D_{r,\epsilon}^n,y\in B_s^m}\la Ax,y^o\ra=\max_{x\in D_{r,\epsilon}^n,y\in D_{s,\delta}^m}\la Ax,y\ra,$$
this together with the above inequality implies \eqref{thm2:eq1} for $r=\infty$ and $2<s<\infty.$ The case $s=\infty$ and $2<r<\infty$ holds by symmetry. Finally, the case $r=s=\infty$ is trivial since $D_{r,\epsilon}^n=B_r^n$ and $D_{s,\delta}^m=B_s^m$ for any $K\geq 1.$

\end{proof}

\subsection{Proof of Theorem~\ref{universality:thm}}

We are now ready to prove Theorem~\ref{universality:thm}. Let $2<r,s\leq \infty.$ 
      For any fixed $K\geq 1,$ let $\epsilon=Kn^{-1/r}$ and $\delta=Km^{-1/s}.$  For any $\eta\ge 0,$ set
       \begin{align*}
           \overline D_{r,\epsilon}^{n,\eta}&=\{x\in \mathbb{R}^n:\|x\|_r\leq (1+\eta)n^{1/r},\|x\|_\infty\leq (1+\eta)\epsilon n^{1/r}\},\\
           \overline D_{s,\delta}^{m,\eta}&=\{y\in \mathbb{R}^m:\|y\|_s\leq (1+\eta)m^{1/s},\|y\|_\infty\leq (1+\eta)\delta m^{1/s}\}.
       \end{align*}
       In the special case when $\eta= 0,$ the above definitions reduce to
         \begin{align*}
           \overline D_{r,\epsilon}^{n,0}&= n^{1/r} B_r^n \cap \{ x \in \mathbb{R}^n:  \|x\|_\infty\leq K \}, \quad \overline D_{s,\delta}^{m, 0} = m^{1/s} B_s^m \cap \{ y \in \mathbb{R}^m:  \|y\|_\infty\leq K \}.
       \end{align*}
      A change of variables yields
       \begin{align*}
           \frac{1}{n^{3/2-1/r-1/s}}\max_{x\in D_{r,\epsilon}^n,y\in D_{s,\delta}^m}\la Ax,y\ra=\Bigl(\frac{n}{m}\Bigr)^{1/s}\cdot \frac{1}{n^{3/2}}\max_{x\in\overline D_{r,\epsilon}^{n,0},y\in \overline D_{s,\delta}^{m,0}}\la Ax,y\ra.
       \end{align*}
       In the first step, we aim to show that if $G=(g_{ij})_{1\leq i\leq m, 1\leq j\leq n}$ is a random matrix of i.i.d. standard Gaussian entries, then
       \begin{align}\label{universality:proof:eq1}
        \limsup_{n\to\infty}\Bigl|\frac{1}{n^{3/2}}\e\max_{x\in\overline D_{r,\epsilon}^{n,0},y\in \overline D_{s,\delta}^{m,0}}\la Ax,y\ra-\frac{1}{n^{3/2}}\e\max_{x\in\overline D_{r,\epsilon}^{n,0},y\in \overline D_{s,\delta}^{m,0}}\la Gx,y\ra\Bigr|=0.
       \end{align}
     To this end, we introduce an approximation of the maximum bilinear form $F_n^A(\beta)$ defined as
    \begin{align*}
        F_n^A(\beta):= F_n^A(\beta; K) = \frac{1}{\beta n}\e \ln \int_{\overline D_{r,\epsilon}^{n,0}\times \overline D_{s,\delta}^{m,0}}\exp\frac{\beta\la Ax,y\ra}{n^{1/2}}dxdy,\,\,\beta>0.
    \end{align*}
    
    \begin{lemma}
        \label{universality:lem1}
        For any $K\geq 1,$ we have that
        \begin{align*}
        \limsup_{\beta\to\infty}    \limsup_{n\to\infty}
        \Bigl|F_n^A(\beta)-\frac{1}{n^{3/2}}\e\max_{x\in\overline D_{r,\epsilon}^{n,0},y\in \overline D_{s,\delta}^{m,0}}\la Ax,y\ra\Bigr|=0.
        \end{align*}
    \end{lemma}
    
    \begin{proof}
    Let $K\geq 1$ be fixed. Denote by $(x^*,y^*)$ an arbitrary optimizer of $\la Ax,y\ra$ over the space $\overline D_{r,\epsilon}^{n,0}\times\overline D_{s,\delta}^{m,0}.$ For $\eta>0,$ consider the hypercubes,
    \begin{align*}
        R^{n,\eta}(x^*)&=\prod_{j=1}^n[x_j^*-\eta,x_j^*+\eta],\qquad
        R^{m,\eta}(y^*)=\prod_{i=1}^m[y_i^*-\eta,y_i^*+\eta].
    \end{align*}
    Observe that 
   $
        R^{n,\eta}(x^*)\subset \overline D_{r,\epsilon}^{n,\eta}$ and $
        R^{m,\eta}(y^*)\subset \overline D_{s,\delta}^{m,\eta}.$
    Also, for any $(x,y)\in R^{n,\eta}(x^*)\times R^{m,\eta}(y^*),$
    \begin{align*}
        \bigl|\la Ax,y\ra-\la Ax^*,y^*\ra\bigr|&\leq \|A\|_{r\to s_*}\bigl(\|x^*\|_r\|y-y^*\|_{s}+\|y\|_{s}\|x-x^*\|_r\bigr)\\
        &\leq \|A\|_{r\to s_*}\bigl(n^{1/r}\cdot \eta m^{1/s}+(1+\eta)m^{1/s}\cdot \eta n^{1/r} \bigr)\\
        &\leq C\eta (2+\eta)n^{1/r+1/s}\|A\|_{r\to s_*}. 
    \end{align*}
    For any $\beta,\eta>0,$ define 
    \begin{align*}
        F_{n}^A(\beta,\eta)&=\frac{1}{\beta n}\e\ln \int_{\overline D_{r,\epsilon}^{n,\eta}\times \overline D_{s,\delta}^{m,\eta}}\exp\Bigl(\frac{\beta\la Ax,y\ra}{n^{1/2}(1+\eta)^2}\Bigr)dxdy.
    \end{align*}
 Observe that by a change of variables, we obtain
        \begin{align*}
        F_n^A(\beta,\eta)&=F_n^A(\beta)+\frac{n+m }{\beta n}\ln (1+\eta).
    \end{align*}
    Thus,
    \begin{align*}
      F_n^A(\beta,\eta)&\geq \frac{1}{\beta n}\e\ln \int_{R^{n,\eta}(x^*)\times  R^{m,\eta}(y^*)}\exp\Bigl(\frac{\beta\la Ax,y\ra}{n^{1/2}(1+\eta)^2}\Bigr)dxdy\\
        &\geq \e\Bigl[\frac{\la Ax^*,y^*\ra}{n^{3/2}(1+\eta)^2}-\frac{C\eta(2+\eta)}{(1+\eta)^2}\frac{\|A\|_{r\to s_*}}{n^{3/2-1/r-1/s}}+\frac{1}{\beta n} \log | R^{n,\eta}(x^*)\times  R^{m,\eta}(y^*)|\Bigr]\\
         &= \frac{\e\max_{x \in \overline D_{r,\epsilon}^{n,0},y\in \overline D_{s,\delta}^{m,0}}\la Ax,y\ra}{(1+\eta)^2 n^{3/2}}-\frac{C\eta(2+\eta)}{(1+\eta)^2}\frac{\e\|A\|_{r\to s_*}}{n^{3/2-1/r-1/s}}+\frac{(n+m)}{\beta n}\log (2\eta).
    \end{align*}
which implies that 
    \begin{align}\label{eq:fe_lb}
        F_n^A(\beta)&\geq \frac{\e\max_{x \in \overline D_{r,\epsilon}^{n,0},y\in \overline D_{s,\delta}^{m,0}}\la Ax,y\ra}{  ( 1 + \eta)^2 n^{3/2}}-\frac{C\eta(2+\eta)}{(1+\eta)^2}\frac{\e\|A\|_{r\to s_*}}{n^{3/2-1/r-1/s}}+\frac{(n+m)}{\beta n}\log \left (\frac{2\eta}{1+\eta}\right).
    \end{align}
    On the other hand, obviously
    \begin{align}\label{eq:fe_ub}
        F_n^A(\beta)&\leq \frac{\e\max_{x \in \overline D_{r,\epsilon}^{n,0},y\in \overline D_{s,\delta}^{m,0}}\la Ax,y\ra}{n^{3/2}}+\frac{1}{\beta n}\log |\overline D_{r,\epsilon}^{n,0}\times \overline D_{s,\delta}^{m,0}| \notag \\
        &\leq \frac{\e\max_{x \in \overline D_{r,\epsilon}^{n,0},y\in \overline D_{s,\delta}^{m,0}}\la Ax,y\ra}{n^{3/2}}+\frac{(n+m)}{\beta n}\ln (2K),
    \end{align}
    where the last inequality used $\overline D_{r,\epsilon}^{n,0}\times \overline D_{s,\delta}^{m,0}\subset [-K,K]^{n+m}.$  Since  $B_r^n \subseteq n^{1/2-1/r} B^n_2$ and $B_s^m \subseteq m^{1/2-1/s} B_2^m$, by Latala's bound \eqref{eq:latala_2_2}, we have
\[ \e  \| A \|_{r \to s_*} \le n^{1/2-1/r} m^{1/2-1/s} \e \| A\|_{2 \to 2} \le C' n^{3/2-1/r-1/s}, \]
which implies that 
\[ n^{-3/2} \e\max_{x \in \overline D_{r,\epsilon}^{n,0},y\in \overline D_{s,\delta}^{m,0}} \la Ax,y\ra \le n^{-3/2} n^{1/r} m^{ 1/s} \e  \| A \|_{r \to s_*} \le C''. \]
Fix $0<\eta<1$. Combining \eqref{eq:fe_lb} and
\eqref{eq:fe_ub} along with above estimates, we obtain
\begin{align*}
&\limsup_{n\to\infty}
\Big|
F_n^A(\beta)
-
\frac{1}{n^{3/2}}
\mathbb E
\max_{\substack{x\in\overline D_{r,\epsilon}^{n,0}\\
y\in\overline D_{s,\delta}^{m,0}}}
\langle Ax,y\rangle
\Big| \\
&\qquad\le
C\left(
1-\frac{1}{(1+\eta)^2}
+
\frac{\eta(2+\eta)}{(1+\eta)^2}
\right)+
\frac{C}{\beta}
\left(
\log(2K)
+
\log\left(\frac{1+\eta}{2\eta}\right)
\right).
\end{align*}
Taking first $\limsup_{\beta\to\infty}$ and then letting
$\eta\downarrow0$ proves the assertion.

\end{proof}
    
   Next, we continue to show that $F_n^A(\beta)$ is asymptotically universal.

   \begin{lemma}
       \label{universality:lem2}
      Let $K\geq 1$ be fixed. For any $\beta>0,$
   \begin{align*}
      \lim_{n\to\infty}\bigl|F_n^A(\beta)-F_n^G(\beta)\bigr|=0.
    \end{align*}
   \end{lemma}
   
   \begin{proof}
       We adapt an interpolation argument. For any $t\in [0,1],$ let $A(t):=\sqrt{t}A+\sqrt{1-t}G$, where the Gaussian matrix $G$ is assumed to be independent of $A$. Then $\psi_n(t):=F_n^{A(t)}(\beta)
       $ satisfies that $\psi_n(1)=F_n^A(\beta)$ and $\psi_n(0)=F_n^G(\beta).$ For $t \in (0, 1),$  direct differenation yields
       \begin{align}\label{universality:lem2:proof:eq0}
           \psi_n'(t)&=\frac{1}{2n^{3/2}}\sum_{i=1}^m\sum_{j=1}^n\Bigl(\frac{1}{\sqrt{t}}\e a_{ij}\la x_j y_i \ra_t-\frac{1}{\sqrt{1-t}}\e g_{ij}\la x_j y_i \ra_t\Bigr),
       \end{align}
       where $\la \cdot\ra_t$ is the expectation associated to the (random) probability measure whose density is proportional to $\exp \beta n^{-1/2}\la A(t) x,y\ra$ with respect to the Lebesgue measure restricted the set $\overline D_{r,\epsilon}^{n,0}\times \overline D_{s,\delta}^{m,0}.$ Now, note that
        \begin{align*}
           \partial_{g_{ij}}\la x_j y_i\ra_t&=\frac{\beta\sqrt{1-t}}{n^{1/2}}\la x_j ^1y_i^1(x_j^1y_i^1-x_j^2y_i^2)\ra_t.
       \end{align*}
       From this and using the Gaussian integration by part formula\footnote{Let $g$ be a standard normal random variable. For any differentiable function $f$ of moderate growth, i.e., $\lim_{|x|\to\infty}e^{-L|x|}|f(x)|=0$ for any $L>0$, and $\e|f'(g)|<\infty$, we have $\e gf(g)=\e f'(g).$ See Section A.4 in \cite{MR2731561}}, we have 
       \begin{align}\label{universality:lem2:proof:eq1}
           \e g_{ij}\la x_j y_i\ra_t&=\frac{\beta
           \sqrt{1-t}}{n^{1/2}}\e \la x_j^1y_i^1(x_j^1y_i^1-x_j^2y_i^2)\ra_t,
       \end{align}
       where $(x^1,y^1)$ and $(x^2,y^2)$ stand for the independent samples from the measure associated to the expectation $\la \cdot\ra_t.$ On the other hand, we obtain from a direct computation that
       \begin{align*}
           \partial_{a_{ij}}\la x_j y_i\ra_t&=\frac{\beta\sqrt{t}}{n^{1/2}}\la x_j^1y_i^1(x_j^1y_i^1-x_j^2y_i^2)\ra_t
       \end{align*}
       and
        \begin{align*}
          \partial_{a_{ij}}^2\la x_j y_i\ra_t&=\frac{\beta^2t}{n}\la x_j^1y_i^1(x_j^1y_i^1-x_j^2y_i^2)(x_j^1y_i^1+x_j^2y_i^2-2x_j^3y_i^3)\ra_t.
       \end{align*}
       From the latter, 
        \begin{align*}
          |\partial_{a_{ij}}^2\la x_j y_i \ra_t|&\leq \frac{8t\beta^2}{n}K^6
       \end{align*}
       since $(x,y)\in \overline D_{r,\epsilon}^{n,0}\times \overline D_{s,\delta}^{m,0}$ satisfies $\|x\|_\infty\leq K$ and $\|y\|_\infty\leq K.$
       Consequently, by using the approximate Gaussian integration by parts\footnote{Let $a$ be a random variable with $\e a=0,\e a^2=1,$ and $\e |a|^3<\infty.$ Suppose that $f\in C^2(\mathbb{R})$ such that $\e |af(a)|<\infty$ and $\e |f'(a)|<\infty.$ Then $|\e af(a)-\e f'(a)|\leq \frac{3}{2}\|f''\|_\infty \e|a|^3.$ See, for example, Lemma 1 in \cite{auffinger2016universality}. }, we have
       \begin{align}\label{universality:lem2:proof:eq2}
           \Bigl|\e a_{ij}\la x_j y_i\ra_t-\frac{\beta
           \sqrt{t}}{n^{1/2}}\e\la x_j^1y_i^1(x_j^1y_i^1-x_j^2y_i^2)\ra_t\Bigr|\leq \frac{12\beta^2K^6 t}{n} \e |a_{11}|^3.
       \end{align}
       Therefore, substituting \eqref{universality:lem2:proof:eq1} and \eqref{universality:lem2:proof:eq2} into \eqref{universality:lem2:proof:eq0} leads to
       \begin{align*}
           |\psi_n'(t)|&\leq 6\beta^2K^6 \e |a_{11}|^3 \sqrt{t} \frac{m}{n^{3/2}} .
       \end{align*}
       This ensures that
       \begin{align*}
|F_n^A(\beta)-F_n^G(\beta)| &\le \int_0^1|\psi_n'(t)|\,dt\\
&\le 4\beta^2K^6\mathbb E|a_{11}|^3 \frac{m}{n}\frac{1}{\sqrt n}.
\end{align*}
Since $m/n\to\gamma$ and
$\mathbb E|a_{11}|^3<\infty$, the right-hand side tends to zero.
   \end{proof}

Finally, combining Lemmas \ref{universality:lem1} and \ref{universality:lem2} validates \eqref{universality:proof:eq1}. Consequently, from Proposition~\ref{thm2}, the proof of Theorem \ref{universality:thm} follows.

\subsection{Proof of Theorem \ref{thm:univ_fail}}

Let $2<s\leq \infty.$ It suffices to show the following two inequalities:
\begin{align}\label{thm:univ_fail:eq1}
   \liminf_{m\to\infty}\frac{1}{m^{1/s_*}}\e \max_{x\in B_2^n,y\in B_s^m}\la Ax,y\ra&\geq  \Lambda_{2,s}\geq \max\bigl(\|a_1\|_{L^{s_*}},\|g\|_{L^{s_*}}\bigr)
   \end{align}
   and
   \begin{align}\label{thm:univ_fail:eq2}
    \limsup_{m\to\infty}\frac{1}{m^{1/s_*}}\e \max_{x\in B_2^n,y\in B_s^m}\la Gx,y\ra&\leq \gamma^{-1/2}+\|g\|_{L^{s_*}}.
\end{align}
To establish \eqref{thm:univ_fail:eq1}, consider an arbitrary $x\in B_2^\infty$ with finite support. Note that from \eqref{BE:eq1}, $\|\la a,x\ra\|_{L^{s_*}}\leq 2^{1/2}.$ It follows that by using the Fatou lemma and the law of large numbers,
\begin{align*}
    \liminf_{m\to\infty}\frac{1}{m^{1/s_*}}\e \max_{x\in B_2^n,y\in B_s^m}\la Ax,y\ra&\geq \liminf_{m\to\infty}\frac{\e\|Ax\|_{s_*}}{m^{1/s_*}}\\
    &\geq \liminf_{m\to\infty}\e\Bigl(\frac{1}{m}\sum_{i=1}^m\Bigl|\sum_{j=1}^na_{ij}x_j\Bigr|^{s_*}\Bigr)^{1/s_*}\\
    &\geq \bigl(\e |\la a,x\ra|^{s_*}\bigr)^{1/s_*},
\end{align*}
which implies that
\begin{align*}
     \liminf_{m\to\infty}\frac{1}{m^{1/s_*}}\e \max_{x\in B_2^n,y\in B_s^m}\la Ax,y\ra\geq\bigl(\e |\la a,x\ra|^{s_*}\bigr)^{1/s_*}.
\end{align*}
Taking the supremum over all finitely supported $x\in B_2^\infty$, which form a dense subset of $B_2^\infty$, and using the fact that 
$x\mapsto \|\la a,x\ra\|_{L^{s_*}}$ is continuous by \eqref{BE:eq1}, yields the first inequality in \eqref{thm:univ_fail}. The second inequality was established in Remark~\ref{eq:Lambda_lb}.

To bound the Gaussian operator norm, let $g_m$ and
$g_n$ be independent $m$- and $n$-dimensional standard Gaussian vectors. From the Gaussian-Chevet inequality,
\begin{align*}
    \e\|G\|_{2\to s_*}&\leq w(B_2^n)r(B_s^m)+w(B_s^m)r(B_2^n)\\
    &=m^{1/s_*-1/2}\e \|g_n\|_2+\e \|g_m\|_{s_*}.
\end{align*}
Passing to the limit leads to \eqref{thm:univ_fail:eq2}.

\subsection{Concentration for the perceptron model}
\label{sec:perceptron}

For $2\leq r\leq\infty$, set
$Z(B)=m^{-3/2+1/r}\|B\|_{r\to1}$.
The map $Z$ is convex, and for $B,B'\in\mathbb R^{m\times n}$,
\[
 |Z(B)-Z(B')|
 \leq m^{-3/2+1/r}\sqrt m\,n^{1/2-1/r}\|B-B'\|_F
 \leq C m^{-1/2}\|B-B'\|_F,
\]
since $m/n\to\gamma\in(0,\infty)$. If the entries of $A$
are i.i.d.\ and compactly supported, by Talagrand's convex
concentration inequality~\cite{talagrand1995concentration}, we have
\[ \Pp\bigl(|Z(A)-\E Z(A)|>t\bigr)\leq C e^{-mt^2/C}, \qquad t>0.
\]
The same bound holds for $G$ by Gaussian concentration.
Thus, by the Borel--Cantelli lemma, $Z(B)-\E Z(B)\to0$
almost surely for $B=A,G$.

\section{Proof of Theorem \ref{thm:norm-main}}\label{sec6}

This section is devoted to the proof of Theorem~\ref{thm:norm-main}. The main analysis is carried out in Subsections~\ref{enrichedfe}--\ref{sec:type-limit-addition}, where we identify the limit of the enriched free energy introduced below as the solution of a Hamilton--Jacobi equation. Although our argument closely follows the approach of \cite{BM,CHI}, we present the key steps in detail, particularly those in Subsection~\ref{subsec6.3}, to make the exposition easier to follow.
We provide sketches of the remaining arguments.

\subsection{Enriched free energy}\label{enrichedfe}

Recall the definitions of $\mathcal{P}_k(I)$ and $M_p(\nu)$ from Subsection \ref{sub1.2.1}.
For $\nu\in\cP_k(I)$ with $\nu=k^{-1}\sum_{l=1}^k\delta_{z_l}$, define a probability measure $\lambda_k(\nu)$ on $I^k$ by 
\begin{align*}
	\lambda_k(\nu)=\frac1{k!}\sum_{\pi\in S_k}
	\delta_{(z_{\pi(1)},\ldots,z_{\pi(k)})},
\end{align*}
where $S_k$ is the symmetric group on $[k].$ Fix $\rho\in\cP_n([-M,M])$ and $\eta\in\cP_m([-M,M])$.
Set
\begin{equation}\label{eq:model}
	B_N(x,y;G)=\frac1{\sqrt N}\sum_{i=1}^m\sum_{j=1}^nG_{ij}y_i x_j,\,\, (x,y)\in \mathbb{R}^n\times\mathbb{R}^m,
\end{equation}
whose covariance can be easily computed as
\begin{equation}\label{eq:covariance}
	\E B_N(x,y)B_N(x',y')=NR_1(x,x')R_2(y,y'),
\end{equation}
where $R_1(x,x')=N^{-1}\sum_{j=1}^nx_jx_j'$ and $R_2(y,y')=N^{-1}\sum_{i=1}^my_iy_i'$ are called overlaps.
Write $M_2(\nu)=\int z^2\nu(dz)$. In particular, $R_1(x,x)=a_NM_2(\rho)$, $R_2(y,y)=b_NM_2(\eta),$ and $	\E B_N(x,y)^2=Na_Nb_NM_2(\rho)M_2(\eta)$ if $x\in\Sigma_n(\rho)$ and $y\in \Sigma_m(\eta)$.

Let $\cQ$ be the set of nonnegative, nondecreasing,
right-continuous functions on $[0,1)$ and  set $\cQ_p=\cQ\cap L^p([0,1))$ for $1\leq p\leq\infty.$ Also, let $\cQ_d$ be the collection of all step paths in $\cQ$ with finitely many jumps. Consider $q=(q_1,q_2)\in \mathcal{Q}_d^2$ that takes a common refinement, i.e.,
\begin{equation}\label{eq:levels}
	0=\zeta_0<\zeta_1<\cdots<\zeta_k<\zeta_{k+1}=1
\end{equation}
and 
\begin{align*}
	0=q_{a,-1}\le q_{a,0}\le\cdots\le q_{a,k},\forall a=1,2
\end{align*}
such that 
$q_a(s)=q_{a,\ell}$ whenever $\zeta_\ell\le s<\zeta_{\ell+1}$ for some $0\leq \ell\leq k$.
Let $(v_\alpha)_{\alpha\in \mathbb{N}^k}$ be the weights of the Ruelle probability cascades (RPC) associated to \eqref{eq:levels},  see, e.g., \cite{CM}. Consider the tree with vertices $T_k:=\{\emptyset\}\cup\mathbb{N}^1\cup\mathbb{N}^2\cup\cdots\cup \mathbb{N}^k$. Here, $\emptyset$ and $\mathbb{N}^k$ stand for its root and leaves. For  each leaf $\alpha\in \mathbb{N}^k$, it records the ancestral path from the root $\emptyset$ via 
$$
\emptyset\to(\alpha_1)\to(\alpha_{1},\alpha_2)\to\cdots\to(\alpha_1,\alpha_2,\ldots,\alpha_k).
$$
For any $\alpha,\alpha'\in \mathbb{N}^k,$ we denote $\alpha|_{\ell}=(\alpha_1,\ldots,\alpha_\ell)$ and $\alpha\wedge \alpha'=\max\{0\leq \ell\leq k:\alpha|_\ell=\alpha'|_\ell\}$.

Let $(Z_{1,j,\gamma})_{1\leq j\leq n,\gamma\in T_k}$ and $(Z_{2,i,\gamma})_{1\leq i\leq m,\gamma\in T_k}$ be i.i.d. standard Gaussian independent of $G$ and the preceding RPC.
For each leaf $\alpha\in \mathbb{N}^k,$ define
\begin{align}
	W_{1,j}^{q_1}(\alpha)
	&=\sum_{\ell=0}^k\sqrt{q_{1,\ell}-q_{1,\ell-1}}
	Z_{1,j,\alpha|_\ell},\quad 1\le j\le n,
	\label{eq:W1}\\
	W_{2,i}^{q_2}(\alpha)
	&=\sum_{\ell=0}^k\sqrt{q_{2,\ell}-q_{2,\ell-1}}
	Z_{2,i,\alpha|_\ell},\quad 1\le i\le m.
	\label{eq:W2}
\end{align}
These are Gaussian processes with covariance
$
\E W_{a,j}^{q_a}(\alpha)W_{a,k}^{q_a}(\alpha')
=\mathbf1_{\{j=k\}}q_{a,\alpha\wedge\alpha'}.
$
For $\sigma=(x,y)\in \Sigma_n(\rho)\times\Sigma_m(\eta),$ define the Hamiltonian
\begin{align}
	H_N^{t,q}(\sigma,\alpha)
	&=\sqrt{2t}B_N(\sigma;G)-tNa_Nb_NM_2(\rho)M_2(\eta)\notag\\
	&+\sqrt2\sum_{j=1}^nW_{1,j}^{q_1}(\alpha)x_j
	-q_1(1)Na_NM_2(\rho)\notag\\
	&+\sqrt2\sum_{i=1}^mW_{2,i}^{q_2}(\alpha)y_i
	-q_2(1)Nb_NM_2(\eta).
	\label{eq:enriched-H}
\end{align}
Set the enriched free energy as
\begin{equation}\label{eq:enriched-F}
	\overline F_N^{\rho,\eta}(t,q)
	=-\frac1N\E\log\sum_\alpha v_\alpha
	\iint e^{H_N^{t,q}(x,y,\alpha)}
	\lambda_n(\rho)(dx)\lambda_m(\eta)(dy).
\end{equation}
Here the expectation is with respect to all randomness. 
Conditionally on the disorder, Gaussian fields, and cascades, denote by $(x,y,\alpha),(x^1,y^1,\alpha^1),(x^2,y^2,\alpha^2),\ldots$  the i.i.d. samples  from the Gibbs measure proportional to 
$v_\alpha e^{H_N^{t,q}(x,y,\alpha)}
\lambda_n(\rho)(dx)\lambda_m(\eta)(dy).$ The notation $\la\cdot\ra$ stands for the Gibbs expectation with respect to these samples.

The enriched free energy possesses two standard properties, see \cite{CHI}. First, any refinement of the partition \eqref{eq:levels} does not change $\overline F_N^{\rho,\eta}(t,q).$ The map  $\overline F_N^{\rho,\eta}(t,q)$ is uniformly Lipschitz in $q\in \cQ_d^2$ with respect to $L^1$ distance. These allow us to extend $\overline F_N^{\rho,\eta}(t,q)$ uniquely for $q\in \mathcal{Q}_1^2$ with $\|q\|_1:=\int_0^1|q_1(s)|+|q_2(s)|ds<\infty.$

\subsection{Hamilton-Jacobi equation}
\label{sec:original-HJ}

This subsection explains how the Hamilton-Jacobi equation arises naturally.
Write $\sigma=(x,y)\in\R^N$ and let $P_1,P_2$
be the orthogonal projections on $\mathbb{R}^N$ onto the first $n$ and last $m$
coordinates. For $q_1,q_2\in \cQ$, assume that
\begin{align}
	\begin{split}\label{ellipiticty}
		&q_1,q_2\,\,\mbox{are continuous and piecewise $C^1$ on $[0,1]$ and there exist two positive}\\
		&\mbox{constants $\varepsilon$ and $L_q$ such that}\,\,	\varepsilon\leq \dot q_1,\dot q_2\leq L_q\,\,\mbox{at the point of differentiability}.
	\end{split}
\end{align}
Set $
Q(s)=q_1(s)P_1+q_2(s)P_2.
$
Let $\Phi(s,z;G)$ solve
\begin{equation}\label{eq:Parisi-PDE}
	-\partial_s\Phi
	=\operatorname{tr}(\dot Q(s)\nabla_z^2\Phi)
	+s\nabla_z\Phi^{\top}\dot Q(s)\nabla_z\Phi
\end{equation}
with terminal condition
\begin{equation}\label{eq:Parisi-terminal}
	\begin{aligned}
		\Phi(1,z;G)=\log\iint\exp\Bigl(&z\cdot\sigma+\sqrt{2t}B_N(\sigma;G)
		-\sigma^{\top}Q(1)\sigma\\
		&-tNa_Nb_NM_2(\rho)M_2(\eta)\Bigr)
		\lambda_n(\rho) (dx)\lambda_m(\eta)(dy).
	\end{aligned}
\end{equation}
Let $z_0$ be a standard Gaussian vector and $B$ be a standard
$N$-dimensional Brownian motion, independent of $G$ and $z_0$. Let $\mathcal G_s=\sigma(G,z_0,B(r):0\le r\le s)$. 
Then the enriched free energy admitted a stochastic optimal control representation,
\begin{align}
	\label{optimalstochasticcontrol}
	\overline F_N(t,q)
	&=-\frac{1}{N}\sup_u
	\mathbb{E}\Bigl[
	\Phi(1,X^u(1);G)
	-\int_0^1 s u(s)^{\top}\dot Q(s)u(s)ds\Bigr],
\end{align}
where the supremum is over all progressively measurable processes $u$ with respect to $(\mathcal{G}_s)_{0\leq s\leq 1}$ and satisfying $\|u\|_{L^\infty(ds\times d\mathbb{P})}<\infty$ and $X^u$ is defined as
\begin{align*}
	dX^u(s)
	=
	2s\dot Q(s)u(s)ds
	+\sqrt{2\dot Q(s)}dB(s)
\end{align*}
with initial condition $X^u(0)=\sqrt{2Q(0)}z_0.$ In the control representation \eqref{optimalstochasticcontrol}, the optimal control is attained by $u(s)=\nabla_z\Phi(s,X(s);G)$, where $X$ satisfies the following stochastic differential equation,
\begin{align}
	dX(s)&=2s\dot Q(s)\nabla_z\Phi(s,X(s);G)ds
	+\sqrt{2\dot Q(s)}dB(s)
	\label{eq:Parisi-diffusion}
\end{align}
with $X(0)=\sqrt{2Q(0)}z_0.$
We remark that the above parabolic PDE admits a classical solution, which is guaranteed due to the uniform parabolicity $\varepsilon I_N\preceq \dot Q(s)\preceq L_qI_N$ on each smooth time interval and the fact that the terminal condition is smooth and Lipschitz in $z.$ These are also enough to ensure the existence of the strong solution to \eqref{eq:Parisi-diffusion}. 


Let $\sigma(1)=(x(1),y(1))$ be sampled according to the Gibbs measure induced by the free energy $\Phi(1,X(1);G)$ defined in \eqref{eq:Parisi-terminal}, that is, $\sigma(1)$ is sampled from the probability measure whose density is proportional to
\begin{align*}
	\exp\bigl(X(1)\cdot\sigma+\sqrt{2t}B_N(\sigma;G)
	-\sigma^{\top}Q(1)\sigma
	-tNa_Nb_NM_2(\rho)M_2(\eta)\bigr)
	\lambda_n(\rho) (dx)\lambda_m(\eta)(dy).
\end{align*}
Set $m(s)=\e[\sigma(1)|\mathcal{G}_s]$ and
$A(s)=\nabla_z^2\Phi(s,X(s);G)$. The following two lemmas are analogous to \cite[Lemmas 3.3 and 3.4]{CHI}. We omit their proofs since they proceed identically.

\begin{lemma}
	\label{lem:parisi}
	Assume \eqref{ellipiticty} holds. We have that $\Phi(s,\cdot;\cdot)$ is jointly convex in $(z,G)$. Moreover,
	\begin{align}
		m(s)&=\nabla_z\Phi(s,X_s;G),\label{eq:martingale-gradient}\\
		A(s)&=s\Cov(\sigma(1)|\mathcal G_s)
		+\E\Bigl[\int_s^1\Cov(\sigma(1)|\mathcal G_r)dr
		\Big|\mathcal G_s\Bigr],
		\label{eq:Hessian-covariance}
	\end{align}
	and
	\begin{align}
		\int_0^1\E\|A(s)\|_{\HS}^2ds&\le\frac{N}{2\varepsilon}\bigl(a_NM_2(\rho)+b_NM_2(\eta)\bigr).
		\label{eq:Hessian-energy}
	\end{align}
\end{lemma}

Let $0\leq s\leq 1.$ Set the measure $\nu_s(\cdot)=\p(\sigma(1)\in\cdot\,|\mathcal{G}_s)$. Denote by $\sigma(s)=(x(s),y(s))$ and $\sigma^\ell(s)=(x^\ell(s),y^\ell(s))$ for $\ell=1,2,\ldots$ the i.i.d. samples from $\nu_s.$ 
Define
\begin{equation}\label{eq:conditional-R}
	R_{1}(s)=\frac{x^1(s)^\top x^2(s)}{N}\,\,\mbox{and}\,\,
	R_{2}(s)=\frac{y^1(s)^\top y^2(s)}{N}.
\end{equation}

\begin{lemma}[Derivative identities and the exact residual]
	\label{lem:derivatives}
	Assume that \eqref{ellipiticty} holds. The path derivatives, in the unweighted $L^2$ inner product,
	and the time derivative are
	\begin{align}
		\partial_{q_i}\overline F_N(t,q)(s)
		&=\E R_{i}(s),
		\label{eq:path-derivative}\\
		\partial_t\overline F_N(t,q)
		&=\int_0^1\E R_{1}(s)R_{2}(s) ds.
		\label{eq:time-derivative}
	\end{align}
	In particular the two path derivatives are nonnegative and
	nondecreasing, bounded by $a_N$ and $b_N$ respectively, and
	\begin{equation}\label{eq:exact-residual}
		\partial_t\overline F_N(t,q)
		-\int_0^1\partial_{q_1}\overline F_N(t,q)(s)
		\partial_{q_2}\overline F_N(t,q)(s)ds
		=\int_0^1
		\mbox{\rm Cov}(R_1(s),R_2(s)) ds.
	\end{equation}
\end{lemma}

\subsection{Overlap concentration}\label{subsec6.3}

Throughout this subsection, we assume that the supports of $\rho$ and $\eta$ are contained in  $[-1,1].$ The following theorem bounds the time-averaged variance of the conditional overlaps.

\begin{theorem}\label{lem:conditional-concentration}
	Suppose that \eqref{ellipiticty} holds.
	Then there exists an absolute constant $C>0$ independent of the empirical laws, their alphabet sizes,
	$n,m,t$, and the enrichment paths such that
	\[
	\int_0^1\sum_{i=1}^2\E|R_{i}(s)-\E R_{i}(s)|^2 ds
	\le C(N\varepsilon)^{-1/5}.
	\]
\end{theorem}

The rest of this subsection is dedicated to establishing this result. For $0<\delta<1,$ by writing
\begin{align}
	\label{add:eq001}  \int_0^1\mbox{Var}(R_i(s))ds&\leq \delta+\int_{\delta}^1\mbox{Var}(\e[R_i(s)|\mathcal{G}_s])ds+\int_\delta^1\e \mbox{Var}(R_i(s)|\mathcal{G}_s)ds,
\end{align}
it suffices to control the above two integrals separately. We first treat the second one in the next subsection, which is a direct consequence of \eqref{eq:Hessian-covariance} and \eqref{eq:Hessian-energy}.

\subsubsection{Conditional concentration of the overlap}
\begin{prop}\label{Thermal Concentration}
	Assume that \eqref{ellipiticty} holds. We have that
	\begin{align*}
		\int_\delta^1\sum_{i=1}^2
		\E\operatorname{Var}(R_{i}(s)|\mathcal G_s) ds
		\le\frac{\sqrt2}{\sqrt{N\varepsilon\delta}}.
	\end{align*}
\end{prop}

\begin{proof}
	Denote by $C(s)={\rm Cov}(\sigma(1)|\mathcal{G}_s).$ From conditional variance tensorization over the two independent replicas, we have 
	\begin{align*}
		&N^2\sum_{i=1}^2\operatorname{Var}(R_{i}(s)| \mathcal{G}_s)\\
		&=\sum_{i=1}^2\mbox{Var}\bigl( \sigma^1(s)^\top P_i\sigma^2(s)\big|\mathcal{G}_s\bigr)\\
		&=\sum_{i=1}^2\mathbb{E}\bigl[\mbox{Var}\bigl( \sigma^1(s)^\top P_i\sigma^2(s)\big|\mathcal{G}_s,\sigma^1(s)\bigr)\big|\mathcal{G}_s\bigr]+\sum_{i=1}^2\mbox{Var}\bigl(\mathbb{E}\bigl[\sigma^1(s)^\top P_i\sigma^2(s)\big|\mathcal{G}_s,\sigma^1(s)\bigr]\bigr|\mathcal{G}_s\bigr)\\
		&=\sum_{i=1}^2\mathbb{E}\bigl[\sigma^1(s)^\top P_iC(s)P_i\sigma^1(s)\big|\mathcal{G}_s\bigr]+\sum_{i=1}^2m(s)^\top P_iC(s)P_im(s)\\
		&\le 2\sum_{i=1}^2\mathbb{E}\bigl[\sigma^1(s)^\top P_iC(s)P_i\sigma^1(s)\big|\mathcal{G}_s\bigr]
		\le\frac{2N}{s}\|A(s)\|_{\mathrm{HS}},
	\end{align*}
	Here, the first inequality holds since by using the Jensen inequality and the property $P_iC(s)P_i\succeq0,$ we have
	\begin{align*}
		m(s)^\top P_iC(s)P_im(s)&=(\mathbb{E}[\sigma(1)|\mathcal{G}_s])^\top P_iC(s)P_i(\mathbb{E}[\sigma(1)|\mathcal{G}_s])\leq \mathbb{E}[\sigma(s)^\top P_iC(s)P_i\sigma(s)|\mathcal{G}_s]. 
	\end{align*}
	The second inequality used $|P_1\sigma^1(s)|^2+|P_2\sigma^1(s)|^2=|\sigma^1(s)|^2\leq N$ and $sC(s)\preceq A(s)$ due to \eqref{eq:Hessian-covariance}.
	The Cauchy--Schwarz inequality and
	\eqref{eq:Hessian-energy} then imply 
	\begin{align*}
		\int_\delta^1\sum_{i=1}^2
		\E\operatorname{Var}(R_{i}(s)\mid\mathcal G_s) ds
		\le\frac{2}{N}
		\left(\int_\delta^1s^{-2}ds\right)^{1/2}
		\left(\int_\delta^1\E\|A(s)\|_{\mathrm{HS}}^2ds\right)^{1/2}
		\le\frac{\sqrt2}{\sqrt{N\varepsilon\delta}}.
	\end{align*}
\end{proof}

\subsubsection{Concentration of the conditional overlap}

Next, we deal with the first integral in \eqref{add:eq001}. The precise quantitative control is given below.

\begin{prop}\label{secondintegral}
	Assume that \eqref{ellipiticty} holds. Let $0<\delta<s\leq 1.$ We have that
	\begin{align*}
		\int_\delta^1\mbox{\rm Var}(\e[R_i(s)|\mathcal{G}_s])ds\leq \frac{2}{\sqrt{2N\varepsilon\delta^3}}+\delta.
	\end{align*}
\end{prop}

We establish this proposition in what follows based on three key lemmas.
The first shows that the conditional expectations of $\sigma(1)^\top P_im(r)$ and $\|A(r)\|_{\rm{HS}}$, given $\sigma(1)$, are constants.

\begin{lemma}
	Assume that \eqref{ellipiticty} holds.  For every $P\in \{P_1,P_2\}$ and $0\leq r\leq 1,$
	\begin{align}\label{constantmean}
		\mathbb E\bigl[
		\sigma(1)^{\top}Pm(r)
		\big|\sigma(1)
		\bigr]
		&=
		\e\bigl[m(r)^{\top}Pm(r)\bigr],\\
		\label{constantvariance}
		\e\bigl[\|A(r)\|_{\text{\rm HS}}\big|\sigma(1)\bigr]&=\e\bigl[\|A(r)\|_{\rm{HS}}\bigr].
	\end{align}
\end{lemma}

\begin{proof}
	Recall $
	\Omega=\Sigma_n(\rho)\times\Sigma_m(\eta)$ and $
	\lambda=\lambda_n(\rho)\otimes\lambda_m(\eta)
	.$ 
	Fix permutation matrices \(U\) on \(\mathbb R^n\) and \(V\)
	on \(\mathbb R^m\). Let
	$T=\operatorname{diag}(U,V)$ and $
	\widetilde G=VGU^{\top}.$ It is easy to check that
	$
	\Phi(r,Tz;\widetilde G)=\Phi(r,z;G)
	$
	for $0\leq r\leq 1$ and differentiating this identity yields
	\begin{align*}
		\nabla_z\bigl(\Phi(r,Tz;\widetilde G)\bigr)&
		=
		T\nabla_z\Phi(r,z;G),\\
		\nabla_z^2\bigl(\Phi(r,Tz;\widetilde G)\bigr)&
		=
		T\nabla_z^2\Phi(r,z;G)T^\top.
	\end{align*}
	Next, let
	$\widetilde z_0=Tz_0$ and
	$\widetilde B(r)=TB(r).$
	Observe that
	$
	(\widetilde G,\widetilde z_0,\widetilde B)
	\stackrel{\mathrm d}{=}
	(G,z_0,B).
	$
	Let \(\widetilde X\) denote the diffusion constructed from
	the transformed inputs. Using the above display yields
	\[
	\begin{aligned}
		d(TX(r))
		&=
		2r\,\dot Q(r)T\nabla_z\Phi(r,X(r);G)\,dr
		+\sqrt{2\dot Q(r)}\,d\widetilde B(r)\\
		&=
		2r\,\dot Q(r)
		\nabla_z\Phi(r,TX(r);\widetilde G)\,dr
		+\sqrt{2\dot Q(r)}\,d\widetilde B(r).
	\end{aligned}
	\]
	Also, as
	$TX_0=\sqrt{2Q(0)}\,\widetilde z_0$, strong uniqueness of the diffusion yields
	$
	\widetilde X(r)=TX(r)
	$ and consequently,
	$
	\widetilde m(r)
	=
	\nabla_z\Phi(r,\widetilde X(r);\widetilde G)
	=
	Tm(r).$ Since the density of $\sigma(1)$,
	\[
	K_{z,G}(d\sigma)
	=
	\exp\bigl(
	z\cdot\sigma+\sqrt{2t}\,B_N(\sigma;G)
	-\sigma^{\top}Q(1)\sigma-C-\Phi(1,z;G)
	\bigr)\lambda(d\sigma),
	\]
	for \(C:=tNa_Nb_NM_2(\rho)M_2(\eta)\), satisfies
	$
	K_{Tz,\widetilde G}(TA)=K_{z,G}(A)$ for every $A\subseteq \Omega,$ conditionally on the transformed Gaussian inputs,
	\(T\sigma(1)\) has the required terminal Gibbs distribution.
	Combining this fact with the invariance of the Gaussian inputs
	proves the joint distributional identity
	\[
	\bigl(\sigma(1),(m(r))_{0\leq r\leq1},(A(r))_{0\leq r\leq 1}\bigr)
	\stackrel{\mathrm d}{=}
	\bigl(T\sigma(1),(Tm(r))_{0\leq r\leq1},(TA(r)T^\top)_{0\leq r\leq 1}\bigr).
	\]
	Since \(T^{\top}PT=P\), we have
	$
	(T\sigma(1))^{\top}P(Tm(r))=
	\sigma(1)^{\top}Pm(r).
	$
	Also note that $\|TA(r)T^\top\|_{\text{\rm HS}}=\|A(r)\|_{\rm{HS}}.$ It follows that
	\begin{align*}
		\e\bigl[
		\sigma(1)^{\top}Pm(r)\big|T\sigma(1)\bigr]&=\e\bigl[
		(T\sigma(1))^{\top}P(Tm(r))\big|T\sigma(1)\bigr]=    \e\bigr[
		\sigma(1)^{\top}Pm(r)\big|\sigma(1)\bigr],\\
		\e\bigl[\|A(r)\|_{\rm{HS}}\big|T\sigma(1)\bigr]&=\e\bigl[\|TA(r)T^\top\|_{\rm{HS}}\big|T\sigma(1)\bigr]=\e\bigl[\|A(r)\|_{\rm{HS}}\big|\sigma(1)\bigr].
	\end{align*}
	Since the map $T$ is transitive on $\Omega$, this readily implies that the above displays are constants and thus,
	\eqref{constantmean} and \eqref{constantvariance} hold.
\end{proof}

Next, we identify the conditional law of $(G,z_0,X)$ given $\sigma(1).$ Let \(\Gamma\) be the product Gaussian measure of \(G,z_0\), and a
standard Brownian motion \(W\) independent of $B.$ Under \(\Gamma\), put
\begin{equation}\label{eq:Y}
	Y(r)=\sqrt{2Q(0)}z_0+\int_0^r\sqrt{2\dot Q(u)}\,\mathrm dW(u).
\end{equation}

\begin{lemma}\label{prop:density}
	Assume \eqref{ellipiticty} holds. The conditional law of \((G,z_0,X)\) given
	\(\sigma(1)=\sigma\) can be represented by \((G,z_0,Y)\) under the measure
	\(\mu_\sigma\) on the reference Gaussian space defined by
	\begin{equation}\label{eq:density}
		\frac{\mathrm d\mu_\sigma}{\mathrm d\Gamma}
		=\frac1{Z_\sigma}\exp\Bigl(Y(1)\cdot\sigma+\sqrt{2t}\,B_N(\sigma;G)-\int_0^1\Phi(r,Y(r);G)dr\Bigr),
	\end{equation}
    where $Z_\sigma$ is the normalizing factor.
\end{lemma}

\begin{proof}
	Set \(\theta(r)=r\sqrt{2\dot Q(r)}\nabla_z\Phi(r,Y(r);G)\).
	Applying It\^o's product rule to \(r\Phi(r,Y(r);G)\) yields
	\begin{equation}\label{eq:exponential}
		\Phi(1,Y(1);G)-\int_0^1\Phi(r,Y(r);G)\,\mathrm dr
		=\int_0^1\theta(r)\cdot\mathrm dW(r)
		-\frac12\int_0^1\|\theta(r)\|^2\,\mathrm dr.
	\end{equation}
	Using \eqref{prop:density} and noting \(\|\nabla_z\Phi\|\leq\sqrt N\),  the Novikov condition conditionally on
	\((G,z_0)\) holds. Thus,
	\[
	L=\exp\Bigl(\Phi(1,Y_1;G)-\int_0^1\Phi(r,Y(r);G)dr\Bigr)
	\]
	has conditional expectation one given \((G,z_0)\). Consequently, by the Girsanov theorem, under \(Ld\Gamma\),
	the process \(\widehat W(r)=W(r)-\int_0^r\theta_u\,\mathrm du\)
	is Brownian and we can write
	\[
	\mathrm dY(r)=2r\dot Q(r)\nabla_z\Phi(r,Y(r);G)\,\mathrm dr
	+\sqrt{2\dot Q(r)}\,\mathrm d\widehat W(r).
	\]
	The initial law of \((G,z_0)\) is unchanged. Consequently,
	\((G,z_0,Y)\) under \(Ld\Gamma\) has the original law of \((G,z_0,X)\). 	
	Put $C=tNa_Nb_NM_2(\rho)M_2(\eta)$, which is almost surely constant with respect to the measure $\lambda(\sigma):=\lambda_n(\rho)(x)\lambda_m(\eta)(y).$ It follows that under $Ld\Gamma$, given $(G,z_0,Y)$, the density of $\sigma(1)$ is equal to
	\begin{align*}
		\lambda(\sigma)\exp \bigl(
		Y(1)\cdot\sigma+\sqrt{2t}B_N(\sigma;G)
		-\sigma^\top Q(1)\sigma-C-\Phi(1,Y(1);G)\bigr),\,\,\sigma\in \Omega,
	\end{align*}
    where we stress that $\exp\Phi(1,Y(1);G)$ is the normalizing constant.
	Thus, the conditional law of $(G,z_0,X)$ given $\sigma(1)=\sigma$ is given by
	\begin{align*}
		&\frac{\lambda(\sigma)\exp\!\bigl(
			Y(1)\cdot\sigma+\sqrt{2t}B_N(\sigma;G)
			-\sigma^\top Q(1)\sigma-C-\Phi(1,Y(1);G)\bigr)Ld\Gamma}{\lambda(\sigma)\int\exp\!\bigl(
			Y(1)\cdot\sigma+\sqrt{2t}B_N(\sigma;G)
			-\sigma^\top Q(1)\sigma-C-\Phi(1,Y(1);G)\bigr)Ld\Gamma}\\
		&=\frac{\exp\!\bigl(
			Y(1)\cdot\sigma+\sqrt{2t}B_N(\sigma;G)
			-\int_0^1\Phi(r,Y(r);G)dr\bigr)d\Gamma}{\int\exp\!\bigl(
			Y(1)\cdot\sigma+\sqrt{2t}B_N(\sigma;G)
			-\int_0^1\Phi(r,Y(r);G)dr\bigr)d\Gamma}.
	\end{align*}
	This completes our proof.
\end{proof}

Fix \(P\in\{P_1,P_2\}\). For $0<\delta\leq s\leq 1,$ set
\begin{align}\label{defU}
	U_{\delta}(s)=\frac1\delta\int_{s-\delta}^s\sigma(1)^\top Pm(r)  dr.
\end{align}
The following lemma establishes the concentration for $U_\delta(s)$ conditionally on $\sigma(1)$ based on the Brascamp-Lieb inequality.

\begin{lemma}\label{thm:main}
	Assume \eqref{ellipiticty} holds. Let \(0<\delta\leq s\leq1\) and $P\in \{P_1,P_2\}$. We have that
	\begin{align}
		\Var\Bigl(\frac{U_{\delta}(s)}N\Big|\sigma(1)\Bigr)
		\leq\frac{1}{\sqrt{2N\varepsilon\delta^3}}.
		\label{eq:uniform-var}
	\end{align}
\end{lemma}

\begin{proof}
	Fix a terminal spin configuration \(\sigma\). In the reference coordinates, define
	\[
	m^Y(r)=\nabla_z\Phi(r,Y(r);G),\,\,
	A^Y(r)=\nabla_z^2\Phi(r,Y(r);G),\,\,
	U_{\delta}^{Y}(s)=\frac1\delta\int_{s-\delta}^s
	\sigma(1)^\top P m^Y(r) dr.
	\]
	By Lemma~\ref{prop:density}, the law of $U_{\delta}^{Y}(s)$ under
	\(\mu_\sigma\) is the conditional law of \(U_{\delta}(s)\) given
	\(\sigma(1)=\sigma\).
	The triple $(G,z_0,W)$ is defined on a product Gaussian space whose Cameron--Martin space is
	$
	\cH=\R^{m\times n}\oplus\R^N\oplus L^2([0,1];\R^N).
	$
	For \(h=(D,a,b)\in\cH\), the corresponding shift is
	\(G\mapsto G+D\), \(z_0\mapsto z_0+a\), and
	\(W(r)\mapsto W(r)+\int_0^r b_u\,\mathrm du\).  It induces
	\[
	\dot Y(r)[h]=\sqrt{2Q(0)}a
	+\int_0^r\sqrt{2\dot Q(u)}b_u\,\mathrm du,
	\qquad
	\mathcal L(r)h=(\dot Y(r)[h],D).
	\]
	Set the functional $V$ on this reference Gaussian space by
	\begin{align*}
		V(G,z_0,W)&=\int_0^1\Phi(r,Y(r);G)dr.
	\end{align*}
	A direct computation implies that the Hessian of $V$ satisfies
	\begin{equation}\label{eq:curvature}
		D_\cH^2V[h,h]\Big|_{(G,z_0,W)}:=
		\int_0^1
		\left.\frac{d^2}{d\theta^2}
		\Phi\bigl(r,(Y(r),G)+\theta\mathcal L(r)h\bigr)
		\right|_{\theta=0}dr=\int_0^1
		\langle\mathcal L(r)h,J(r)\mathcal L(r)h\rangle dr,
	\end{equation}
	where
	$
	J(r)=D^2_{(z,G)}\Phi(r,Y(r);G).$
	Since $J(r)\succeq 0,$ $\mathcal{K}:=I_{\mathcal{H}}+D_{\mathcal{H}}^2V\succeq I_{\mathcal{H}}.$
	Next, we can also differentiate directly to get
	\begin{equation}\label{eq:dF}
		D_\cH U_{\delta}^{Y}(s)[h]
		=\frac1\delta\int_{s-\delta}^s
		\langle v_\sigma,J(r)\mathcal L(r)h\rangle dr,
	\end{equation}
	where $v_\sigma=(P\sigma,0).$
	For a positive semidefinite matrix \(J\),
	\(|\langle v,Jw\rangle|^2\leq\langle v,Jv\rangle
	\langle w,Jw\rangle\). Applying this inequality pointwise in \(r\),
	and then using the Cauchy--Schwarz inequality with respect to the time integral, yields
	\begin{align*}
		|D_\cH U_{\delta}^{Y}(s)[h]|^2
		&\leq\left(\frac1{\delta^2}\int_{s-\delta}^s
		\sigma(1)^\top P A^Y(r)P\sigma(1)\,\mathrm dr\right)
		\left(\int_{s-\delta}^s
		\langle\mathcal L(r)h,J(r)\mathcal L(r)h\rangle\,\mathrm dr\right)\leq b_\sigma\langle h,\mathcal Kh\rangle,
	\end{align*}
	where
	\begin{align*}
		b_\sigma:=\frac1{\delta^2}\int_{s-\delta}^s
		\sigma(1)^\top PA^Y(r)P\sigma(1)dr.
	\end{align*}
	
	Now, the negative log-density of $\mu_\sigma$ relative to $\Gamma$ is $V$ plus an affine functional and a constant so its curvature operator is $\mathcal{K}\succeq I_\mathcal{H}.$ It follows by the Gaussian--Wiener Brascamp--Lieb inequality (see, e.g. Theorem 11.5.1 in \cite{Ustunel2010}) that
	\begin{align}\label{lem6.8:proof:eq1}
	\Var_{\mu_\sigma}\bigl(U_{\delta}^{Y}(s)\bigr)
	\leq\E_{\mu_\sigma}
	\langle D_\cH U_{\delta}^{Y}(s),\mathcal K^{-1}D_\cH  U_{\delta}^{Y}(s)\rangle
	\leq\E_{\mu_\sigma}b_\sigma.
	\end{align}
	To obtain a uniform deterministic bound, since \(A^Y(r)\succeq0\) and
	\(\|P\sigma\|^2\leq N\), we have
	\begin{align}\label{lem6.8:proof:eq2}
	\sigma(1)^\top PA^Y(r)P\sigma(1)
	\leq N\|A^Y(r)\|_{\op}
	\leq N\|A^Y(r)\|_{\HS}.
	\end{align}
	Consequently, 
	\begin{align*}
		\Var\Bigl(\frac{U_{\delta}(s)}{N}\Big|\sigma(1)=\sigma\Bigr)&=\frac{1}{N^2}\Var_{\mu_\sigma}(U_{\delta}^{Y}(s))&&(\mbox{by Lemma \ref{prop:density}})\\
		&\leq \frac{1}{N\delta^2}
		\int_{s-\delta}^s\E_{\mu_\sigma}\|A^Y(r)\|_{\HS}\,\mathrm dr&&(\mbox{by \eqref{lem6.8:proof:eq1} and \eqref{lem6.8:proof:eq2}})\\
		&=\frac{1}{N\delta^2}
		\int_{s-\delta}^s\E\bigl[\|A(r)\|_{\HS}\big|\sigma(1)=\sigma\bigr] dr&&(\mbox{by Lemma \ref{prop:density}})\\
		&=\frac{1}{N\delta^2}
		\int_{s-\delta}^s\E\|A(r)\|_{\HS}dr&&(\mbox{by \eqref{constantvariance}})\\
        &\leq\frac{1}{\sqrt{2N\varepsilon \delta^3}}&& (\mbox{by \eqref{eq:Hessian-energy}}).
	\end{align*}
	This proves \eqref{eq:uniform-var}.
\end{proof}

\begin{proof}[\bf Proof of Proposition \ref{secondintegral}]
	Let $i=1,2$ be fixed. Throughout this proof, we let $R=R_i$ and $P=P_i.$
	First of all, write
	\begin{align*}
		\mbox{\rm Var}(\e[R(s)|\mathcal{G}_s])&=\frac{1}{N^2}\mbox{\rm Var}(\e[\sigma(1)^\top Pm(s)|\mathcal{G}_s])
		\leq \frac{1}{N^2}\mbox{\rm Var}(\sigma(1)^\top Pm(s)),
	\end{align*}
	where the last inequality holds since the variance of a random variable is always not smaller than the variance of its conditional mean. For $0<\delta<1,$ let $$\overline m(s)=\frac{1}{\delta}\int_{s-\delta}^{s}m(r)dr.
	$$
	By the Cauchy-Schwarz inequality and then the Jensen inequality,
	\begin{align*}
		\e\bigl|\sigma(1)^\top P(m(s)-\overline m(s))\bigr|^2&\leq \frac{N}{\delta}\int_{s-\delta}^s\e |P(m(s)-m(r))|^2dr=\frac{N}{\delta}\int_{s-\delta}^s\bigl(a(s)-a(r)\bigr)dr,
	\end{align*}
	where $a(s):=\e |P m(s)|^2$ and the last equality used the fact that $(m(s))_{0\leq s\leq 1}$ is a martingale since by definition $m(s)=\e[\sigma(1)|\mathcal{G}_s].$ Applying change of variables twice and the Fubini theorem and noting that $a(s)$ is nondecreasing yield
	\begin{align*}
		\int_\delta^1\int_{s-\delta}^s\bigl(a(s)-a(r)\bigr)drds
		&=\int_0^\delta\Bigl(\int_\delta^1-\int_{\delta-t}^{1-t}\Bigr)a(s)dsdt\\
        &=\int_0^\delta\Bigl(\int_{1-t}^1-\int_{\delta-t}^\delta\Bigr) a(s)dsdt\leq a(1)\int_0^\delta tdt=\frac{a(1)\delta^2}{2}.
	\end{align*}
	Since $a(1)\leq \e\|Pm(1)\|^2\leq \e\|P\sigma(1)\|^2\leq N,$
	\begin{align}\label{prop6.5:proof:eq1}
		\frac{1}{N^2}\int_\delta^1\e\bigl|\sigma(1)^\top P(m(s)-\overline m(s))\bigr|^2ds&\leq  \frac{\delta}{2}.
	\end{align}
    Since
    \begin{align*}
      {\rm Var}\bigl(\sigma(1)^\top Pm(s)\bigr)&=\e\Bigl[\mbox{Var}\bigl(\sigma(1)^\top Pm(s)\big|\sigma(1)\bigr)\Bigr]+\mbox{Var}\Bigl(\e\bigl[\sigma(1)^\top P m(s)\big|\sigma(1)\bigr]\Bigr)\\
      &=\e\Bigl[\mbox{Var}\bigl(\sigma(1)^\top Pm(s)\big|\sigma(1)\bigr)\Bigr]\\
      &\leq 2\e\Bigl[\mbox{Var}\bigl(\sigma(1)^\top P\overline m(s)\big|\sigma(1)\bigr)\Bigr]+2\e\Bigl[\mbox{Var}\bigl(\sigma(1)^\top P(m(s)-\overline m(s))\big|\sigma(1)\bigr)\Bigr]\\
      &\leq 2\e \Bigl[\mbox{Var}\bigl(U_\delta(s)|\sigma(1)\bigr)\Bigr]+2\e\Bigl[ \bigl|\sigma(1)^\top P(m(s)-\overline m(s))\bigr|^2\Bigr],
    \end{align*}
    where the second equality used \eqref{constantmean} and the two inequalities holds since $\mbox{Var}(A)\leq 2\mbox{Var}(B)+2\mbox{Var}(A-B)\leq 2\mbox{Var}(B)+2\e [|A-B|^2]$ for any two random variables $A$ and $B$ with finite second moments. From \eqref{prop6.5:proof:eq1} and Lemma \ref{thm:main}, we arrive at the desired inequality.
    \end{proof}

\subsection{Proof of Theorem \ref{lem:conditional-concentration}}

Plugging Propositions \ref{Thermal Concentration} and \ref{secondintegral} into \eqref{add:eq1} leads to 
\begin{align}
	\notag   \int_0^1\mbox{Var}(R_i(s))ds&\leq 2\delta+\frac{2}{\sqrt{2N\varepsilon\delta^3}}+\frac{\sqrt2}{\sqrt{N\varepsilon\delta}}=2\delta+\frac{\sqrt{2}}{\sqrt{N\varepsilon}}\bigl(\delta^{-3/2}+\delta^{-1/2}\bigr).
\end{align}
For any $N\geq \varepsilon^{-1}$, taking $\delta=(N\varepsilon)^{-1/5}$, the right-hand side is bounded above by $C(N\varepsilon)^{-1/5},$ where $C$ is a universal constant. For $N\varepsilon\leq 1,$ use $|R_i(s)|\leq 1$ and bound the sum of variances by $2\leq 2(N\varepsilon)^{-1/5}$.

\subsection{Existence of the viscosity solution}
\label{sec:viscosity-existence}

In this subsection, we will establish the existence of the viscosity solution mentioned in \eqref{eq:norm-HJ-preview}. 
Recall the notation $\mathcal{Q}_p$ for $2\leq p\leq \infty$ from Subsection \ref{enrichedfe}. Set
\[
\HH=L^2((0,1);\R^2),\qquad \C=\Q_2\times\Q_2,
\qquad \la p,q\ra_{\HH}=\int_0^1p(s)\cdot q(s)ds.
\]
Below is the formal definition of the viscosity solution following \cite[Definitions 1.4 and 4.3]{chen2025hamilton}.

\begin{definition}
	\rm A continuous function $f:(0,\infty)\times\mathcal{C}\to \mathbb{R}$ is a viscosity {\it subsolution} of $\partial_t f-H(\partial_qf)=0$ on $(0,\infty)\times\mathcal{C}$, if, whenever a smooth\footnote{Following \cite[Definition 1.2]{chen2025hamilton}, we say that a function $\Gamma:(0,\infty)\times\mathcal{C}\to \mathbb{R}$ is smooth if there exists a unique $(\partial_t\Gamma,\nabla \Gamma)(t,q)\in \mathbb{R}\times \HH$ such that $\Gamma(t',q')-\Gamma(t,q)=\partial_t\Gamma(t,q)(t'-t)+\la \nabla\Gamma(t,q),q'-q\ra+O(|t'-t|^2+\|q'-q\|^2)$ as $(t',q')\to (t,q)$ in $(0,\infty)\times \mathcal{C}$ and if this differential is continuous.} $\Gamma$ satisfies that $f-\Gamma$ has a local maximum at some $(t,q)\in (0,\infty)\times\mathcal{C}$,  we have 
	\begin{align*}
		\partial_t\Gamma(t,q)-H(\partial_q\Gamma(t,q))\leq 0.
	\end{align*}
We call $f$ a viscosity supersolution if the reverse inequality
holds at every local minimum of $f-\Gamma$. A viscosity solution
is both a viscosity subsolution and a viscosity supersolution.
\end{definition}

Fix $M>0$, $a\in[0,1]$, and probability laws $\rho,\eta$ supported on $[-M,M]$.
Let $\nu\in \mathcal{P}([-M,M])$. For $q\in \mathcal{Q}_d$, define
\begin{equation}\label{eq:new-phi}
	\varphi^\nu(q)=\sup_{h\in B_b(\nu)}
	\Bigl(\psi_{\nu,h}(q)+\int h(z)\,\nu(dz)\Bigr),
\end{equation}
where $B_b(\nu)$ is the collection of all bounded real-valued Borel functions on the support of $\nu$ and
\begin{align}\label{psinuh}
	\psi_{\nu,h}(q)&:=-\e \log \sum_{\alpha}v_\alpha \int \exp\bigl(\sqrt{2}W^q(\alpha)z-q(1)z^2+h(z)\bigr)\nu(dz).
\end{align}
Here, $W^q$ is the one-coordinate Gaussian field constructed before, independent of the RPC $(v_\alpha)$.
As we have explained before, the one-site estimate
$|\psi_{\nu,h}(q)-\psi_{\nu,h}(q')|\leq M^2\norm{q-q'}_{L^1}$,
uniform in $h$, implies a unique $L^1$-continuous extension to every
$q\in\Q_2$. The same supremum then defines $\varphi^\nu$ on $\Q_2$.

The functional  $\varphi^\nu$  exhibits the following properties. First of all,
$\varphi^\nu(0)=\sup_h\{-\log\int e^h\,d\nu+\int h\,d\nu\}=0$. Following the Lipschitz property of $\psi_{\nu,h},$ we have
\begin{equation}\label{eq:initial}
	|\varphi^\nu(q)-\varphi^\nu(q')|\leq M^2\norm{q-q'}_{1}.
\end{equation}
Finally, $\varphi^\nu$ is $\Q_2^*$-increasing\footnote{For any cone $A$ in a Hilbert space, write
$A^*=\{h:\ip{h}{v}\geq0\text{ for every }v\in A\}$.}, i.e., $\varphi^{\nu}(q_1)\geq \varphi^{\nu}(q_0)$ whenever $q_0,q_1\in \mathcal{Q}_2$ with $q_1-q_0\in \mathcal{Q}_2^*.$ Indeed, similar to \eqref{eq:martingale-gradient} and \eqref{eq:path-derivative}, on a regular path,  $\partial_{q}\psi_{\nu,h}(q)(s)=\e |m(s)|^2$ is nondecreasing since $m(s)=\e[z|\mathcal{G}_s]$ and $z$ is the one-site terminal spin sampled from the Gibbs measure associated to the partition 
function in \eqref{psinuh}. Since $z\in [-M,M]$, $m(s)$ is a square-integrable martingale.  As a result, $g_{q,h}(s):=\e[m(s)^2]$ is nondecreasing such that for any regular $q_0,q_1\in \mathcal{Q}_2$ with $q_1-q_0\in \mathcal{Q}_2^*$ and  $q_\theta:=(1-\theta)q_0+\theta q_1$ with $0\leq \theta\leq 1,$ we have
\begin{align*}
	\partial_\theta \psi_{\nu,h}(q_\theta)=\int_0^1g_{q_\theta,h}(s)(q_1(s)-q_0(s))ds&\geq 0
\end{align*}
noting that $g_{q_\theta,h}\in \mathcal{Q}_2$. The argument is first made for regular paths and then extended by approximation. It follows that $\psi_{\nu,h}$ is $\mathcal{Q}_2^*$-increasing and so is $\varphi^\nu$. These properties will be used in the following proposition to establish the viscosity solution of \eqref{eq:norm-HJ-preview}.

\begin{prop}\label{prop6.9}
	Fix $M>0$, $a\in(0,1)$, and probability laws $\rho,\eta$ supported on $[-M,M]$.		There exists a Lipschitz function
	$f_a^{\rho,\eta}:[0,\infty)\times\C\to\R$ satisfying
	\begin{equation}\label{eq:target}
		\begin{cases}
			\displaystyle\partial_t f(t,q)-\int_0^1
			\partial_{q_1}f(t,q)(s)\partial_{q_2}f(t,q)(s)\,ds=0,
			&t>0,\ q\in\C,\\[1ex]
			f(0,q)=\psi_a^{\rho,\eta}(q):=a\varphi^\rho(q_1)+(1-a)\varphi^\eta(q_2),&q\in\C
		\end{cases}
	\end{equation}
	in the viscosity sense.
\end{prop}

\begin{proof}
By rescaling, it suffices to consider $M=1$. Indeed, for the pushforward
$\widetilde\nu$ of $\nu$ under $z\mapsto z/M$, the one-site definition implies that  $\varphi^\nu(q)=\varphi^{\widetilde\nu}(M^2q)$. A solution for the rescaled laws therefore yields
	\[
	f_a^{\rho,\eta}(t,q)
	=f_a^{\widetilde\rho,\widetilde\eta}(M^4t,M^2q),
	\]
	with the correspondingly rescaled regularization
	$\overline\xi_M(x)=M^4\overline\xi(x/M^2)$ in
	\cite[equation~(8.3)]{BM}. The change of variables preserves both viscosity
	inequalities. We henceforth assume $M=1$ and denote $\psi_a^{\rho,\eta}$ by $\psi.$
	
	We apply \cite[Theorem~8.1(1)]{BM} directly with
	\[
	\mathcal S=\{1,2\},\qquad
	\Q_2^{\mathcal S}=\C,\qquad
	\xi(x_1,x_2)=x_1x_2,\qquad
	\psi(q)=a\varphi^\rho(q_1)+(1-a)\varphi^\eta(q_2).
	\]
	To this end, we need to first verify the assumptions therein explicitly.
	
	\smallskip
	\noindent{\bf 1. The nonlinearity.}
	The polynomial $\xi$ is of the form
	\cite[equation~(1.1)]{BM} with nonnegative coefficients. It is locally
	Lipschitz and proper on $\R_+^2$: it is coordinatewise increasing, and,
	for every $y\in\R_+^2$,
	\[
	\xi(x+y)-\xi(x)=x_1y_2+x_2y_1+y_1y_2
	\]
	is coordinatewise increasing in $x\in\R_+^2$. These are precisely the
	conditions on the nonlinearity recalled in \cite[Section~8.1]{BM}.
	
	\smallskip
	\noindent{\bf 2. Monotonicity of the initial condition.}
	For the unweighted Hilbert inner product fixed above,
	$
	\C^*=\Q_2^*\times\Q_2^*,
	$
	which follows by testing against $(q_1,0)$ and $(0,q_2)$.
	Now, if $q,q'\in\C$ and $q-q'\in\C^*$, then
	$q_i-q_i'\in\Q_2^*$ for $i=1,2$. By the $\mathcal{Q}_2^*$-increasing property established above for $\varphi^{\rho}$ and $\varphi^{\eta}$, it follows that
	\[
	\psi(q)-\psi(q')
	=a\bigl(\varphi^\rho(q_1)-\varphi^\rho(q_1')\bigr)
	+(1-a)\bigl(\varphi^\eta(q_2)-\varphi^\eta(q_2')\bigr)\geq0.
	\]
	Thus $\psi$ is $\C^*$-increasing.
	
	\smallskip
	\noindent{\bf 3. The Lipschitz bound.}
	Use the Euclidean norm on $\R^2$ to define the vector-valued $L^1$ norm.
	By \eqref{eq:initial} and the Cauchy--Schwarz inequality,
	\begin{align*}
		|\psi(q)-\psi(q')|
		&\leq\int_0^1\bigl(a|q_1(s)-q_1'(s)|
		+(1-a)|q_2(s)-q_2'(s)|\bigr)ds
		\leq\norm{q-q'}_{1}.
	\end{align*}
	All the hypotheses of \cite[Theorem~8.1(1)]{BM} now hold and the existence of the asserted viscosity solution follows by utilizing this theorem.
\end{proof}

\subsection{Uniform convergence of the enriched free energy}
\label{sec:type-limit-addition}

Let $f_a^{\rho,\eta}$ be the solution constructed in
Subection~\ref{sec:viscosity-existence} and recall $\psi_a^{\rho,\eta}$ in \eqref{eq:target}. The following theorem is analogous to  \cite[Theorem 1.2]{BM} and \cite[Theorem 5.7]{CHI}.

\begin{theorem}
	\label{thm:new-type-limit}
	Let  $M>0$. The following holds.
	
	\begin{enumerate}
		\item For every $0\le T,Q<\infty$,
		\begin{equation}\label{eq:new-type-uniform}
			\lim_{\min(n,m)\to\infty}
			\sup_{\substack{\rho\in\cP_n([-M,M])\\\eta\in\cP_m([-M,M])}}
			\sup_{\substack{0\le t\le T,\ q\in\cQ_\infty^2\\\|q\|_\infty\le Q}}
			\left|\overline F_N^{\rho,\eta}(t,q)-f_{a_N}^{\rho,\eta}(t,q)\right|=0.
		\end{equation}
		
		\item The map $(a,\rho,\eta)\mapsto f_a^{\rho,\eta}$ is continuous for the
		usual topology on $(0,1)$ and the $W_1$ topology on $\cP([-M,M])^2$ uniformly
		on the set $[0,T]\times \{q\in \mathcal{C}:\|q\|_2\leq R\}$. 
		
		\item Let $a\in (0,1)$. If 
		$a_N\to a$ and $(\rho_n,\eta_m)\in\cP_n([-M,M])\times\cP_m([-M,M])$
		converge to $(\rho,\eta)$ in $W_1$, then
		\[
		\overline F_N^{\rho_n,\eta_m}(t,q)\to
		f_a^{\rho,\eta}(t,q),\,\,\forall t\ge0,\,\, q\in\C.
		\]
	\end{enumerate}
\end{theorem}

\begin{proof}[\bf Sketch of proof]
The proof combines the arguments of \cite[Theorem~1.2]{BM}
and \cite[Theorem~5.7]{CHI}. While the former deals with
magnetization slices in multi-species Ising models, the latter
provides the framework for handling prescribed empirical laws
of general spins. With the derivative identities and overlap
concentration estimates established in the preceding sections,
the remaining arguments closely parallel those in these two
references. We therefore only sketch the proof, highlighting
the modifications needed for our setting. As in Proposition \ref{prop6.9}, by rescaling the spins and the parameters $(t,q)$,
it suffices to consider the case $M=1$.

	We first identify the initial limit. 
	Let $\overline F_k^\nu(0,q)$ denote the scalar time-zero free energy
	with normalized measure $\lambda_k(\nu)$. It is easy to check that the independence of the two
	Gaussian fields and the cascade recursion give
	\[
	\overline F_N^{\rho,\eta}(0,q)
	=a_N\overline F_n^\rho(0,q_1)+b_N\overline F_m^\eta(0,q_2).
	\]
	Now we extend the scalar initial-data result \cite[Proposition~4.1]{CHI}
	to arbitrary laws on $[-1,1]$ by a quantization argument as in
	\cite[proof of Proposition~6.1, equations~(6.2)--(6.4)]{CHI}. The quantization error is uniform in the empirical laws and
their numbers of atoms, while on a fixed finite mesh the
convergence holds uniformly over all empirical types. This yields that $\overline F_N^{\rho,\eta}(0,\cdot)$
converges uniformly to $\psi_{a_N}^{\rho,\eta}$ over
empirical laws and bounded paths.
	Notice that the entropy term there cancels upon normalizing the orbit measure;
	see \cite[equations~(2.17)--(2.18) and Proposition~5.6, equation~(5.9)]{CHI}.
    Furthermore, we can release the bounded path assumption so that for every $R<\infty$,
	\begin{equation}\label{eq:new-initial-uniform}
		\delta_{n,m}(R):=
		\sup_{\substack{\rho\in\cP_n([-1,1])\\\eta\in\cP_m([-1,1])}}
		\sup_{\substack{q\in\C\\\|q\|_2\le R}}
		\left|\overline F_N^{\rho,\eta}(0,q)
		-\psi_{a_N}^{\rho,\eta}(q)\right|
		\to 0.
	\end{equation}
	To this end, we first truncate each
	$q_i$ at $B$ so that
	$\sum_i\|q_i-q_i\wedge B\|_{L^1}\le R^2/B$. Since both $\overline F_N^{\rho,\eta}(0,\cdot)$ and
$\psi_{a_N}^{\rho,\eta}$ are uniformly $L^1$-Lipschitz,
	(see Section~2 and \cite[Section~5.1, equation~(5.5)]{CHI}), it follows that the resulting error is 
	at most $CR^2/B$ and letting $n,m\to\infty$ and then $B\to\infty$ yields \eqref{eq:new-initial-uniform}.
	
	Next, Lemma \ref{lem:derivatives} and
		Theorem \ref{lem:conditional-concentration} give, for regular paths
		satisfying $\dot q_i\ge\kappa>0$,
		\[
		\left|
		\partial_t\overline F_N^{\rho,\eta}(t,q)
		-\int_0^1
		\partial_{q_1}\overline F_N^{\rho,\eta}(t,q)(s)
		\partial_{q_2}\overline F_N^{\rho,\eta}(t,q)(s)\,ds
		\right|
		\le \frac12\sum_{i=1}^2
		\int_0^1\operatorname{Var}(R_i(s))\,ds
		\le C(N\kappa)^{-1/5}.
		\]
		Moreover, the two path derivatives are nonnegative and
		nondecreasing, and are bounded above respectively by $a_N$ and $b_N$.
		Together with the uniform $L^1$-Lipschitz bounds in $q$ for
		$\overline F_N^{\rho,\eta}(t,\cdot)$ and $\psi_{a_N}^{\rho,\eta}$,
		these properties allow us to follow the approximation and
		comparison argument of \cite[Propositions 8.4--8.5]{BM}.
		We apply that argument with initial datum $\psi_{a_N}^{\rho,\eta}$
		and the residual estimate above. Using
		\cite[Lemma 8.2 and Theorem 8.1(4)]{BM}, we compare the
		finite-dimensional approximations and then pass to the
		path-space limit. The regularizing shift
		$q(s)\mapsto q(s)+\kappa(1+s)(1,1)$ contributes an error
		of at most $C\kappa$ by the path Lipschitz bound.
		Consequently, for $0<\kappa\le1$ and
		$R>\|q\|_2+L_Ht$,
		\begin{equation}\label{eq:thm61-comparison}
			\left|\overline F_N^{\rho,\eta}(t,q)
			-f_{a_N}^{\rho,\eta}(t,q)\right|
			\le \delta_{n,m}(R)+C\kappa+Ct(N\kappa)^{-1/5},
		\end{equation}
		where $L_H$ is the global $L^2$-Lipschitz constant of the
		monotone Hamiltonian extension defined in
		\cite[equation~(8.3)]{BM} for $\xi(x_1,x_2)=x_1x_2$.
		Taking $\kappa=N^{-1/6}$ and
		$R>\sqrt{2}\,Q+L_HT$ proves \eqref{eq:new-type-uniform}.

	It remains to prove parameter continuity in the second statement.
	By \cite[Proposition 6.1]{CHI},
	\[
	|\phi^\nu(u)-\phi^{\nu'}(u)|
	\le 2\|u\|_\infty W_1(\nu,\nu'),
\,\,\forall u\in\mathcal Q_\infty.
	\]
	Put $d=W_1(\rho,\rho')+W_1(\eta,\eta')$.
	Using this estimate at $q^B$, the truncation bound above,
	and $\phi^\nu(0)=0$, we obtain
	\[
	\sup_{\substack{q\in\mathcal C\\ \|q\|_2\le R}}
	\left|\psi_a^{\rho,\eta}(q)
	-\psi_{a'}^{\rho',\eta'}(q)\right|
	\le C\Bigl(R|a-a'|+Bd+\frac{R^2}{B}\Bigr).
	\]
	Optimizing in $B$ produces the bound
	$CR(|a-a'|+\sqrt d)$.
	The comparison principle \cite[Lemma 8.2]{BM}, applied
	with $\omega(r)=Cr(|a-a'|+\sqrt d)$, therefore yields
	\[
	\sup_{\substack{0\le t\le T,\ q\in\mathcal C\\
			\|q\|_2\le R}}
	\left|f_a^{\rho,\eta}(t,q)
	-f_{a'}^{\rho',\eta'}(t,q)\right|
	\le C(R+L_HT)\bigl(|a-a'|+\sqrt d\bigr).
	\]
	This proves the asserted continuity.
	
	Finally, for every fixed $t\ge0$ and $q\in\mathcal C$,
	\[
	\begin{aligned}
		\left|\overline F_N^{\rho_n,\eta_m}(t,q)
		-f_a^{\rho,\eta}(t,q)\right|
		&\le
		\left|\overline F_N^{\rho_n,\eta_m}(t,q)
		-f_{a_N}^{\rho_n,\eta_m}(t,q)\right|+
		\left|f_{a_N}^{\rho_n,\eta_m}(t,q)
		-f_a^{\rho,\eta}(t,q)\right|.
	\end{aligned}
	\]
	From \eqref{eq:new-initial-uniform} and \eqref{eq:thm61-comparison}, the first term tends to zero by choosing $R>\|q\|_2+L_Ht$ and $\kappa=N^{-1/6}$;
	the second tends to zero by the continuity just proved. This establishes the third asserted item.
\end{proof}

\subsection{The maximum of the constrained $B_N(x,y;G)$}
\label{sec:orbit-ground-state}

Let $\gamma\in (0,\infty)$ be fixed. For any two empirical laws $\rho\in\mathcal P_n(\mathbb R)$ and $\eta\in \mathcal{P}_m(\mathbb{R})$, set the maximum of $B_N(x,y;G)$ and its free energy on $\Sigma_n(\rho)\times\Sigma_m(\eta)$ as
\begin{align}
	\MAX_N^{\rho,\eta}(G)
	&=\frac1N\max_{x\in\Sigma_n(\rho),\,y\in\Sigma_m(\eta)}B_N(x,y;G),
	\label{eq:new-orbit-max}\\
	F_N^{\rho,\eta}(\beta)
	&=\frac1{N\beta}\mathbb E\log\iint e^{\beta B_N(x,y;G)}
	\lambda_n(\rho)(dx)\lambda_m(\eta)(dy),\,\,\beta>0.
	\label{eq:new-orbit-pressure}
\end{align}
Obviously, when $q_1$ and $q_2$ are zero functions, 
\begin{equation}\label{eq:new-pressure-identity}
	F_N^{\rho,\eta}(\beta)
	=\frac{\beta a_Nb_N}2M_2(\rho)M_2(\eta)
	-\frac1\beta\overline F_N^{\rho,\eta}(\beta^2/2,0,0).
\end{equation}
For any compactly supported $(\rho,\eta)$, set
\begin{equation}\label{eq:new-pressure-limit}
	F_\gamma^{\rho,\eta}(\beta)
	=\frac{\beta}{2}a(1-a)M_2(\rho)M_2(\eta)
	-\frac1\beta f_a^{\rho,\eta}(\beta^2/2,0,0),
\end{equation}
where we recall that $a=1/(1+\gamma).$

\begin{prop}
	\label{prop:orbit-zero-temperature}
	There exists a continuous function $\mathcal{E}_\gamma$ defined on $\mathcal{P}^{(2)}\times \mathcal{P}^{(2)}$ such that for every $0<M<\infty$, uniformly for all
	$\rho,\eta\in\mathcal P([-M,M])$,
	\begin{align*}
		\lim_{\beta\to\infty}F_\gamma^{\rho,\eta}(\beta)=\mathcal E_\gamma(\rho,\eta).
	\end{align*}
	Furthermore, 
	\begin{equation}\label{eq:new-ground-uniform}
		\lim_{N\to\infty}	\sup_{\substack{\rho\in\mathcal P_n([-M,M])\\
				\eta\in\mathcal P_m([-M,M])}}
		\left|\mathbb E \MAX_N^{\rho,\eta}(G)
		-\mathcal E_\gamma(\rho,\eta)\right|=0.
	\end{equation}
\end{prop}

We need the following lemma for proving this proposition.

\begin{lemma} For any $(\rho,\eta),(\rho',\eta')\in \mathcal{P}_n(\mathbb{R})\times \mathcal{P}_m(\mathbb{R})$, we have that
	\begin{equation}\label{eq:norm-orbit-transport}
		\begin{split}
			|\e\MAX_N^{\rho,\eta}(G)-\e \MAX_N^{\rho',\eta'}(G)|
			\le \frac{\e\|G\|_{2\to 2}\sqrt{a_Nb_N}}{\sqrt{N}}\bigl(
			W_2(\rho,\rho')\|\eta\|_2
			+W_2(\eta,\eta')\|\rho'\|_2\bigr),
		\end{split}
	\end{equation}
	where $\|\nu\|_2:=M_2(\nu)^{1/2}$ for any $\nu\in \mathcal{P}^{(2)}.$
	
\end{lemma}

\begin{proof}
Let $x,x'\in\mathbb R^n$ and $y,y'\in\mathbb R^m$ be vectors
with empirical measures $\rho,\rho'$ and $\eta,\eta'$, respectively.
We may assume that the coordinates of each vector are arranged
in nondecreasing order. By the quantile representation of the
Wasserstein distance,
\[
 \|x-x'\|_2=\sqrt n\,W_2(\rho,\rho'),\qquad
 \|y-y'\|_2=\sqrt m\,W_2(\eta,\eta').
\]
Moreover, $\|x'\|_2=\sqrt n\|\rho'\|_2$ and
$\|y\|_2=\sqrt m\|\eta\|_2$.
For any $\pi\in S_n$ and $\tau\in S_m$, we have
\[
 \la Gx_\pi,y_\tau\ra-\la Gx_\pi',y_\tau'\ra
 =\la G(x_\pi-x_\pi'),y_\tau\ra
 +\la Gx_\pi',y_\tau-y_\tau'\ra.
\]
Since permutations preserve Euclidean norms, it follows that
\begin{equation}\label{eq:norm-orbit-pathwise}
\begin{aligned}
\bigl|\MAX_N^{\rho,\eta}(G)-\MAX_N^{\rho',\eta'}(G)\bigr| &=\frac{1}{N^{3/2}}
 \Bigl|\max_{\pi,\tau}\la Gx_\pi,y_\tau\ra
 -\max_{\pi,\tau}\la Gx_\pi',y_\tau'\ra\Bigr|\\
 &\quad\leq \frac{1}{N^{3/2}}\max_{\pi,\tau}
 \bigl|\la Gx_\pi,y_\tau\ra-\la Gx_\pi',y_\tau'\ra\bigr|\\
 &\quad\leq \frac{\|G\|_{2\to 2}}{N^{3/2}}
 \bigl(\|x-x'\|_2\|y\|_2+\|y-y'\|_2\|x'\|_2\bigr)\\
 &\quad=\frac{\sqrt{a_Nb_N}\|G\|_{2\to 2}}{\sqrt N}
 \bigl(W_2(\rho,\rho')\|\eta\|_2
 +W_2(\eta,\eta')\|\rho'\|_2\bigr).
\end{aligned}
\end{equation}
Taking expectations yields \eqref{eq:norm-orbit-transport}.
\end{proof}

\begin{proof}[\bf Proof of Proposition \ref{prop:orbit-zero-temperature}]
Set $\Lambda_N=\|G\|_{2\to 2}/\sqrt N$. By the standard Gaussian operator norm bound, we have $\mathbb E\Lambda_N\le\sqrt{a_N}+\sqrt{b_N}\le\sqrt2$.
Partition $[-M,M]$ into $J\le2+2M/h$ intervals of diameter at most $h$. Now fix a maximizer $(x_*,y_*)\in \Sigma_n(\rho)\times\Sigma_m(\eta).$ Under $\lambda_n(\rho)$, the probability that every coordinate of $x$ lies in the same interval as the corresponding coordinate of $x_*$ is
\[{n\choose n_1,\ldots,n_J}^{-1}\ge J^{-n},\]
where $n_\ell$ are the interval counts. The corresponding probability
for $y$ is at least $J^{-m}$. On the other hand, on the product of these events, $\|x-x_*\|_2\le h\sqrt n$ and $\|y-y_*\|_2\le h\sqrt m$ such that
\[\frac{1}{N^{3/2}}|\la Gx,y\ra-\la Gx_*,y_*\ra|
\le2Mh\sqrt{a_Nb_N}\,\Lambda_N.\]
Integrating only over this event in the partition function proves
\begin{equation}\label{eq:new-uniform-low-temp}
0\le\mathbb E \MAX_N^{\rho,\eta}(G)- F_N^{\rho,\eta}(\beta)
\le C Mh+\frac{\log(2+2M/h)}\beta.
\end{equation}
The constant  $C$ is absolute, and the estimate is uniform in the empirical laws and their alphabet sizes. In particular, for $\beta\ge1$ we may take $h=\beta^{-1/2}$ and denote the right-hand side by
\[ e_M(\beta)=CM\beta^{-1/2} +\beta^{-1}\log(2+2M\sqrt\beta)
\to 0.\]
Next, observe that the function $F_N^{\rho,\eta}(\beta)$ is nondecreasing in $\beta$ due to Jensen's inequality. It is bounded above by $\mathbb E \MAX_N^{\rho,\eta}$, which is
	at most $M^2\sqrt{a_Nb_N}\mathbb E\Lambda_N$.
	Approximate any compactly supported laws by empirical laws and apply
	Theorem~\ref{thm:new-type-limit} at two fixed inverse temperatures.
	Equation~\eqref{eq:new-uniform-low-temp} readily shows that for any $\rho,\eta\in \mathcal{P}([-M,M]),$
	$F_\gamma^{\rho,\eta}(\beta)$ has a finite increasing uniform limit $\mathcal{E}_\gamma(\rho,\eta)$ and
	\begin{equation}\label{eq:new-ground-pressure-error}
		0\le\mathcal E_\gamma(\rho,\eta)-F_\gamma^{\rho,\eta}(\beta)
		\le e_M(\beta).
	\end{equation}
	This together with \eqref{eq:new-uniform-low-temp} and Theorem \ref{thm:new-type-limit}  establishes \eqref{eq:new-ground-uniform}. 
	
	Finally, note that	from \eqref{eq:new-ground-uniform}  and \eqref{eq:norm-orbit-transport}, 
	\begin{align}\label{lipschitzE}
		|\mathcal{E}_\gamma(\rho,\eta)-\mathcal{E}_\gamma(\rho',\eta')|\leq \sqrt{2}\bigl(W_2(\rho,\rho')\|\eta\|_2+W_2(\eta,\eta')\|\rho'\|_2\bigr)
	\end{align}
	for any compactly supported measures $\rho,\rho',\eta,\eta'.$ Also, note that compactly supported laws are dense in $\mathcal P^{(2)}$ with respect to the metric $W_2$.
	For any $W_2$-convergent approximating sequence of compactly supported measures, their second moments are
	uniformly bounded; this together with the above Lipschitz property makes the corresponding
	$\mathcal{E}_\gamma$ a Cauchy sequence. It also makes their limit independent of the sequence.
	Passing to the limit establishes the extension of $\mathcal{E}_\gamma$ on $\mathcal{P}^{(2)}\times \mathcal{P}^{(2)}$ as well as its continuity.
\end{proof}

\subsection{Establishing \eqref{eq:norm-main-limit}}\label{sub8.1}

Before we turn to the main proof, we need the following two lemmas.
For $2\leq p\leq\infty$, $M>0$ and $k\geq1$, set
\[\mathcal A_{p,M}=\mathcal A_p\cap\mathcal P([-M,M]),
\qquad \mathcal A_{p,M}^k=\mathcal A_p\cap\mathcal P_k([-M,M]).
\]

\begin{lemma}\label{lem:empirical-approximation}
For every $\nu\in\mathcal A_{p,M}$ and $k\geq1$, there exists
$\nu_k\in\mathcal A_{p,M}^k$ such that
$$W_2^2(\nu_k,\nu)\leq \frac{4M^2}{k}.$$
\end{lemma}

\begin{proof}
Let $F_\nu^{-1}$ be the quantile function of $\nu$. Set
\[ I_{k,j}=\Bigl(\frac{j-1}{k},\frac{j}{k}\bigr),\quad
q_{k,j}^\nu=k\int_{I_{k,j}}F_\nu^{-1}(t)\,dt,\quad
\nu_k=\frac1k\sum_{j=1}^k\delta_{q_{k,j}^\nu}.\]
Clearly, $\max_{j\leq k}|q_{k,j}^\nu|\leq M$.
For $p<\infty$, it follows from Jensen's inequality,
\[ M_p(\nu_k) =\frac1k\sum_{j=1}^k|q_{k,j}^\nu|^p
\leq\int_0^1|F_\nu^{-1}(t)|^p dt
=M_p(\nu)\leq1.\]
For $p=\infty$, we have $\max_{j\leq k}|q_{k,j}^\nu|\le 1$.
Hence $\nu_k\in\mathcal A_{p,M}^k$. Now, since $F_\nu^{-1}$ is nondecreasing, we have
$q_{k,1}^\nu\leq\cdots\leq q_{k,k}^\nu$ and $
\sum_{j=1}^k\operatorname{osc}_{I_{k,j}}(F_\nu^{-1}) \le 2M.$
Consequently, by the quantile representation of the Wasserstein
distance,
\begin{align*}
W_2^2(\nu_k,\nu)
&=\sum_{j=1}^k\int_{I_{k,j}}
\bigl|q_{k,j}^\nu-F_\nu^{-1}(t)\bigr|^2 dt
\le \frac1k\sum_{j=1}^k
\bigl(\operatorname{osc}_{I_{k,j}}F_\nu^{-1}\bigr)^2\leq\frac1k\Big(\sum_{j=1}^k
\operatorname{osc}_{I_{k,j}}F_\nu^{-1}\Big)^2
\leq\frac{4M^2}{k},
\end{align*}
where $\operatorname{osc}_{I_{k,j}}F_\nu^{-1}$ is the oscillation
of $F_{\nu}^{-1}$ on $I_{k,j}.$
\end{proof}

\begin{lemma} \label{lem:norm-cutoff}
Let $2\leq r,s\leq \infty.$ For each fixed $0<M<\infty$,
\begin{equation}\label{eq:norm-cutoff-convergence}
\lim_{N\to\infty}\frac{1}{N^{3/2}}
\mathbb E\max_{x\in\mathcal{B}_{r,M}^n,y\in \mathcal{B}_{s,M}^m}
\la Gx,y\ra =\max_{\rho\in\mathcal A_{r,M},\,\eta\in\mathcal A_{s,M}}
\mathcal E_\gamma(\rho,\eta),
\end{equation}
where $\mathcal{B}_{r,M}^k:=\{x\in \mathbb{R}^k:\|x\|_r \leq k^{1/r},\|x\|_\infty\leq M\}.$
\end{lemma}

\begin{proof}
Since $\mathcal B_{r,M}^n$ is the disjoint union of
$\Sigma_n(\rho)$ over $\rho\in\mathcal A_{r,M}^n$, and similarly
$\mathcal B_{s,M}^m$ is the disjoint union of $\Sigma_m(\eta)$
over $\eta\in\mathcal A_{s,M}^m$, it follows from
\eqref{eq:new-orbit-max} that
\[\frac{1}{N^{3/2}} \max_{x\in\mathcal B_{r,M}^n,\,y\in\mathcal B_{s,M}^m}
\la Gx,y\ra =\max_{\rho\in\mathcal A_{r,M}^n,\,\eta\in\mathcal A_{s,M}^m}
\MAX_N^{\rho,\eta}(G).\]

Equip $\mathcal A_{r,M}\times\mathcal A_{s,M}$ with the metric
$W_2(\rho,\rho')+W_2(\eta,\eta')$.
By compactness, for every $h>0$, this space admits a finite
$h/2$-net of cardinality $J_{M,h}$.
By Lemma~\ref{lem:empirical-approximation}, each center
$(\rho,\eta)$ of this net can be approximated by
$(\rho_n,\eta_m)\in\mathcal A_{r,M}^n\times\mathcal A_{s,M}^m$
such that
\[ W_2(\rho,\rho_n)+W_2(\eta,\eta_m) \leq 2M\Big(\frac1{\sqrt n}+\frac1{\sqrt m}\Big).\]
Thus, for all sufficiently large $n,m$, we can choose an $h$-net
$\{(\rho_j,\eta_j)\}_{j\leq J_{M,h}} \subset\mathcal A_{r,M}^n\times\mathcal A_{s,M}^m$.
For each $(\rho,\eta)\in\mathcal A_{r,M}^n\times\mathcal A_{s,M}^m$,
choose a center $(\rho_j,\eta_j)$ such that $W_2(\rho,\rho_j)+W_2(\eta,\eta_j)\leq h$. Since $\|\eta\|_2,\|\rho_j\|_2\leq1$, it follows from 
\eqref{eq:norm-orbit-pathwise} that for simultaneously
for all such pairs,
\[ \bigl|\MAX_N^{\rho,\eta}(G)-\MAX_N^{\rho_j,\eta_j}(G)\bigr|
\leq h\sqrt{a_Nb_N}\frac{\|G\|_{2\to2}}{\sqrt N}.\]
Taking the maximum and then expectations, and using
$\E\|G\|_{2\to2}\leq\sqrt n+\sqrt m$, we obtain
\begin{align*}
\e\Bigl|\max_{\rho\in \mathcal{A}_{r,M}^n,\eta\in \mathcal{A}_{s,M}^m}\MAX_N^{\rho,\eta}(G)-\max_{ j\leq J_{M,h}}\MAX_N^{\rho_j,\eta_j}(G)\Bigr|\leq Ch.
\end{align*}
On the other hand, for each $1\leq j\leq J_{M,h}$, the map $G\mapsto \MAX_N^{\rho,\eta}(G)$ is $M\sqrt{a_Nb_N/N}$-Lipschitz with respect to the Frobenius norm. Therefore, from the Gaussian exponential-moment bound  we obtain that 
\[\mathbb E\max_{j\le J_{M,h}} |\MAX_N^{\rho_j,\eta_j}(G)-\mathbb E\MAX_N^{\rho_j,\eta_j}(G)| \le M\sqrt{\frac{2a_Nb_N\log(2J_{M,h})}{N}}
\]
and from this and the previous inequality above, 
\[0\le\mathbb E\max_{\rho\in \mathcal{A}_{r,M}^n,\eta\in \mathcal{A}_{s,M}^m}\MAX_N^{\rho,\eta}(G)-\sup_{\rho\in \mathcal{A}_{r,M}^n,\eta\in \mathcal{A}_{s,M}^m}\mathbb E\MAX_N^{\rho,\eta}(G) \le Ch+M\sqrt{\frac{2a_Nb_N\log(2J_{M,h})}{N}}.\]
Letting $N\to\infty$ and then $h\downarrow 0$, we conclude that
the difference on the left-hand side tends to zero. Moreover,
by \eqref{eq:new-ground-uniform},
Lemma~\ref{lem:empirical-approximation} and the continuity of
$\mathcal E_\gamma$,
\[ \lim_{N\to\infty} \sup_{\rho\in\mathcal A_{r,M}^n, 
\eta\in\mathcal A_{s,M}^m} \E\MAX_N^{\rho,\eta}(G)
= \max_{\rho\in\mathcal A_{r,M}, \eta\in\mathcal A_{s,M}}
\mathcal E_\gamma(\rho,\eta).\]
This completes the proof.
\end{proof}
\noindent\textbf{Proof of \eqref{eq:norm-main-limit}.}
Set $\mathcal B_p^k=k^{1/p}B_p^k$. A change of variables yields 
\begin{equation}\label{identity1}
\frac{\E\|G\|_{r\to s_*}}{N^{3/2-1/r-1/s}}
=\frac{a_N^{-1/r}b_N^{-1/s}}{N^{3/2}} 
\E\max_{x\in\mathcal B_r^n,\,y\in\mathcal B_s^m}\langle Gx,y\rangle.
\end{equation}
For $r,s>2$, Proposition~\ref{thm2} allows us to restrict the
maximum in \eqref{identity1} to vectors $x\in\mathcal B_r^n$
and $y\in\mathcal B_s^m$ satisfying $\|x\|_\infty\leq M$
and $\|y\|_\infty\leq M$, with an error in the right-hand side
of \eqref{identity1} that vanishes as $N\to\infty$ and then
$M\to\infty$.
For $\min(r,s)=2$, the same conclusion follows from
Lemma~\ref{truncation2} below.  Thus, by Lemma~\ref{lem:norm-cutoff},
\begin{align}
\lim_{N\to\infty}\frac{1}{N^{3/2}}\,
\E\max_{x\in\mathcal B_r^n, y\in\mathcal B_s^m} \langle Gx,y\rangle
&=\lim_{M\to\infty} \max_{\rho\in\mathcal A_{r,M},\eta\in\mathcal A_{s,M}}
   \mathcal E_\gamma(\rho,\eta) =\sup_{\rho\in\mathcal A_r,\,\eta\in\mathcal A_s}
   \mathcal E_\gamma(\rho,\eta).
 \label{eq:boundary-unscaled-value}
\end{align}
The last equality follows by truncation and the $W_2$-continuity
of $\mathcal E_\gamma$ established in
Proposition~\ref{prop:orbit-zero-temperature}.
Taking limits in \eqref{identity1}, we obtain \eqref{eq:norm-main-limit}.

\begin{lemma}\label{truncation2}
 If $2\leq r,s\leq\infty$ and $\min(r,s)=2$, then
\[ \lim_{M\to\infty}\limsup_{N\to\infty}\frac{1}{N^{3/2}}
\Big( \E\max_{x\in\mathcal B_r^n, y\in\mathcal B_s^m}\langle Gx,y\rangle -
 \E\max_{x\in\mathcal B_{r,M}^n, y\in\mathcal B_{s,M}^m}
\langle Gx,y\rangle\Big)=0.\]
\end{lemma}
We defer Lemma~\ref{truncation2} in Case~II below. 
\subsection{Proof of attainability in \eqref{eq:norm-main-limit}}

\subsubsection{Case I: $2<r,s\leq\infty$}
For $2<p<\infty$, the bound $M_p(\nu)\leq1$ implies that $\nu(|z|>M)\leq \int_{|z|>M}z^2\,\nu(dz)\leq M^{2-p}$ uniformly on $\mathcal A_p$ for all $M>1.$ This implies that $\mathcal{A}_p$ is compact with respect to $W_2$. For $p=\infty$, $\mathcal{A}_\infty$'s compactness follows from the bounded support $[-1,1]$. Finally, the continuity of $\mathcal{E}_\gamma$ implies the attainability of the maximizer over $\mathcal{A}_r\times\mathcal{A}_s$ for $2<r,s\leq \infty.$

\subsubsection{Case II: $\min(r,s)=2$}
Let $\rho_*=\mathcal N(0,1)$ denote the standard Gaussian law. For $v\in\mathbb R^k$, write
$\nu_v=k^{-1}\sum_{j=1}^k\delta_{v_j}$. Thus, $\Sigma_k(\nu_v)$ is the
set of coordinate permutations of $v$.

\begin{lemma}\label{case2:lem1}
Let $v\in\partial\mathcal B_2^n$, and let $U_n$ be uniformly
distributed on $\partial\mathcal B_2^n$. Set
\begin{equation}\label{constant:c_n}
c_n(v)=\frac1n\E\max_{\pi\in S_n}\langle v_\pi,U_n\rangle
=1-\frac12\E W_2^2(\nu_v,\nu_{U_n}).
\end{equation}
Then $0\leq c_n(v)\leq1$ and for every nonempty compact $\Omega\subset\mathbb R^m$,
\begin{equation}\label{case2:lem1:ineq}
c_n(v)\,\E\max_{x\in\mathcal B_2^n, y\in\Omega}\langle Gx,y\rangle \leq \E\max_{x\in\Sigma_n(\nu_v), y\in\Omega}\langle Gx,y\rangle
\leq \E\max_{x\in\mathcal B_2^n, y\in\Omega}
\langle Gx,y\rangle.
\end{equation}
\end{lemma}
\begin{proof}
First of all, the second equality in \eqref{constant:c_n} holds since 
\begin{align*}
W_2^2(\nu_v,\nu_{U_n}) &=\frac1n\min_{\pi\in S_n}\|v_\pi-U_n\|_2^2=2-\frac2n\max_{\pi\in S_n}\langle v_\pi,U_n\rangle,
\end{align*}
where the last equality follows from $\|v\|_2^2=\|U_n\|_2^2=n$.
Now, the upper bound on $c_n(v)$ holds by the Cauchy--Schwarz inequality and the lower bound is true by taking one fixed permutation and using $\E U_n=0$.
Next, let $y_*$ maximize $\|G^\top y\|_2$ over $\Omega$, chosen measurably
as a function of $G$. Let $O$ be an independent Haar orthogonal matrix
of order $n$. Conditional on $G$, the vector $OG^\top y_*$ has the
law of $\|G^\top y_*\|_2 U_n/\sqrt n$. Hence
\[\E_O\max_{\pi\in S_n}\langle GO^\top v_\pi,y_*\rangle 
= c_n(v)\sqrt n \|G^\top y_*\|_2 
= c_n(v)\max_{x\in\mathcal B_2^n,\,y\in\Omega}\langle Gx,y\rangle. \]
Maximizing the left-hand side over $y$ inside the expectation and using
 $GO^\top\stackrel{d}{=}G$ give the first inequality in
 \eqref{case2:lem1:ineq}. The second follows by inclusion.
\end{proof}

Let $\rho_K$ be a sequence of compactly supported probability
measures with unit second moment converging to $\rho_*$ in $W_2$,
obtained, for instance, by truncating and normalizing a standard
Gaussian random variable.

\begin{lemma}
For each fixed $K$, there exists some $v_{k,K}\in\partial\mathcal B_2^k$
such that
\begin{align}
&M_K:=\sup_{k\geq2}\|v_{k,K}\|_\infty <\infty, \label{case2:lem2:eq1}\\
&\lim_{k\to\infty}W_2(\nu_{v_{k,K}},\rho_K)= 0, \label{case2:lem2:eq2}\\
&\lim_{k\to\infty} c_k(v_{k,K}) = c_K:=1-\tfrac12 W_2^2(\rho_*,\rho_K). \label{case2:lem2:eq3}
\end{align}
Moreover, $c_K\to1$ as $K\to\infty$.
\end{lemma}

\begin{proof}
By Lemma~\ref{lem:empirical-approximation}, we can choose
$u_k\in\mathbb R^k$ such that $\sup_k\|u_k\|_\infty<\infty$
and $W_2(\nu_{u_k},\rho_K)\to0$. Since $\rho_K$ has unit
second moment, $\|u_k\|_2/\sqrt k\to1$. Thus, setting
$v_{k,K}=\sqrt k\,u_k/\|u_k\|_2$ for all sufficiently large $k$
and choosing it arbitrarily on $\partial\mathcal B_2^k$ otherwise,
we obtain \eqref{case2:lem2:eq1} and \eqref{case2:lem2:eq2}, since
\[ W_2(\nu_{v_{k,K}},\nu_{u_k})
\leq\Big|1-\frac{\|u_k\|_2}{\sqrt k}\Big|\to 0.\]
Next, writing $U_k=\sqrt k\,g/\|g\|_2$, where
$g=(g_1,\ldots,g_k)$ is a vector of i.i.d.\ standard Gaussians,
we similarly obtain
\[ W_2(\nu_{U_k},\rho_*) \le
\Bigl|1-\frac{\|g\|_2}{\sqrt k}\Bigr|
+W_2(\nu_g,\rho_*)\to0 \]
almost surely by the strong law of large numbers.
Since $W_2(\nu_{v_{k,K}},\nu_{U_k})\leq2$,
\eqref{case2:lem2:eq3} follows from \eqref{constant:c_n}
and bounded convergence. Finally, $c_K\to1$ by construction.
\end{proof}

For brevity, write $T_{k,K}=\Sigma_k(\nu_{v_{k,K}})$
and $c_{k,K}=c_k(v_{k,K})$.

\begin{proof}[\bf Proof of Lemma~\ref{truncation2}]
Let $a=(1+\gamma)^{-1}$. Recall \eqref{operatornorm2to2}. We have
\begin{equation}\label{eq:boundary-spectral-value}
L_N:=\frac{1}{N^{3/2}}  
\E\max_{x\in\mathcal B_2^n, y\in\mathcal B_2^m}\langle Gx,y\rangle
=\frac{\sqrt{nm}}{N^{3/2}}\E\|G\|_{2\to2} \to L
:=\sqrt{a(1-a)}(\sqrt a+\sqrt{1-a}).
\end{equation}

First suppose $r=s=2$. We apply Lemma~\ref{case2:lem1} to $G$
with $v=v_{n,K}$ and $\Omega=\mathcal B_2^m$ and then apply it
again to $G^\top$ with $v=v_{m,K}$ and $\Omega=T_{n,K}$.
The resulting two inequalities imply
\begin{equation}\label{eq:boundary-double-comparison}
c_{n,K}c_{m,K}L_N \leq \frac{c_{m,K}}{N^{3/2}} 
\E\max_{x\in T_{n,K}, y\in\mathcal B_2^m}\langle Gx,y\rangle 
\leq \frac{1}{N^{3/2}}
\E\max_{x\in T_{n,K}, y\in T_{m,K}}\langle Gx,y\rangle
\leq L_N.
\end{equation}
Note that $T_{k,K}\subset\mathcal B_{2,M}^k$ for $M\geq M_K$, where $M_K$ is defined in \eqref{case2:lem2:eq1}.
Thus, the normalized difference of expectations in the statement
of the lemma is at most $(1-c_{n,K}c_{m,K})L_N$.
From this, taking $\limsup_{N\to\infty}$ and then $M\to\infty$ bounds the
truncation error by $(1-c_K^2)L$ for every $K$.
Then we send $K\to\infty$ to obtain the assertion for $(r,s)=(2,2).$

Next we consider the case $r=2<s\leq\infty$. For $M\geq1$, let $y^M$ be obtained
from $y$ by replacing coordinates of magnitude greater than $M$ by zero.
If $y\in\mathcal B_s^m$ and $s<\infty$, then
\[\|y-y^M\|_2^2\leq M^{2-s}\sum_{i=1}^m |y_i|^s
\leq mM^{2-s}.\]
For $s=\infty$, $y^M=y$. From the spectral norm bound of $G$, we obtain
\[ 0\leq \frac{1}{N^{3/2}}
\Big( \E\max_{x\in\mathcal B_2^n, y\in\mathcal B_s^m}
\langle Gx,y\rangle
-\E\max_{x\in\mathcal B_2^n, y\in\mathcal B_{s,M}^m}
\langle Gx,y\rangle
\Big)\leq L_N M^{1-s/2}.\]
For $M\geq\max(1,M_K)$, apply \eqref{case2:lem1:ineq} with
$\Omega=\mathcal B_{s,M}^m$. Since $T_{n,K}\subset\mathcal B_{2,M}^n$
and $\mathcal B_s^m\subset\mathcal B_2^m$, it follows that
\begin{align*}
0 &\leq \frac{1}{N^{3/2}}
\Big(\E\max_{x\in\mathcal B_2^n, y\in\mathcal B_s^m}
\langle Gx,y\rangle
-\E\max_{x\in\mathcal B_{2,M}^n, y\in\mathcal B_{s,M}^m}
\langle Gx,y\rangle\Big)\leq L_N\bigl(M^{1-s/2}+1-c_{n,K}\bigr).
\end{align*}
Taking $\limsup_{N\to\infty}$ and then $M\to\infty$ and $K\to\infty$ completes our proof for $r=2<s\leq \infty.$
The case $s=2<r\leq\infty$ holds obviously by replacing $G$ with $G^\top.$
\end{proof}

\noindent\textbf{Attainment at $r=s=2$.}
For a  fixed $K$, we can apply \eqref{eq:new-ground-uniform} to the empirical laws of $v_{n,K}$ and $v_{m,K}$ since both are supported on $[-M_K,M_K]$. By \eqref{case2:lem2:eq2} and continuity,
\[ \lim_{N\to\infty}\frac{1}{N^{3/2}}\,
\E\max_{x\in T_{n,K}, y\in T_{m,K}}\langle Gx,y\rangle
=\mathcal E_\gamma(\rho_K,\rho_K).\]
Sending $N\to\infty$ in \eqref{eq:boundary-double-comparison} yields
$c_K^2L\leq\mathcal E_\gamma(\rho_K,\rho_K)\leq L$.
Let $K\to\infty$ and use \eqref{eq:boundary-unscaled-value} to obtain
\[ \mathcal E_\gamma(\rho_*,\rho_*) 
=\sup_{\rho,\eta\in\mathcal A_2}\mathcal E_\gamma(\rho,\eta)
=\sqrt{ab}(\sqrt a+\sqrt b). \]

\noindent\textbf{Attainment when $r=2<s\leq\infty$.}
Fix $\rho\in\mathcal A_{2,M}$ and $\eta\in\mathcal A_{s,M}$ for some
$M\geq1$. By Lemma~\ref{lem:empirical-approximation}, there exist
$\rho_n\in\mathcal A_{2,M}^n$ and $\eta_m\in\mathcal A_{s,M}^m$
such that 
\[W_2(\rho_n,\rho)\leq\frac{2M}{\sqrt n}, \quad W_2(\eta_m,\eta)\leq\frac{2M}{\sqrt m}.\]
  Since $\Sigma_n(\rho_n)\subset\mathcal B_2^n$, it follows from Lemma~\ref{case2:lem1} with $\Omega=\Sigma_m(\eta_m)$ that 
\[\frac{c_{n,K}}{N^{3/2}} \E\max_{x\in\Sigma_n(\rho_n), y\in\Sigma_m(\eta_m)}\langle Gx,y\rangle \leq 
\frac{1}{N^{3/2}}
\E\max_{x\in T_{n,K}, y\in\Sigma_m(\eta_m)}\langle Gx,y\rangle.\]
First. we let $N\to\infty$ keeping $K$ fixed. By \eqref{eq:new-ground-uniform}
and the continuity of $\mathcal{E}_\gamma$, we obtain $c_K\mathcal E_\gamma(\rho,\eta)\leq\mathcal E_\gamma(\rho_K,\eta)$. Then letting $K\to\infty$ yields $\mathcal{E}_\gamma(\rho,\eta)\leq \mathcal{E}_\gamma(\rho_*,\eta)$. By the same approximation argument as before, the same inequality
holds for all $\rho\in\mathcal A_2$ and $\eta\in\mathcal A_s$. Consequently,
\[\sup_{\rho\in\mathcal A_2,\,\eta\in\mathcal A_s}
\mathcal {E}_\gamma(\rho,\eta) =\sup_{\eta\in\mathcal A_s}
\mathcal {E}_\gamma(\rho_*,\eta)=\max_{\eta\in\mathcal A_s}
\mathcal {E}_\gamma(\rho_*,\eta), \]
where the second equality used that $\mathcal A_s$ is $W_2$-compact as in Case~I. Finally the case $s=2<r\leq\infty$ follows by interchanging the rule of $G$ with $G^\top$.

\medskip

{\noindent \bf Acknowledgments.}
W.-K. Chen is partly supported by NSF grants DMS-2246715 and Simons
Foundation MPS-TSM-00025876 and he
thanks the National Center for Theoretical Sciences in Taiwan for their hospitality during summer
2026, where part of this research was conducted. A. Sen is partly supported by Simons Foundation
MP-TSM-00002716.

\bibliographystyle{amsalpha} 

{\footnotesize\bibliography{ref1}}

\end{document}